\documentclass[a4paper,11pt,oneside]{amsart}
\usepackage[bb,pthms,eqthms,endmarks,clrs]{macros_pz} 
\graphicspath{{figures/}}

\newcommand{\Zw}{\ensuremath{\Z[\om]}}
\newcommand{\Zs}{\ensuremath{\Z[\sqrt{3}]}}
\newcommand{\Qs}{\ensuremath{\Q(\sqrt{3})}}
\newcommand{\Dtwelve}{\ensuremath{D_{12}}}
\newcommand{\NF}{\ensuremath{\mathcal{N}}}
\DeclareMathOperator{\Star}{star}
\newcommand{\thmA}{\hyperref[T:A]{Theorem A}\xspace}
\newcommand{\thmB}{\hyperref[T:B]{Theorem B}\xspace}

\begin{document}

\title[Translation lattices and normal forms for tilings]
{Translation lattices and normal forms \\ for tilings of the plane by regular
polygons}
\author{Pedro Z\"{u}hlke}

\begin{abstract}
    Soto S\'anchez, Weyrich, Medeiros e S\'a and de Figueiredo have represented
    the periodic edge-to-edge tilings of the plane by regular polygons through
    small matrices of integers. The first two rows of such a matrix are
    translations that preserve the tiling, and the other rows are vertices,
    called seeds. We answer two questions about this representation. First, we
    determine which pairs of translations occur, by showing that one linear
    equation and five inequalities between the minors of the first two rows are
    necessary and sufficient. The proof constructs a tiling by triangles and
    squares with the prescribed translations. The number of seeds of such a
    tiling is a linear function of the minors. Second, we define a normal form
    of a matrix, which decides whether two matrices represent equivalent
    tilings, that is, tilings which differ by a similarity. If the matrix has $
    n $ seeds and entries of absolute value at most $ M $, then the normal form
    is computed in $ O(n\log n + \log M) $ operations with integers. The
    algorithm also decides whether a matrix represents a tiling and finds all
    symmetries of the tiling. An implementation with exact arithmetic
    was applied to $ 97648 $ tilings.
\end{abstract}

\maketitle


\section{Introduction}\label{S:introduction}

We study \tdef{tilings} that are periodic, edge-to-edge subdivisions of the
euclidean plane $ \C $ into regular polygons, not necessarily all of the same
type. The periodicity means that the tiling is invariant under translation by
two vectors which are linearly independent over $ \R $. We consider two tilings
$ T $ and $ T' $ to be \tdef{equivalent}, written as $ T \sim T' $, if and only
if there exists a (possibly orientation-reversing) similarity of the plane that
takes $ T $ into $ T' $, vertex to vertex, edge to edge and face to face.

\begin{figure}[htb]
    \begin{minipage}{0.47\textwidth}
        \includegraphics[width=\textwidth]{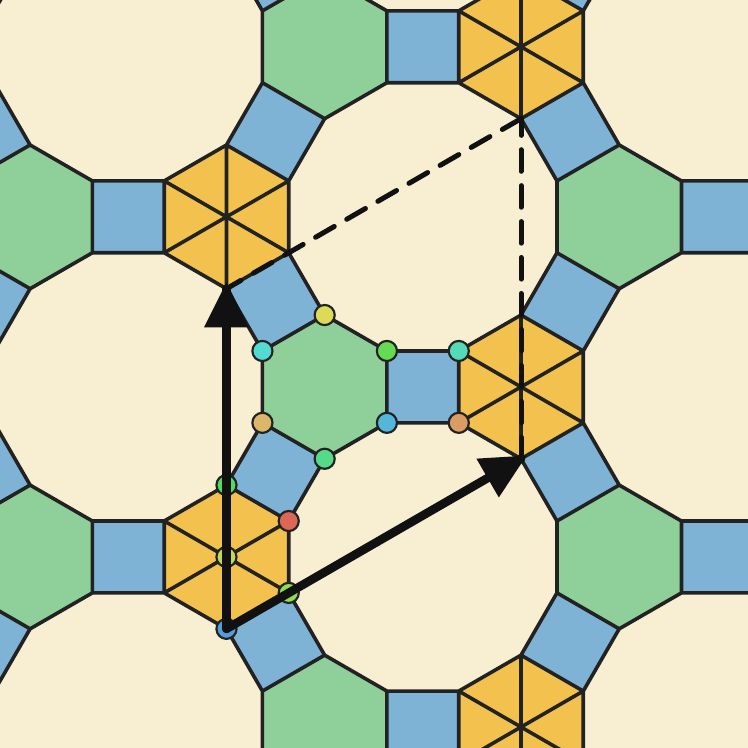}
    \end{minipage}
    \hfill
    \begin{minipage}{0.47\textwidth}
        \begin{align*}
            t_1 &= [1,3,1,0]  & t_2 &= [-1,0,2,3] \\[4pt]
            s_1 &= [0,0,0,0]  & s_2 &= [0,0,0,1] \\
            s_3 &= [0,0,0,2]  & s_4 &= [0,0,1,2] \\
            s_5 &= [0,0,1,3]  & s_6 &= [0,1,0,0] \\
            s_7 &= [0,1,0,1]  & s_8 &= [0,1,1,1] \\
            s_9 &= [0,1,1,3]  & s_{10} &= [0,2,1,1] \\
            s_{11} &= [0,2,1,2]  & s_{12} &= [1,2,1,1] \\
            s_{13} &= [1,2,1,2] & &
        \end{align*}
    \end{minipage}
    \caption{A tiling, two of its periods and its $ 13 $ seeds. The
    corresponding representation is the $ 15 \times 4 $ matrix whose rows are
    listed in order on the right. Here $ [a_0,a_1,a_2,a_3] = a_0 + a_1\om +
    a_2\om^2 + a_3\om^3 $.}\label{F:example}
\end{figure}

Let $ \om = \ee^{\pi \ii/6} $. It was observed by Soto S\'anchez, Weyrich,
Medeiros e S\'a and de Figueiredo \cite{SotWeyMedFig} that any tiling, with the
exception of the tiling by octagons and squares, is equivalent to one whose
edges have length $ 1 $ and are parallel to powers of $ \om $, and whose
vertices lie in the ring
\begin{equation*}
    \Zw = \set{a_0 + a_1\om + a_2\om^2 + a_3\om^3}{a_i \in \Z} \,.
\end{equation*}
From now on, we only consider tilings having these properties. The translations
that preserve such a tiling $ T $ form a lattice $ \La(T) \subs \Zw $, called
its \tdef{translation lattice}; its elements are the \tdef{periods} of $ T $.
Let $ t_1,t_2 \in \La(T) $ be linearly independent, and let $ s_1,\dots,s_n $
be representatives of the vertices of $ T $ modulo the lattice
$ L(t_1,t_2) = \Z t_1 + \Z t_2 $. The coordinates of these elements of $ \Zw $
form an integer matrix with rows $ t_1,t_2,s_1,\dots,s_n $ and four columns.
This matrix determines $ T $, because the edges of $ T $ are the segments of
length $ 1 $ between two vertices. It is called a \tdef{representation} of
$ T $, and the $ s_i $ are its \tdef{seeds} (see \fref{F:example}).
Representations are exact and small, and they are well suited for the
synthesis, the analysis and the storage of tilings
\cite{MedFigSot,SotMedFig,SotWeyMedFig}.

This raises two questions. The first one is: Which pairs $ t_1,t_2 $ occur? For
instance, if a pattern has to repeat itself along a given square, one would
like to know whether there exists a tiling by regular polygons which is
compatible with this square.

The second question comes from the fact that a given equivalence class of
tilings has infinitely many representations. There are several independent
sources of redundancy: the freedom to choose the vertex placed at $ 0 $ and the
edge placed along $ [0,1] $, and to reflect the tiling; the choice of a
sublattice $ L $ of $ \La(T) $; the choice of a basis for $ L $; and finally,
the choice and the order of the seeds. It was proposed in
\cite[\S 9]{SotWeyMedFig} to look for a normal form that eliminates all of this
redundancy, so that two representations could be distinguished simply by
comparing their normal forms.

In this paper, both questions are answered. Given $ t_1 = [a_0,a_1,a_2,a_3] $
and $ t_2 = [b_0,b_1,b_2,b_3] $ in $ \Zw $, let 
\begin{equation*}
    p_{ij} = a_ib_j - a_jb_i\,.
\end{equation*}
We say that $ t_1,t_2 $ are positively oriented if
$ \det(t_1,t_2) = \Im(\bar t_1t_2) > 0 $. If they are linearly independent,
this can be achieved by exchanging them (in a representation, we always assume
that this has been done).

\subsection*{Summary of results}
The answer to the first question is as follows.

\begin{mthm}\label{T:A}
    Let $ t_1,t_2 \in \Zw $ be positively oriented. There exists a tiling $ T $
    such that $ t_1,t_2 \in \La(T) $ if and only if
    \begin{equation*}
        p_{12} = p_{01} + p_{23} \quad \text{and} \quad
            p_{01},p_{02},p_{03},p_{13},p_{23} \geq 0 \,.
    \end{equation*}
    If $ T $ is such a tiling, and has $ n $ vertices, $ m_6 $ hexagons and
    $ m_{12} $ dodecagons modulo $ L(t_1,t_2) $, then
    \begin{equation*}
        n = p_{01} + p_{02} + p_{03} + p_{13} + p_{23} - m_6 - 7m_{12} \,.
    \end{equation*}
    If the above conditions are satisfied and $ p_{01},p_{03},p_{23} > 0 $,
    then there exists a tiling $ T $ for which $ \La(T) = L(t_1,t_2) $.
\end{mthm}

\begin{figure}[htb]
    \includegraphics[width=0.32\textwidth]{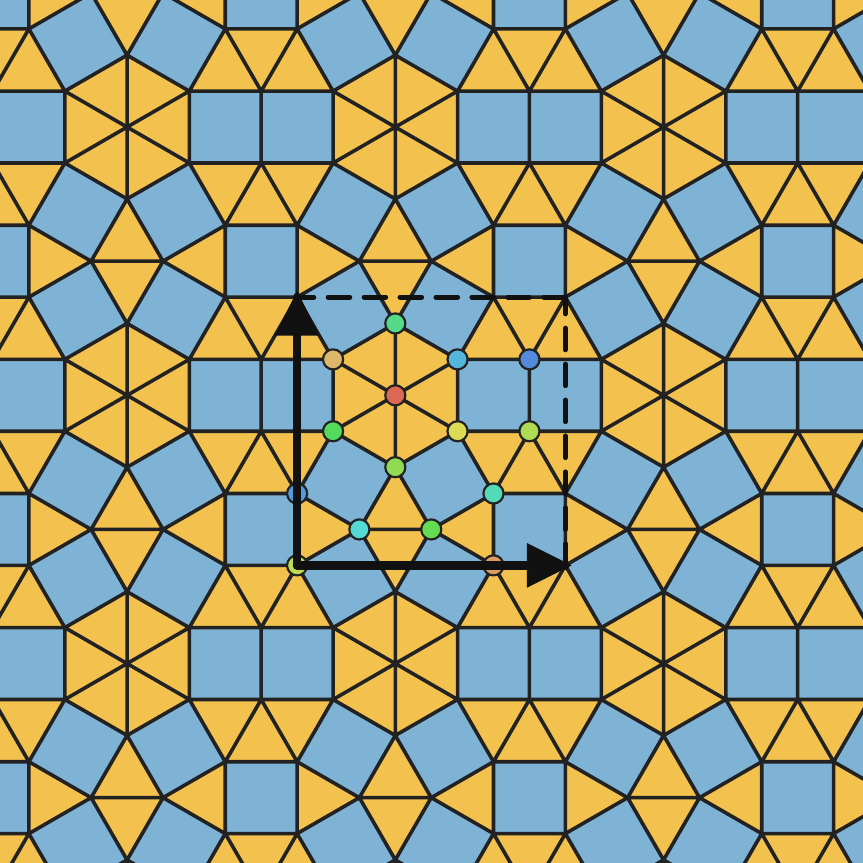}
    \hfill
    \includegraphics[width=0.32\textwidth]{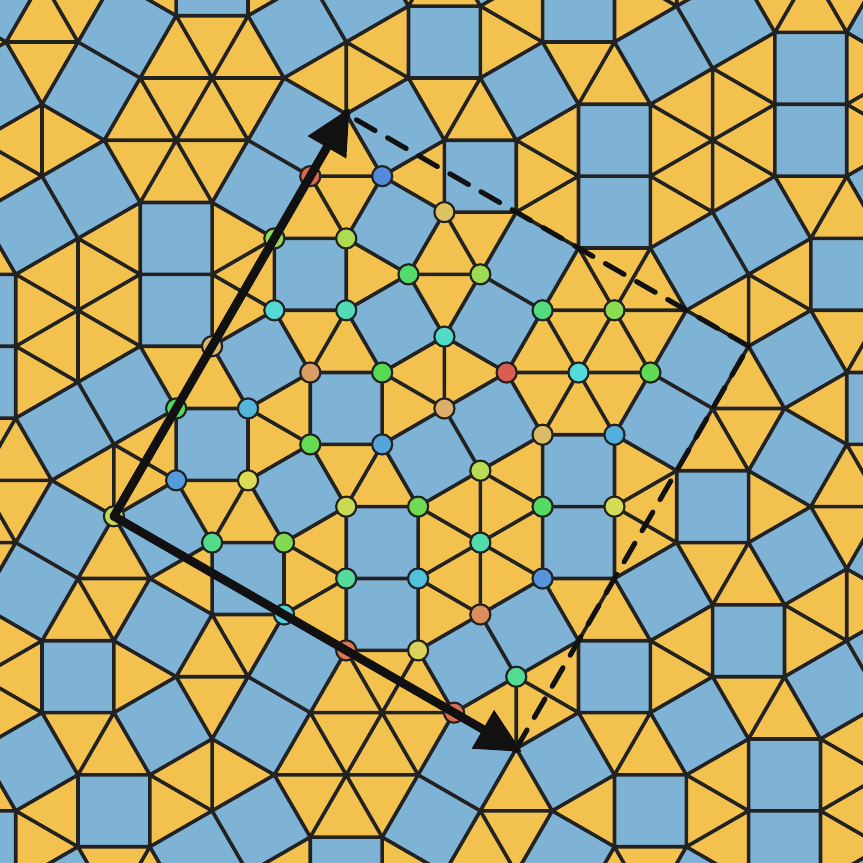}
    \hfill
    \includegraphics[width=0.32\textwidth]{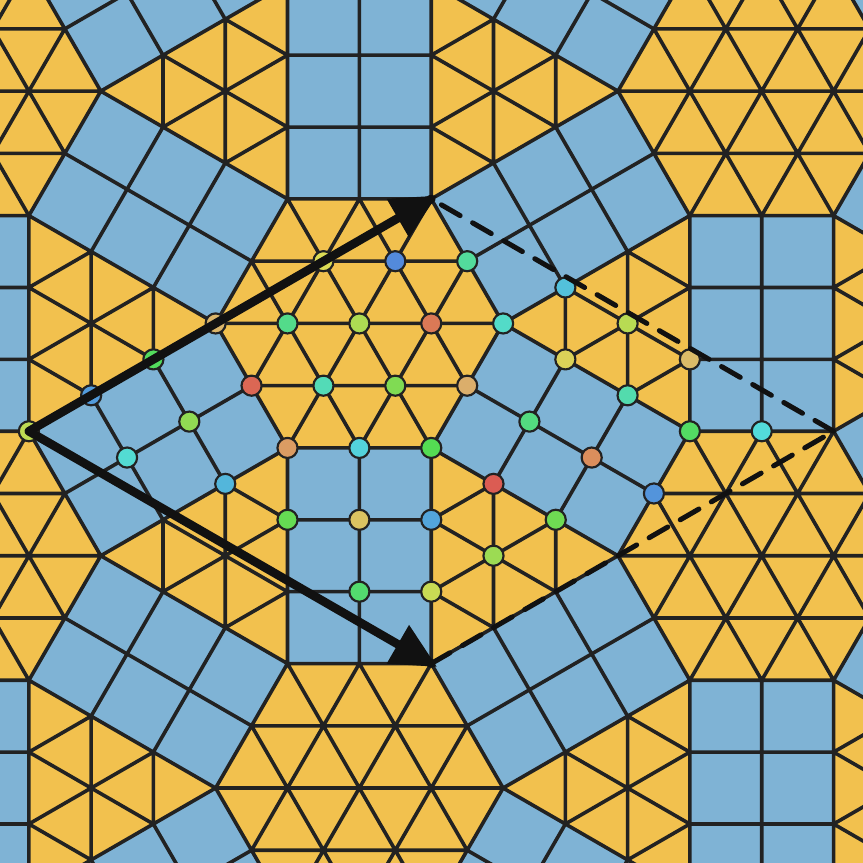}
    \caption{Tilings constructed in the proof of \thmA. The pair $ t_1,t_2 $ is
    respectively $ t,\ii t $ for $ t = [2,2,0,-1] $ and $ t = [4,3,-2,-3] $,
    with $ n = 15 $ and $ n = 45 $; and $ t,\om^2t $ for $ t = [4,3,-2,-3] $,
    with $ n = 39 $.  In all three cases, $ L(t_1,t_2) $ is the translation
    lattice of the tiling.}\label{F:cells}
\end{figure}

Thus, most pairs $ t_1,t_2 $ do not occur, for the first condition is an
equation. In \eref{X:cells}, the conditions are written out for square and for
hexagonal cells; three tilings obtained from the theorem are shown in
\fref{F:cells}. Note that, if $ L = L(t_1,t_2) $, then all tilings by triangles
and squares that are invariant under $ L $ have the same number of vertices
modulo $ L $.

The positivity condition in the last assertion of \thmA cannot be omitted: in
\eref{X:sharp}, we describe a lattice that satisfies the conditions of the
first assertion, but each invariant tiling has further periods. The exceptions
that arise when some of the numbers $ p_{01},p_{03},p_{23} $ vanish are
determined in \pref{P:remaining} and the paragraph after it.

A matrix with $ n+2 $ rows as above, in which $ t_1,t_2 $ are positively
oriented and the seeds are distinct modulo $ L(t_1,t_2) $, is called an
\tdef{abstract representation} if it is not assumed to come from a tiling. It
is \tdef{valid} if it comes from a tiling $ T(R) $, and, in this case, it is
\tdef{minimal} if $ L(t_1,t_2) $ is equal to the translation lattice of
$ T(R) $.

\begin{mthm}\label{T:B}
    There is an algorithm that assigns to each valid representation $ R $ a
    minimal representation $ \NF(R) $ of a tiling equivalent to $ T(R) $, in
    such a way that $ \NF(R) = \NF(R') $ if and only if $ T(R) \sim T(R') $. If
    $ R $ has $ n $ seeds and the absolute values of its entries are at most
    $ M \geq 2 $, then the algorithm needs $ O(n\log n + \log M) $ arithmetic
    operations with integers having $ O(\log M) $ digits. At the same cost, it
    decides whether a given abstract representation is valid, and it finds the
    translation lattice and the symmetry group of $ T(R) $, as well as the
    number of orbits of vertices.
\end{mthm}

\begin{figure}[htb]
    \includegraphics[width=0.32\textwidth]{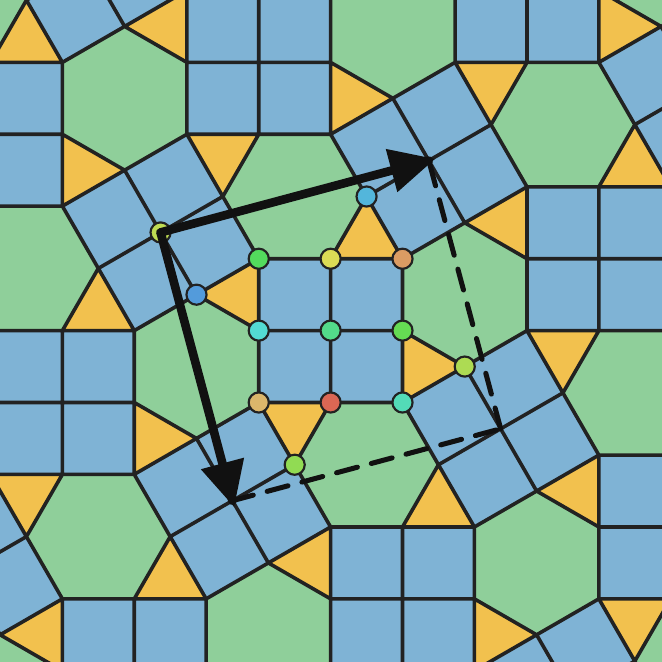}
    \hfill
    \includegraphics[width=0.32\textwidth]{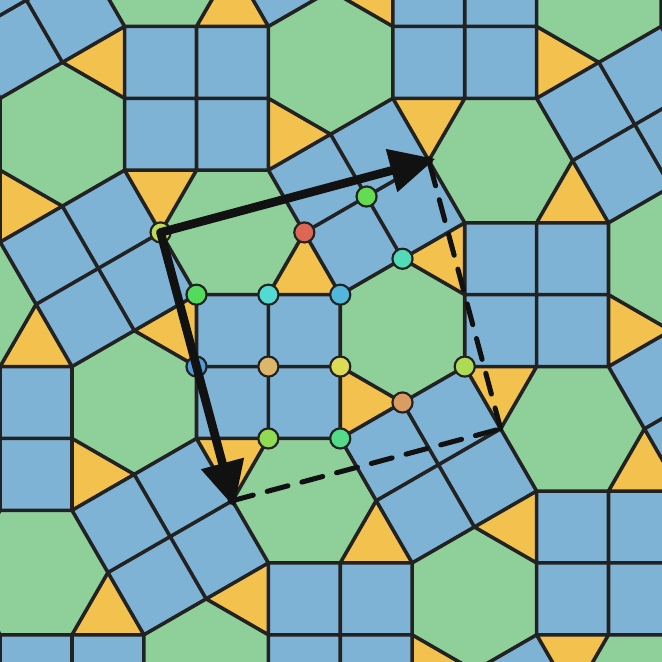}
    \hfill
    \includegraphics[width=0.32\textwidth]{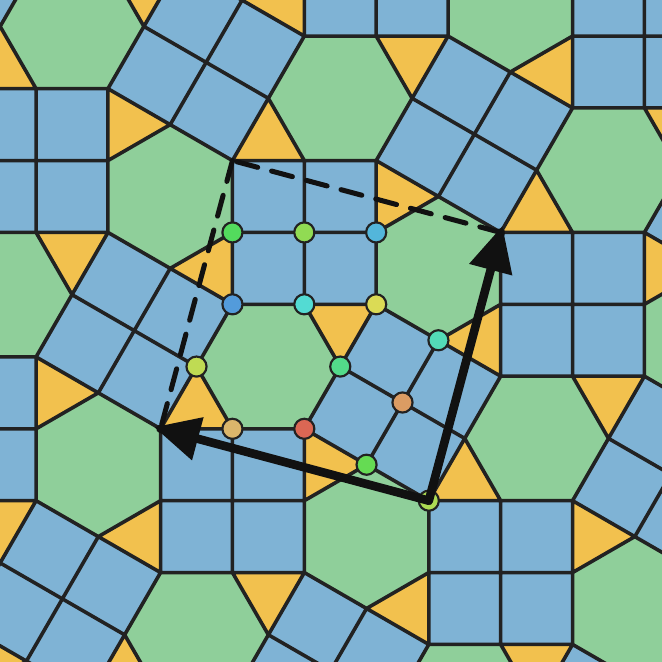}
    \caption{Two distinct representations of equivalent tilings, with
    $ {n = 14} $, and their common normal form (right).}\label{F:same}
\end{figure}

The matrix $ \NF(R) $ is the normal form of $ R $. It is computed by
\aref{A:normal} in \sref{S:normal}. For example, the first two
representations in \fref{F:same} belong to different entries of the collection
\cite{SotMedFigWeb}, but they have the same normal form, hence they are
equivalent. A list of tilings is freed from repetitions by sorting the normal
forms. The method also distinguishes a tiling from its mirror image, if this is
desired (see \rref{R:mirror}).

\subsection*{Sketch of the proofs}
Let us describe the main ideas. The edges of a tiling by triangles and squares
are parallel to powers $ \om^k $, and we call an edge even or odd according to
the parity of $ k $. The sides of a triangle are either all even or all odd,
and a square has two sides of each type. Suppose that all even edges are
contracted to points. Then the triangles with odd sides (if there are any) fit
together to form the regular triangular lattice, each square becomes an edge of
this lattice, and the remaining triangles become points. The tiling can be
recovered if we know the number of squares which were contracted to each edge.
These numbers satisfy a balancing condition at each point of the lattice.

Conversely, any balanced system of weights $ \geq 0 $ on the edges describes
the jumps of the gradient of a convex function which is affine on each
triangle, and one obtains a tiling from the cells of the triangulation and
their images under the subdifferential of this function (see \fref{F:local}).

Therefore, we have to find balanced weights on a finite quotient of the lattice
that lead to the given translations. It turns out that such weights can be
obtained from three walks in the quotient, one in each direction, which start
at the same point and take $ p_{01} $, $ p_{03} $ and $ p_{23} $ steps. The
equation $ p_{12} = p_{01} + p_{23} $ is what is needed for the walks to end at
the same point. If the walks are closed, they sometimes have to be modified in
order to avoid further periods.

The proof of \thmB is based on flags, i.e., triples consisting of a vertex, an
edge and a face which contain one another. Two flags are congruent under the
symmetries of the tiling if and only if the tiling looks the same from both.
Congruence is the coarsest equivalence relation that is compatible with two
simple moves between flags and for which the faces of congruent flags have the
same angle, and such relations are computed efficiently by the methods used to
minimize finite automata \cite{Hop}.

The normal form is the representation obtained by looking at the tiling from a
flag in the first class. In order to choose this class in a way which does not
depend on the given representation, we use a canonical version of partition
refinement due to Berkholz, Bonsma and Grohe \cite{BerBonGro}.

\subsection*{Related results}
The deformation of square-triangle tilings into a regular lattice, together
with lines that keep track of the deformed faces, is a tool in the statistical
physics of random tilings \cite{Wid,Kal,GieNie}. In \cite{SotoThesis}, tilings
by triangles and squares are described by means of labels on the edges of
hexagonal maps on a torus, which are dual to our weights, and, in
\cite{ZhuWang}, the labels which belong to tilings of a related kind are
characterized.

Square-triangle tilings also appear in the combinatorics of Schur functions:
certain tilings of hexagons by triangles, squares and rhombi correspond to the
puzzles which count Littlewood--Richardson coefficients \cite{Pur,ZinJus}. In
this context, the analogue of a system of weights is a honeycomb in the sense
of Knutson and Tao, whose multiplicities satisfy the same balancing condition
\cite[Lemma 3]{KnuTao}, and a puzzle is obtained from it by a construction
similar to ours \cite[\S 5]{KnuTaoWoo}. For puzzles, however, the region is
bounded and the data are prescribed on its boundary, whereas here the data are
the periods.

The necessity of a linear relation between the translations is known to
physicists in a different language: the phason field of a square-triangle
tiling is irrotational \cite{OxbHen}; see also
\cite{ImpJagKalSad,ImpKalSchWidFor}. We have found neither the converse nor the
last assertion of \thmA in the literature.

Symmetries of tilings are treated in \cite{SotWeyMedFig} by testing a finite
list of candidates. We point out in \eref{X:invalid} and \rref{R:keyvertices}
that some of the tests given there need an additional condition.

A different way of encoding periodic tilings is provided by Delaney symbols
(see \cite{DreHus,Del,ZelDelHus}). They determine a tiling up to combinatorial
equivalence, and it is shown in \cite{Del} how to compute minimal images and
canonical forms of symbols in quadratic time. The normal form of this paper is
a representation itself, so that the tiling is recovered immediately from it.
Our method also applies to Delaney symbols and gives a partial answer to a
question in \cite{Del}; see \rref{R:delaney}.

Related problems are the comparison of crystal nets \cite{DelOKe} and of maps
on a fixed surface; in the latter case, isomorphisms can be found in linear
time \cite{KawMohNedZem}. In computational geometry, algorithms for congruences
and symmetries of finite point sets are well known \cite{AltMehWagWel}, and
periodic point sets up to isometry are classified in \cite{AnoKur} by means of
invariants which are built from the neighborhoods of the points.

\subsection*{Outline of the paper}
The definitions are recalled in \sref{S:tilings}. The necessity of the
conditions in \thmA, the formula for $ n $ and the best possible bounds for the
covolume of $ L(t_1,t_2) $ in terms of $ n $ are proved in \sref{S:minors}. The
correspondence between tilings and weights is established in \sref{S:weights},
and the proof of \thmA is completed in \sref{S:lattices}.

The proof of \thmB does not depend on \sref{S:minors}--\sref{S:lattices}. We
decide whether an abstract representation is valid in \sref{S:validity}, study
symmetries by means of flags in \sref{S:flags}, and describe the algorithm in
\sref{S:normal}. The results of computations are in \sref{S:catalogs}; among
them is a list of the tilings by triangles and squares that have at most $ 40 $
vertices modulo their translation lattice and no period of length $ 1 $.
The last section contains some problems.


\section{Tilings and representations}\label{S:tilings}

We begin by recalling the definitions, notation and essential facts that will
be needed. \tit{Most of the definitions are taken from \cite{SotWeyMedFig}},
although some of the terms are different, and ``abstract representation'' has
another meaning there. The fact that a tiling is determined by its vertices is
also stated in \cite{SotWeyMedFig}; we include a proof.

\subsection*{Normalization}
The regular polygons that constitute the faces of a tiling are not required to
be all of the same type (e.g., one face may be a triangle, another a square).
However, a face must be either a triangle, a square, a hexagon, an octagon or a
dodecagon (see \cite[Ch.~2]{GruShe}). If no face of the tiling is an octagon,
then the interior angles of any face are multiples of $ 30^\circ $. On the
other hand, up to equivalence, there exists a single tiling that contains an
octagon as one of its faces; we will ignore this exceptional type of tiling, as
does \cite{SotWeyMedFig}. Let
\begin{equation*}
    \om := \exp \bigg( \frac{\pi \ii}{6} \bigg) = \frac{\sqrt{3}}{2}
        + \frac{\ii}{2} \,,
\end{equation*}
a primitive $ 12 $th root of unity, and let $ \Zw \subs \C $ be the ring that
it generates.

\begin{cvn}\label{D:tiling}
    Since the equivalence relation among tilings already absorbs scale,
    orientation and position, we may, at no cost, replace any tiling by an
    equivalent one which has $ 0 \in \C $ as one of its vertices and the
    segment joining $ 0 $ to $ 1 \in \C $ as one of its edges. Then all edges
    have length $ 1 $ and are parallel to one of the twelve directions
    $ \om^k $ $ (k = 0,\dots,11) $. Moreover, all vertices belong to $ \Zw $,
    since any vertex can be reached from $ 0 $ by traversing a sequence of
    edges. Without loss of generality, \tit{we only consider tilings without
    octagons whose edges have length $ 1 $ and are parallel to powers of
    $ \om $, and whose vertices belong to $ \Zw $.}
\end{cvn}

We do not require $ 0 $ to be a vertex or $ [0,1] $ to be an edge of every
tiling, because the translations that preserve a tiling change when it is
rotated, and, in \thmA, these translations are prescribed.

\subsection*{The ring $ \Zw $ and the vertex set}
\begin{figure}[htb]
    \includegraphics[width=0.72\textwidth]{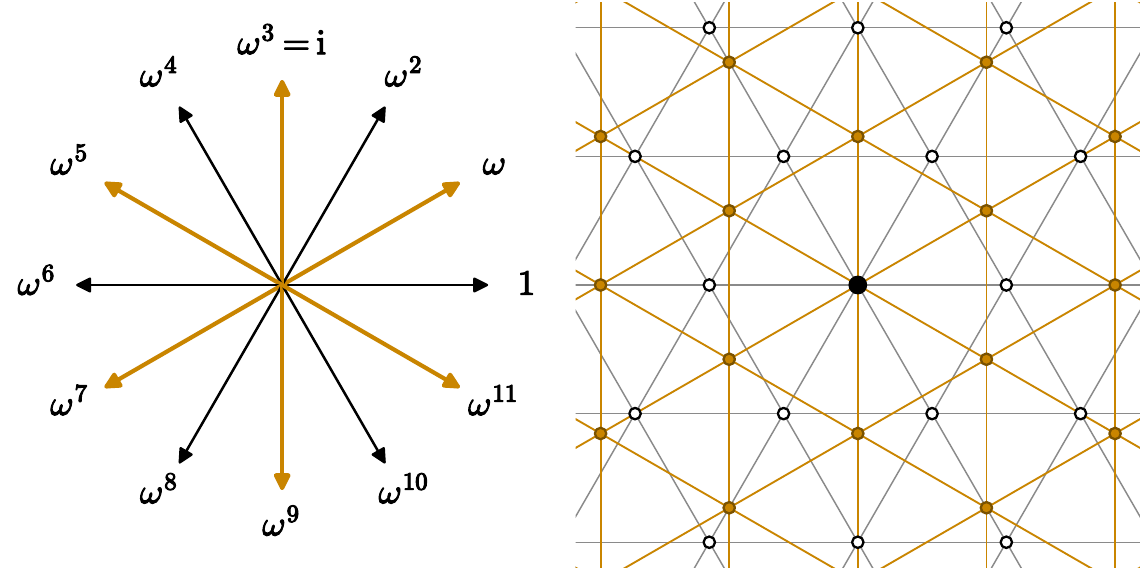}
    \caption{Left: the even powers of $ \om $ (thin arrows) and the odd ones
    (thick arrows). Right: the triangular lattices $ A_0 $ (white points) and
    $ A_1 $ (dark points) near $ 0 $ (black), which is their only common
    point.}\label{F:powers}
\end{figure}

Because the minimal polynomial of $ \om $ is the $ 12 $th cyclotomic polynomial
$ x^4 - x^2 + 1 $, the ring $ \Zw $ is also a free $ \Z $-module of rank $ 4 $,
with canonical basis $ \se{1,\om,\om^2,\om^3} $. Thus, any $ z \in \Zw $ may be
expressed uniquely as
\begin{equation*}
    z = [a_0,a_1,a_2,a_3] := a_0 + a_1\om + a_2\om^2 + a_3\om^3 \qquad
        (a_i \in \Z) \,.
\end{equation*}
We call $ (a_0,a_1,a_2,a_3) $ the \tdef{lattice coordinates} of $ z $. Note
that $ \om^3 = \ii $ and that multiplication by $ \om $ and complex conjugation
are both $ \Z $-linear automorphisms of $ \Zw $. Set
\begin{equation*}
    A_0 := \Z \ds \Z\om^2 \quad \text{and} \quad
        A_1 := \om A_0 = \Z\om \ds \Z\om^3 \,.
\end{equation*}
Then $ \Zw = A_0 \ds A_1 $ and $ \om A_1 = A_0 $. Elements of $ A_0 $ will be
called \tdef{even}, and those of $ A_1 $ \tdef{odd}. Any $ z \in \Zw $ can be
written uniquely as the sum of its even part and its odd part. The power
$ \om^k $ is even or odd according to the parity of $ k $ (see
\fref{F:powers}). Both $ A_0 $ and $ A_1 $ are triangular lattices with minimal
distance $ 1 $, and the vectors of length $ 1 $ in them are the six even powers
and the six odd powers of $ \om $, respectively.

Let $ V(T) \subs \Zw $ denote the \tdef{vertex set} of a tiling $ T $.

\begin{lem}[vertices determine the tiling]\label{L:distance}
    Let $ T $ be a tiling. Then:
    \begin{enumerate}
        \item For two distinct vertices of $ T $, each of the following
            conditions is equivalent to their being adjacent:
        \begin{enumerate}
            \item [(i)] The distance between them is at most $ 1 $.
            \item [(ii)] The distance between them is exactly $ 1 $.
            \item [(iii)] Their difference is a power of $ \om $.
        \end{enumerate}
        \item The vertex set $ V(T) $ determines $ T $.
        \item If an isometry of the plane maps $ V(T) $ onto $ V(T') $ for a
            tiling $ T' $, then it maps $ T $ onto $ T' $. In particular, an
            isometry that maps $ V(T) $ onto itself maps $ T $ onto itself.
    \end{enumerate}
\end{lem}

\begin{proof}
    To prove (a), first note that if two vertices are adjacent, then (iii)
    holds by \rref{D:tiling}. It is also clear that (iii) $ \Rar $ (ii)
    $ \Rar $ (i), so it suffices to prove that (i) implies that the vertices
    are adjacent.

    In a regular polygon with sides of length $ 1 $, every diagonal is longer
    than $ 1 $, and the sides not incident to a given vertex are at least
    $ \sqrt{3}/2 $ away from it (the triangle being the extreme case).

    Let $ u \neq v $ be vertices with $ \abs{u-v} \leq 1 $, and follow the
    segment $ [u,v] $ from $ u $. If it runs along an edge, then $ v $ is the
    other end of that edge, since the tiling is edge-to-edge.

    Otherwise, $ [u,v] $ enters the interior of some face $ F $ having $ u $ as
    one of its vertices. If the whole segment stays in $ F $, then $ v $ is a
    vertex of $ F $, again because the tiling is edge-to-edge, so $ [u,v] $
    would be a diagonal of length $ \leq 1 $, a contradiction. If $ [u,v] $ is
    not completely contained in $ F $, it covers a distance of at least
    $ \sqrt{3}/2 $ inside $ F $ before leaving. But the same reasoning,
    starting from $ v $, yields a subsegment of length at least $ \sqrt{3}/2 $
    inside a face $ G \neq F $ with vertex $ v $. Since $ F $ and $ G $ do not
    overlap, neither do the two stretches, so $ \abs{u-v} \geq \sqrt{3} > 1 $,
    which is again a contradiction. This completes the proof of (a).

    Now by (a), the edges of $ T $ are exactly the segments joining vertices at
    distance $ 1 $, hence $ V(T) $ determines the edges. The faces, in turn,
    are the regions bounded by the edges, proving (b). Part (c) is proved in
    the same way: an isometry preserves distances, hence if it maps $ V(T) $
    onto $ V(T') $, then it maps the edges of $ T $ onto those of $ T' $, and
    hence also the faces.
\end{proof}

\subsection*{Symmetry and the translation lattice}
We denote by $ \Sym(T) $ the \tdef{symmetry group} of the tiling $ T $,
consisting of all isometries of the plane that map the tiling to itself, vertex
to vertex, edge to edge and face to face. The translations that preserve $ T $
form a subgroup of the symmetry group,
\begin{equation*}
    \La(T) := \set{\tau \in \Zw}{V(T) + \tau = V(T)} \,,
\end{equation*}
called its \tdef{translation lattice}. Its elements are the \tdef{translational
symmetries}, or \tdef{periods}, of $ T $. By the periodicity and discreteness
of the tiling, $ \La(T) $ has rank $ 2 $.

More generally, given $ t_1,t_2 \in \Zw $ which are linearly independent (as
always, over $ \R $), we will write
\begin{equation*}
    L(t_1,t_2) := \Z t_1 + \Z t_2
\end{equation*}
for the lattice that they generate. Let
\begin{equation*}
    \gen{z,w} := \Re(\bar zw) \quad \text{and} \quad \det(z,w) := \Im(\bar zw)
        \qquad (z,w \in \C)
\end{equation*}
denote the inner product and the signed area of the parallelogram spanned by
$ z $ and $ w $. We say that the pair $ t_1,t_2 $ is \tdef{positively oriented}
if $ \det(t_1,t_2) > 0 $.

\subsection*{Fundamental cells, seeds and representations}
Let $ t_1 $ and $ t_2 $ in $ \Zw $ be two translational symmetries of a tiling
$ T $ that are positively oriented. That is, take any two independent elements
of $ \La(T) $, not necessarily constituting a basis for the latter, in the
appropriate order. The \tdef{fundamental cell} associated to this pair is the
half-open parallelogram that they span:
\begin{equation*}
    P = P(t_1,t_2) := \set{\la_1 t_1 + \la_2 t_2}{\la_1,\la_2 \in [0,1)} \,.
\end{equation*}
Since the translates of $ P $ by the lattice $ L = L(t_1,t_2) $ tile the plane
without overlaps, $ P $ meets every coset of $ L $ in exactly one point. The
\tdef{remainder} $ \rem_L(z) $ of a point $ z \in \C $ is the unique
representative of the coset $ z + L $ in $ P $: if
$ z = \la_1 t_1 + \la_2 t_2 $, then
\begin{equation}\label{E:remainder}
    \rem_L(z) := z - \flo{\la_1}\,t_1 - \flo{\la_2}\,t_2 \qquad
        (\la_1,\la_2 \in \R) \,.
\end{equation}
Note that $ \rem_L $ depends not only on $ L $, but also on the choice of a
basis for $ L $ (which will always be clear from the context). The real numbers
$ \la_1,\la_2 $ are called the \tdef{grid coordinates} of $ z $. By linearity,
\begin{equation}\label{E:grid}
    \la_1 = \frac{\det(z,t_2)}{\det(t_1,t_2)} \quad \text{and} \quad
        \la_2 = \frac{\det(t_1,z)}{\det(t_1,t_2)} \,.
\end{equation}

Now define the \tdef{seeds} associated to this choice of the two translations
as the set of all vertices of $ T $ contained in the fundamental cell:
\begin{equation*}
    S := V(T) \cap P \,.
\end{equation*}
Then $ V(T) $ is the disjoint union of the translates of $ S $ by $ L $, so
that the data $ (t_1,t_2,S) $ determine the tiling completely
(\ref{L:distance}\,(b)). This triple $ R = (t_1,t_2,S) $ is called a
\tdef{representation} of the tiling, as proposed and studied in
\cite[\S 3]{SotWeyMedFig}. Concretely, such a representation $ R $ is encoded
as a $ (2+n) \x 4 $ matrix whose rows consist of the lattice coordinates of
$ t_1 $, $ t_2 $ and the $ n $ seeds that they determine; see \fref{F:example}.

\subsection*{Abstract representations}
It is convenient to forget the tiling, and to admit seeds outside of the
fundamental cell. An \tdef{abstract representation} is a triple
$ R = (t_1,t_2,S) $ such that:
\begin{enumerate}
    \item [(i)] $ t_1,t_2 \in \Zw $ are positively oriented;
    \item [(ii)] $ S = \se{s_1,\dots,s_n} \subs \Zw $ is a finite nonempty set
        whose elements are distinct modulo $ L(t_1,t_2) $.
\end{enumerate}
If $ t_1,t_2 $ are linearly independent, then (i) can be achieved by exchanging
them. No relation to a tiling is assumed, and $ R $ is encoded as a matrix in
the same way as before. Writing $ L = L(t_1,t_2) $, the vertex set associated
to $ R $ is
\begin{equation*}
    V(R) := \bdu_{s \in S} (s + L) \subs \Zw \,.
\end{equation*}
We say that $ R $ is \tdef{valid} if $ V(R) = V(T) $ for some tiling $ T $,
which is then denoted by $ T(R) $. In this case, we also call $ R $ a
representation of $ T(R) $: one obtains a representation as above, with
$ S \subs P(t_1,t_2) $, by replacing each seed by its remainder.

\subsection*{Fullness and covolume}
We say that $ \se{t_1,t_2} $ is a \tdef{full basis} for the tiling $ T $ if
$ L(t_1,t_2) = \La(T) $, or, equivalently, if they are translational symmetries
and every such symmetry is an integer linear combination of $ t_1,t_2 $. A
representation of $ T $ is \tdef{minimal} when its pair of translations is a
full basis.

The area $ \abs{\det(t_1,t_2)} $ of the fundamental cell depends only on the
lattice $ L = L(t_1,t_2) $. It is called the \tdef{covolume} of $ L $ and will
be denoted by $ \covol(L) $. Similarly, the number $ n $ of seeds coincides
with the number of $ L $-orbits of $ V(T) $. We set
$ \covol(T) := \covol(\La(T)) $ and denote by
\begin{equation*}
    \nu(T) := \abs{V(T)/\La(T)}
\end{equation*}
the \tdef{minimal seed count} of the tiling. If $ k $ is the index of $ L $ in
$ \La(T) $, then $ \covol(L) = k\covol(T) $ and $ n = k\?\nu(T) $. Therefore, a
full basis does minimize both the area of the fundamental cell and the number
of seeds, among all pairs of independent translations in $ \La(T) $. It is in
this sense that the representation that it defines is minimal.

\subsection*{The group of compatible isometries}
Let $ \Dtwelve $ be the dihedral group of order $ 24 $, generated by the
reflection $ z \mapsto \bar z $ and the rotation $ z \mapsto \om z $. Let
\begin{equation*}
    \Ga := \Dtwelve \ltimes \Zw \,,
\end{equation*}
where the action of an arbitrary element $ g \in \Ga $ on $ \C $ is given by
\begin{equation}\label{E:action}
    g(z) = \rho(z) + \tau \qquad
        \big( z \in \C,\ \rho \in \Dtwelve,\ \tau \in \Zw \big) \,.
\end{equation}
The elements of $ \Ga $ will be called \tdef{compatible isometries}.

\begin{lem}\label{L:isometry}
    Two tilings are equivalent if and only if their vertex sets are related by
    an element of $ \Ga $. More precisely, any similarity of the plane that
    takes a tiling to a tiling belongs to $ \Ga $.
\end{lem}
\begin{proof}
    Suppose that a similarity $ h $ takes $ T $ to $ T' $. Since the edges of
    both tilings have length $ 1 $, $ h $ must actually be an isometry, so it
    is either of the form
    \begin{equation*}
        h(z) = uz + \tau \qquad \text{or} \qquad h(z) = u\bar z + \tau \qquad
            (z \in \C) \,,
    \end{equation*}
    for some $ u,\tau \in \C $ with $ \abs{u} = 1 $. Let $ v $ and
    $ v + \om^k $ be adjacent vertices of $ T $. Then $ h $ maps them to
    adjacent vertices of $ T' $, hence $ h(v + \om^k) - h(v) $ is a power of
    $ \om $ by \rref{D:tiling}. This difference is $ u\om^k $ or $ u\om^{-k} $,
    so that $ u $ is also a power of $ \om $. As $ v $ and $ h(v) $ belong to
    $ \Zw $, so does $ \tau $. Therefore, $ h \in \Ga $. The converse follows
    from (\ref{L:distance}\,(c)), since any element of $ \Ga $ is an isometry.
\end{proof}

\subsection*{The minors}
Recall that $ p_{ij} = a_ib_j - a_jb_i $ for $ t_1 = [a_0,a_1,a_2,a_3] $ and
$ t_2 = [b_0,b_1,b_2,b_3] $. These numbers satisfy the Pl\"ucker relation
\begin{equation}\label{E:pluecker}
    p_{01}p_{23} - p_{02}p_{13} + p_{03}p_{12} = 0 \,,
\end{equation}
and those with $ i < j $ change only by a common sign when another basis of
$ L = L(t_1,t_2) $ is chosen. If $ t_1,t_2 $ are positively oriented, then
expanding $ \det(t_1,t_2) = \Im(\bar t_1t_2) $ gives
\begin{equation}\label{E:area}
    \covol(L) = \tfrac{\sqrt{3}}{2}(p_{02} + p_{13}) + p_{03} +
    \tfrac{1}{2}(p_{01} + p_{12} + p_{23}) \,.
\end{equation}


\section{The minors of a pair of periods}\label{S:minors}

Throughout this section, $ T $ is a tiling, $ t_1,t_2 \in \La(T) $ are
positively oriented periods and $ L = L(t_1,t_2) \sube \La(T) $. All numbers of
faces, vertices and so on are counted modulo $ L $. In particular, the number
of vertices is the number $ n $ of seeds of a representation $ (t_1,t_2,S) $ of
$ T $. We denote by $ m_k $ the number of $ k $-gons, where
$ k \in \se{3,4,6,12} $.

\begin{figure}[htb]
    \includegraphics[width=0.92\textwidth]{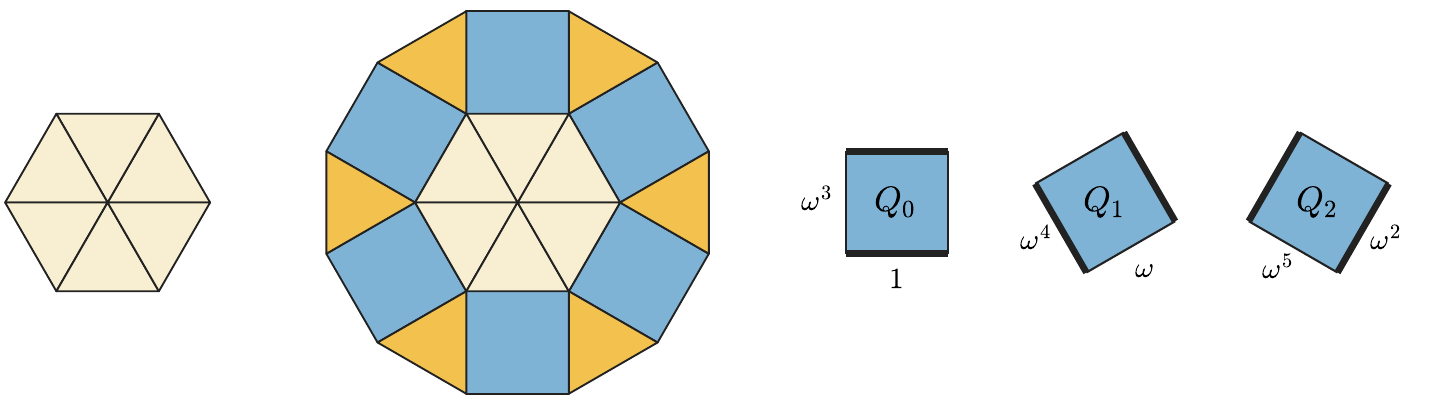}
    \caption{The division of a hexagon and of a dodecagon, and the three kinds
    of squares, counted by $ Q_0 $, $ Q_1 $ and $ Q_2 $. The odd triangles are
    dark and the even ones are light. In the squares, the even sides are drawn
    with thick lines.}\label{F:division}
\end{figure}

A hexagon of $ T $ can be divided into six triangles, and a dodecagon into six
squares and twelve triangles, by means of a hexagon with side $ 1 $ and the
same center: there is a square on each side of the hexagon, and a triangle
between any two consecutive squares (see \fref{F:division}). All dodecagons of
$ T $ are translates of each other; we divide them all in the same way, using
the central hexagon with even sides.

Let $ T' $ be the resulting tiling by triangles and squares. It still satisfies
the conditions of \rref{D:tiling} and it is invariant under $ L $. The sides of
a triangle of $ T' $ are either all even or all odd; accordingly, we call the
triangle even or odd. A square has two even and two odd sides.

\begin{prp}[minors and numbers of faces]\label{P:minors}
    Let $ N_0 $ and $ N_1 $ be the numbers of even and of odd triangles of
    $ T' $, and, for $ j = 0,1,2 $, let $ Q_j $ be the number of squares of
    $ T' $ whose sides are parallel to $ \om^j $ and $ \om^{j+3} $. Then
    \begin{equation*}
        p_{02} = \tfrac{1}{2}N_0\,,\quad p_{13} = \tfrac{1}{2}N_1\,,\quad
        p_{03} = Q_0\,,\quad p_{01} = Q_1\,,\quad p_{23} = Q_2\,,\quad p_{12} =
        Q_1+Q_2 \,.
    \end{equation*}
\end{prp}
\begin{proof}
    Let $ \vphi \colon \C \to \R^4 $ be the continuous map which takes a vertex
    of $ T' $ to its lattice coordinates and which is affine on every face of
    $ T' $. It exists because the vertices of a square of $ T' $ are of the
    form $ v,v+u,v+u+w,v+w $, and the passage from $ \Zw $ to lattice
    coordinates is additive, so that
    $ \vphi(v+u+w) = \vphi(v+u) + \vphi(v+w) - \vphi(v) $. Let
    $ \vphi^0 \colon \C \to \R^4 $ be the $ \R $-linear map which takes $ t_1 $
    and $ t_2 $ to their lattice coordinates. Then
    $ \vphi(z+t) = \vphi(z) + \vphi^0(t) $ for all $ t \in L $. Therefore,
    $ \chi := \vphi - \vphi^0 $ is invariant under $ L $.

    On each face,
    \begin{equation*}
        d\vphi_i \we d\vphi_j - d\vphi^0_i \we d\vphi^0_j = d\eta\,,\quad
            \text{where }\eta :=
        \chi_i\,d\vphi_j - \chi_j\,d\vphi^0_i \,.
    \end{equation*}
    The form $ \eta $ is invariant under $ L $, and its restriction to an edge
    of $ T' $ depends only on the values of $ \vphi $ and $ \vphi^0 $ along
    this edge. Choose faces $ F_1,\dots,F_N $ which represent the faces of
    $ T' $ modulo $ L $. By Stokes' theorem, the sum of the integrals of
    $ d\eta $ over the $ F_r $ is a sum of integrals of $ \eta $ over edges in
    which each edge, modulo $ L $, occurs twice, with opposite orientations.
    Hence, it vanishes. On the other hand, $ d\vphi^0_i \we d\vphi^0_j $ is a
    constant multiple of the area form, its value at $ (t_1,t_2) $ is
    $ p_{ij} $, and the total area of $ F_1,\dots,F_N $ is that of the
    fundamental cell $ P(t_1,t_2) $. We conclude that
    \begin{equation}\label{E:integral}
        p_{ij} = \sum_{r=1}^N \int_{F_r} d\vphi_i \we d\vphi_j \,.
    \end{equation}

    Let $ u,w \in \Zw $ be consecutive sides of a face $ F $ issuing from a
    vertex, so that $ u,w $ are positively oriented, and let $ u_i,w_i $ be
    their lattice coordinates. The integral over $ F $ in \eqref{E:integral} is
    $ \frac{1}{2}(u_iw_j - u_jw_i) $ if $ F $ is a triangle, and
    $ u_iw_j - u_jw_i $ if $ F $ is a square.

    For an even triangle, we may take $ (u,w) = (\om^k,\om^{k+2}) $ with $ k $
    even. In $ \Wedge^2\Zw $,
    \begin{equation*}
        \om^k \we \om^{k+2} = \om^{k+2} \we \om^{k+4} \,,
    \end{equation*}
    since $ \om^{k+4} = \om^{k+2} - \om^k $. Hence, all even triangles
    contribute as $ \frac{1}{2}(1 \we \om^2) $, i.e., $ \frac{1}{2} $ to
    $ p_{02} $ and $ 0 $ to the other minors. In the same way, an odd triangle
    contributes $ \frac{1}{2} $ to $ p_{13} $ and nothing else.

    A square contributes $ \om^j \we \om^{j+3} $ with $ j \in \se{0,1,2} $,
    because $ \om^{j+3} \we \om^{j+6} = \om^j \we \om^{j+3} $. Now
    \begin{equation*}
        \om \we \om^4 = \om \we (\om^2 - 1) = 1 \we \om + \om \we \om^2\,,\quad
        \om^2 \we \om^5 = \om^2 \we (\om^3 - \om) = \om \we \om^2 + \om^2
            \we \om^3 \,.
    \end{equation*}
    Hence, squares with $ j = 0 $ contribute $ 1 $ to $ p_{03} $; squares with
    $ j = 1 $ contribute $ 1 $ to $ p_{01} $ and $ p_{12} $; and squares with
    $ j=2 $ contribute $ 1 $ to $ p_{12} $ and $ p_{23} $.
\end{proof}

\begin{crl}[necessary conditions]\label{C:necessary}
    Let $ T $ be a tiling and let $ t_1,t_2 \in \La(T) $ be positively
    oriented. Then
    \begin{equation}\label{E:conditions}
        p_{12} = p_{01} + p_{23} \quad \text{and} \quad
        p_{01},p_{02},p_{03},p_{13},p_{23} \geq 0 \,.
    \end{equation}
    If $ T $ has $ n $ vertices, $ m_6 $ hexagons and $ m_{12} $ dodecagons
    modulo $ L(t_1,t_2) $, then
    \begin{equation}\label{E:n}
        n = p_{01} + p_{02} + p_{03} + p_{13} + p_{23} - m_6 - 7m_{12} \,.
    \end{equation}
\end{crl}
\begin{proof}
    The first assertion is clear from \pref{P:minors}. The sum of the angles
    around a vertex is $ 2\pi $ and the sum of the angles of a $ k $-gon is
    $ (k-2)\pi $. Hence,
    \begin{equation*}
        n = \tfrac{1}{2}m_3 + m_4 + 2m_6 + 5m_{12} \,.
    \end{equation*}
    By construction, $ N_0 + N_1 = m_3 + 6m_6 + 12m_{12} $ and
    $ Q_0+Q_1+Q_2 = m_4 + 6m_{12} $. Thus,
    $ p_{02} + p_{13} = \frac{1}{2}m_3 + 3m_6 + 6m_{12} $ and
    $ p_{01} + p_{03} + p_{23} = m_4 + 6m_{12} $, which gives \eqref{E:n}.
\end{proof}

By \eqref{E:pluecker}, the equation in \eqref{E:conditions} implies that
\begin{equation}\label{E:product}
    p_{02}p_{13} = p_{01}p_{03} + p_{01}p_{23} + p_{03}p_{23} \,.
\end{equation}

\begin{rmk}[the irrotational property]\label{R:conjugate}
    Let $ z \mapsto z^* $ be the automorphism of the ring $ \Zw $ with
    $ \om^* = \om^5 $. It fixes $ \ii $ and takes $ \sqrt{3} $ to
    $ -\sqrt{3} $. Expanding the products, one finds that
    \begin{equation*}
        t_1t_2^* - t_2t_1^* = \sqrt{3}\,\big( p_{12} - p_{01} - p_{23} \big) +
        \ii\sqrt{3}\,\big( p_{13} - p_{02} \big) \,.
    \end{equation*}
    Therefore, the equation in \eqref{E:conditions} says that
    $ t_1t_2^* - t_2t_1^* $ is purely imaginary. For tilings by triangles and
    squares, this is known in the literature on quasicrystals as the
    irrotational property of the phason field \cite[Section II.B]{OxbHen}, or
    as the symmetry of the hyperslope matrix
    \cite{ImpJagKalSad,ImpKalSchWidFor}. The identity \eqref{E:product} is, by
    \pref{P:minors}, the relation of Nienhuis between the fractions of the
    plane which are covered by the squares of each of the three directions and
    by the even and the odd triangles; see \cite[(6)]{ImpJagKalSad}. In
    \cite{OxbHen} and \cite{ImpJagKalSad}, the tiling is given, and the
    question of which lattices occur is not considered.
\end{rmk}

We conclude this section with bounds for the covolume in terms of the number of
seeds, in which the constants are the best possible ones. For tilings by
triangles and squares, it is observed in \cite[\S 5]{SotWeyMedFig} that
$ \covol(L) \leq n \leq 2\covol(L) $.

\begin{prp}[covolume and number of seeds]\label{P:area}
    Let $ n $ be the number of vertices of $ T $ modulo $ L $. Then
    \begin{equation*}
        \frac{\sqrt{3}}{2}\,n \leq \covol(L) \leq \frac{12 + 7\sqrt{3}}{12}\,n
            \,.
    \end{equation*}
    Equality holds on the left if and only if all faces are triangles, and on
    the right if and only if one triangle and two dodecagons meet at every
    vertex. Moreover:
    \begin{enumerate}
        \item If $ T $ has no dodecagons, then
            $ \covol(L) \leq \frac{3\sqrt{3}}{4}\,n $, with equality if and
            only if all faces are hexagons.
        \item If $ T $ is a tiling by triangles and squares, then
            $ \covol(L) \leq n $, with equality if and only if all faces are
            squares.
    \end{enumerate}
\end{prp}
\begin{proof}
    As in the proof of \cref{C:necessary},
    $ n = \frac{1}{2}m_3 + m_4 + 2m_6 + 5m_{12} $. The areas of a triangle, a
    square, a hexagon and a dodecagon with sides of length $ 1 $ are
    $ \frac{\sqrt{3}}{4} $, $ 1 $, $ \frac{3\sqrt{3}}{2} $ and
    $ 3(2+\sqrt{3}) $. Hence,
    \begin{equation*}
        \covol(L) = \tfrac{\sqrt{3}}{2} \cdot \tfrac{1}{2}m_3 + 1 \cdot m_4 +
        \tfrac{3\sqrt{3}}{4} \cdot 2m_6 + \tfrac{3(2+\sqrt{3})}{5} \cdot
        5m_{12} \,.
    \end{equation*}
    Thus, $ \covol(L)/n $ is a weighted mean of the numbers
    $ \frac{\sqrt{3}}{2} < 1 < \frac{3\sqrt{3}}{4} < \frac{3(2+\sqrt{3})}{5} $.
    This proves the inequality on the left, (a) and (b).

    Let $ n_i $ be the number of vertices modulo $ L $ that belong to exactly
    $ i $ dodecagons. The angles of a dodecagon are $ 150^\circ $, and the ones
    of the other faces are $ 60^\circ $, $ 90^\circ $ or $ 120^\circ $. Hence,
    $ n = n_0 + n_1 + n_2 $, and a vertex of two dodecagons also belongs to a
    triangle. No translation in $ L \ssm \se{0} $ preserves a face, hence
    $ 12m_{12} = n_1 + 2n_2 $ and $ 3m_3 \geq n_2 $. Since
    $ m_4 + 2m_6 = n - \frac{1}{2}m_3 - 5m_{12} $,
    \begin{align*}
        \covol(L) &\leq \tfrac{\sqrt{3}}{4}m_3 +
        \tfrac{3\sqrt{3}}{4}\big( n - \tfrac{1}{2}m_3 - 5m_{12} \big) +
        3(2+\sqrt{3})m_{12} \\
        &= \tfrac{3\sqrt{3}}{4}n - \tfrac{\sqrt{3}}{8}m_3 +
        \big( 6 - \tfrac{3\sqrt{3}}{4} \big)m_{12} \\
        &\leq \tfrac{3\sqrt{3}}{4}n_0 + \tfrac{8+11\sqrt{3}}{16}n_1 +
        \tfrac{12+7\sqrt{3}}{12}n_2 \,.
    \end{align*}
    The last coefficient is the largest one. This proves the inequality on the
    right. Equality implies that $ n = n_2 $; conversely, if $ n = n_2 $, then
    $ m_4 = m_6 = 0 $ and $ 3m_3 = n_2 $, and equality holds.
\end{proof}

The bounds are attained by the three regular tilings and by the Archimedean
tiling in which one triangle and two dodecagons meet at each vertex. In
particular, the quotient $ n/\covol(L) = \nu(T)/\covol(T) $ always lies between
$ 0.497 $ and $ 1.155 $.


\section{Tilings by triangles and squares from weights}\label{S:weights}

Let
\begin{equation*}
    \eps_1 := \om\,,\quad \eps_2 := \om^5\,,\quad \eps_3 := \om^9 \,,
\end{equation*}
so that $ \eps_1 + \eps_2 + \eps_3 = 0 $. These vectors are odd, and
$ \ii\eps_1 = \om^4 $, $ \ii\eps_2 = \om^8 $, $ \ii\eps_3 = 1 $ are even. Let
$ \De(A_1) $ be the triangulation of the plane by the triangles with side $ 1 $
and vertices in $ A_1 $. Its edges are the segments $ e_j(x) := [x,x+\eps_j] $
with $ x \in A_1 $ and $ j = 1,2,3 $. Let $ \De(A_0) $ be the analogous
triangulation with vertex set $ A_0 $.

\begin{dfn}\label{D:weight}
    Let $ L_1 $ be a subgroup of finite index of $ A_1 $. A \tdef{weight} on
    $ A_1/L_1 $ is a triple $ W = (W_1,W_2,W_3) $ of functions
    $ W_j \colon A_1/L_1 \to \Z $ with values $ \geq 0 $, such that
    \begin{equation}\label{E:balance}
        W_j(x) - W_j(x - \eps_j) \quad
            \text{does not depend on } j \in \se{1,2,3} \,,
    \end{equation}
    for every $ x $. We write $ \abs{W_j} := \sum_x W_j(x) $, where $ x $
    ranges over $ A_1/L_1 $, and we also regard $ W_j $ as a function on
    $ A_1 $ that is invariant under $ L_1 $.
\end{dfn}

We think of $ W_j(x) $ as the weight of the edge $ e_j(x) $.

\begin{prp}[from weights to tilings]\label{P:weights}
    Let $ W $ be a weight on $ A_1/L_1 $, and let $ h $ be the index of $ L_1 $
    in $ A_1 $. There exist a tiling $ T_W $ and a homomorphism
    $ \ga \colon L_1 \to A_0 $ with the following properties.
    \begin{enumerate}
        \item The group $ L_W := \set{\ell + \ga(\ell)}{\ell \in L_1} $ is a
            lattice in $ \C $, and $ L_W \sube \La(T_W) $.
        \item All faces of $ T_W $ are triangles or squares. Modulo $ L_W $,
            there are $ 2h $ odd triangles and, for each $ j $, exactly
            $ \abs{W_j} $ squares with sides parallel to $ \eps_j $ and
            $ \ii\eps_j $.
        \item Let $ x \in A_1 $ and $ y \in A_0 $. If $ x + y \in \La(T_W) $,
            then $ W_j(z+x) = W_j(z) $ for all $ z $ and $ j $. Conversely, if
            $ W_j(z+x) = W_j(z) $ for all $ z $ and $ j $, then
            $ x + y' \in \La(T_W) $ for some $ y' \in A_0 $.
        \item Two elements of $ \La(T_W) $ having the same odd part are equal.
    \end{enumerate}
\end{prp}

\begin{figure}[htb]
    \includegraphics[width=0.92\textwidth]{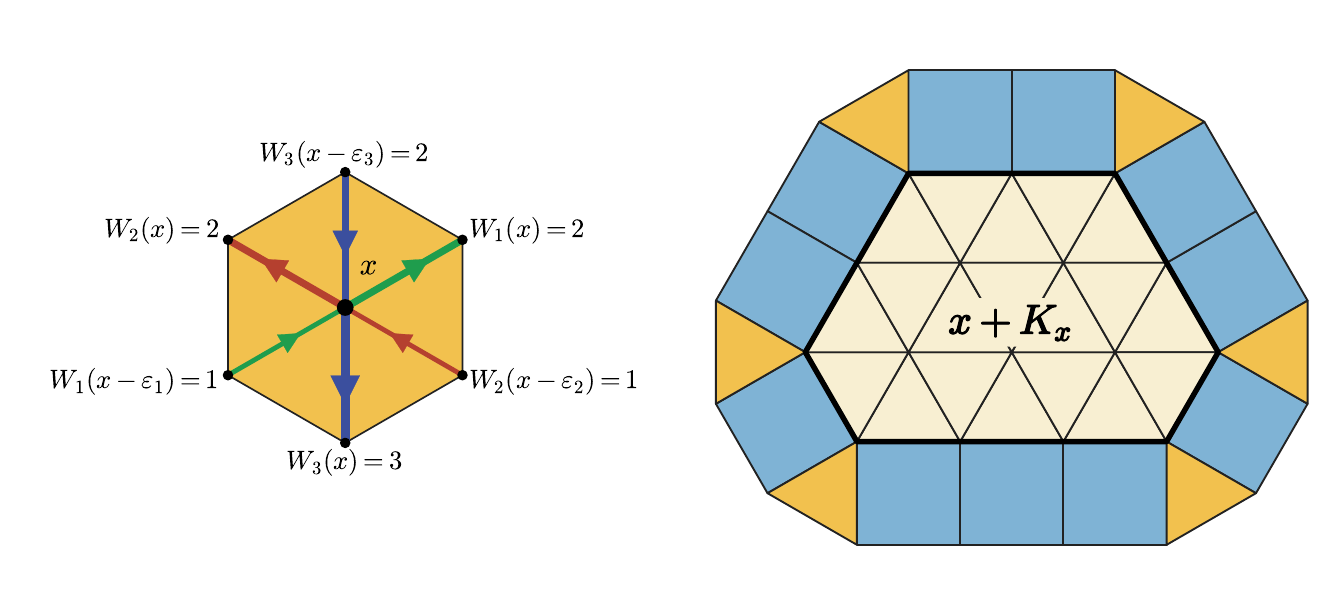}
    \caption{Left: the six triangles of $ \De(A_1) $ around a point $ x $. In
    each of the three directions, the weight of the outgoing edge minus that of
    the incoming one is $ 1 $. Right: the corresponding part of $ T_W $. The
    hexagon $ x + K_x $, which is defined in Step 3 of the proof, is divided
    into even triangles.}\label{F:local}
\end{figure}

The idea is to insert a strip of $ W_j(x) $ squares along each edge $ e_j(x) $
of $ \De(A_1) $. This moves the triangles apart and opens a polygon with even
sides at each vertex. In order to see that the pieces fit together, we realize
the strips and the polygons by means of a convex function. The situation near a
point $ x $ is shown in \fref{F:local}.

\begin{proof}
    \textit{Step 1: the vectors $ y_\De $.} We claim that
    there is a family of vectors $ y_\De \in A_0 $, indexed by the triangles of
    $ \De(A_1) $, such that
    \begin{equation}\label{E:jump}
        y_\De - y_{\De'} = W_j(x)\,\ii\eps_j
    \end{equation}
    whenever $ \De $ and $ \De' $ are the triangles to the left and to the
    right of $ e_j(x) $. It suffices to check that the sum of the prescribed
    differences is $ 0 $ along a closed path around a vertex $ x $. When one
    goes once around $ x $ counterclockwise, one crosses the three edges
    $ e_j(x) $ from right to left and the three edges $ e_j(x-\eps_j) $ from
    left to right. The sum is
    \begin{equation*}
        \sum_{j=1}^3 \big( W_j(x) - W_j(x-\eps_j) \big)\,\ii\eps_j \,,
    \end{equation*}
    which vanishes by \eqref{E:balance}, since $ \eps_1+\eps_2+\eps_3 = 0 $.
    The family $ (y_\De) $ is unique up to the addition of a constant vector.

    \smallskip \noindent \textit{Step 2: the function $ \psi $.} The vector in
    \eqref{E:jump} is orthogonal to the common edge of $ \De $ and $ \De' $.
    Hence, there is a continuous function $ \psi \colon \C \to \R $ which is
    affine on each triangle $ \De $, with gradient $ y_\De $. Consider a line
    that does not meet $ A_1 $ and is not parallel to an edge. When it crosses
    $ e_j(x) $ in the direction of a unit vector $ u $, the slope of the
    restriction of $ \psi $ to this line changes by
    $ W_j(x)\abs{\gen{u,\ii\eps_j}} \geq 0 $. Therefore, the restriction of
    $ \psi $ to the line is convex. By continuity, the same is true for all
    lines, and $ \psi $ is convex.

    Recall that the subdifferential $ \bd \psi(x) $ is the set of all
    $ y \in \C $ such that $ \psi(z) \geq \psi(x) + \gen{y,z-x} $ for all
    $ z \in \C $. We claim that
    \begin{equation}\label{E:subdifferential}
        \bd \psi(x) = \text{convex hull of } \set{y_\De}{x \in \De} \,.
    \end{equation}
    In fact, since $ \psi $ is convex, it is bounded below by the affine
    functions with which it coincides on the triangles. Hence,
    $ \psi(x + u) = \psi(x) + \max_{\De \ni x}\gen{y_\De,u} $ for all small
    $ u $. Thus, $ y \in \bd \psi(x) $ if and only if
    $ \gen{y,u} \leq \max_{\De \ni x}\gen{y_\De,u} $ for all $ u \in \C $ (here
    we have used the convexity of $ \psi $ to pass from small $ u $ to all
    $ u $). By the separation of a point from a convex polygon, this is
    equivalent to \eqref{E:subdifferential}.

    \smallskip \noindent \textit{Step 3: a decomposition of the plane.} We
    claim that every $ z \in \C $ can be written in a unique way as
    \begin{equation}\label{E:minty}
        z = x + y \quad \text{with } x \in \C \text{ and } y \in \bd \psi(x)
            \,.
    \end{equation}
    This is a special case of a theorem of Minty and Moreau \cite{Moreau}. Here
    is the short proof. If $ z = x + y = x' + y' $ with $ y \in \bd \psi(x) $
    and $ y' \in \bd \psi(x') $, then the sum of the inequalities
    \begin{equation*}
        \psi(x') \geq \psi(x) + \gen{y,x'-x} \quad \text{and} \quad
            \psi(x) \geq \psi(x') + \gen{y',x-x'}
    \end{equation*}
    is $ 0 \geq \gen{y-y',x'-x} = \abs{x'-x}^2 $. Hence, $ x = x' $ and
    $ y = y' $.

    To prove the existence, note that $ \psi $ is bounded below by an affine
    function, so that $ \psi(x) + \frac{1}{2}\abs{x-z}^2 $ has a minimum at
    some $ x \in \C $. Let $ y = z - x $, $ u \in \C $ and $ 0 < s \leq 1 $.
    Then
    \begin{equation*}
        \psi(x) + \tfrac{1}{2}\abs{y}^2
            \leq \psi(x+su) + \tfrac{1}{2}\abs{su-y}^2 \leq
        (1-s)\psi(x) + s\psi(x+u) + \tfrac{1}{2}\abs{su-y}^2 \,.
    \end{equation*}
    Dividing by $ s $ and letting $ s \to 0 $, we obtain
    $ \psi(x+u) - \psi(x) \geq \gen{y,u} $. Hence, $ y \in \bd \psi(x) $.

    The plane is the disjoint union of the open triangles, the open edges and
    the vertices of $ \De(A_1) $. If $ \sig $ is one of these sets, then, by
    \eqref{E:subdifferential}, $ \bd \psi(x) $ is the same convex set
    $ K_\sig $ for all $ x \in \sig $. By \eqref{E:minty}, the plane is the
    disjoint union of the sets $ \sig + K_\sig $. These are of the following
    types.
    \begin{enumerate}
        \item [(i)] If $ \sig $ is the interior of a triangle $ \De $, then
            $ \sig + K_\sig $ is the interior of $ \De + y_\De $.
        \item [(ii)] If $ \sig $ is the interior of $ e_j(x) $, and $ \De' $ is
            the triangle to the right of $ e_j(x) $, then $ K_\sig $ is the
            segment from $ y_{\De'} $ to $ y_{\De'} + W_j(x)\,\ii\eps_j $. Its
            direction is orthogonal to the edge, and $ \sig + K_\sig $ is a
            rectangle with sides $ 1 $ and $ W_j(x) $, without two of its
            sides; if $ W_j(x) = 0 $, it is a translate of $ \sig $.
        \item [(iii)] If $ \sig = \se{x} $ with $ x \in A_1 $, then
            $ K_x := K_\sig $ is the convex hull of the vectors
            $ y_1,\dots,y_6 $ of the six triangles around $ x $, in
            counterclockwise order. The edge at $ x $ in the direction of
            $ \om^k $, $ k $ odd, is crossed from right to left if
            $ \om^k \in \se{\eps_1,\eps_2,\eps_3} $, and otherwise
            $ \om^k = -\eps_j $ for some $ j $ and $ e_j(x-\eps_j) $ is crossed
            from left to right. In both cases, by \eqref{E:jump}, the vector
            $ y $ changes by a nonnegative integer multiple of
            $ \ii\om^k = \om^{k+3} $.

        Thus, the closed polygonal path $ y_1y_2\cdots y_6y_1 $ has sides whose
        directions are the six even powers of $ \om $, in counterclockwise
        order. It is the boundary of the convex polygon $ K_x $, which has at
        most six sides and may degenerate to a segment or to a point.
    \end{enumerate}

    \smallskip \noindent \textit{Step 4: the tiling.} The polygon $ K_x $ in
    (iii) has its vertices in $ A_0 $ and its sides on lines of the
    triangulation $ \De(A_0) $. Hence, if it is not degenerate, it is a union
    of triangles of $ \De(A_0) $. Let $ T_W $ be the collection of the
    following polygons: the triangles $ \De + y_\De $, for all $ \De $ in
    $ \De(A_1) $; the squares
    \begin{equation*}
        e_j(x) + \big[ y_{\De'} + r\,\ii\eps_j,\ y_{\De'} + (r+1)\,\ii\eps_j
            \big]
        \qquad (0 \leq r < W_j(x)) \,,
    \end{equation*}
    for all $ x \in A_1 $ and $ j = 1,2,3 $; and the triangles $ x + E $, for
    all $ x \in A_1 $ and all triangles $ E $ of $ \De(A_0) $ contained in
    $ K_x $.

    By Step 3, their interiors are disjoint. They cover the plane. Indeed, if
    $ W_j(x) = 0 $ in (ii), then $ \sig + K_\sig $ is contained in
    $ \De' + y_{\De'} $. If $ K_x $ is a point in (iii), then $ x + K_x $ is a
    vertex of $ \De + y_\De $ for any $ \De \ni x $. If $ K_x $ is a segment,
    then the path $ y_1y_2\cdots y_6y_1 $ traverses it once in each direction.
    Since each of the six directions occurs only once in this path, $ K_x $
    equals $ K_\sig $ for one of the edges $ \sig $ at $ x $, and $ x + K_x $
    is a side of the corresponding rectangle.

    To see that $ T_W $ is edge-to-edge, let $ p $ be a vertex of a polygon in
    $ T_W $. From the list above and \eqref{E:subdifferential}, $ p = x + y $
    with $ x \in A_1 $ and $ y \in A_0 \cap \bd \psi(x) $.

    Suppose that $ p $ also lies in the relative interior of a side of another
    polygon in $ T_W $. This side is either of the form $ e_j(x') + y' $ with
    $ y' \in \bd \psi(x'') $ for all $ x'' \in e_j(x') $, or of the form
    $ x' + [y',y''] $ with $ x' \in A_1 $, where
    $ [y',y''] \subs \bd \psi(x') $ is an edge of $ \De(A_0) $. Hence,
    $ p = x'' + y' $, with $ x'' \nin A_1 $ and $ y' \in \bd \psi(x'') $, or
    $ p = x' + y''' $, with $ y''' \nin A_0 $ and $ y''' \in \bd \psi(x') $.
    Both possibilities contradict the uniqueness in \eqref{E:minty}. Since all
    sides have length $ 1 $, it follows that two polygons of $ T_W $ which meet
    along a segment have a common side.

    The vertices of $ T_W $ lie in $ A_1 + A_0 = \Zw $, and its edges are
    parallel to powers of $ \om $.

    \smallskip \noindent \textit{Step 5: periods.} Let $ \ell \in L_1 $. Since
    the weights are invariant under $ L_1 $, the differences
    $ y_{\De+\ell} - y_{\De'+\ell} $ and $ y_\De - y_{\De'} $ coincide if
    $ \De $ and $ \De' $ have a common edge. Hence,
    $ \ga(\ell) := y_{\De + \ell} - y_\De $ does not depend on $ \De $, and
    $ \ga \colon L_1 \to A_0 $ is a homomorphism.

    The construction of $ T_W $ shows that $ T_W $ is invariant under the
    translation by $ \ell + \ga(\ell) $. This translation takes
    $ \sig + K_\sig $ to $ (\sig + \ell) + K_{\sig+\ell} $. Modulo $ L_1 $,
    there are finitely many $ \sig $, hence the translates of a bounded set
    under $ L_W $ cover the plane. As $ L_W $ is generated by two elements,
    these must be linearly independent over $ \R $. This proves (a), and, in
    particular, $ T_W $ is a tiling that satisfies the conditions of
    \rref{D:tiling}. Part (b) is clear, because the index $ h $ is the number
    of vertices of $ \De(A_1) $ modulo $ L_1 $, and there are twice as many
    triangles.

    Finally, let $ x + y \in \La(T_W) $ as in (c). The odd triangles of $ T_W $
    are the triangles $ \De + y_\De $. The translation by $ x+y $ takes
    $ \De + y_\De $ to $ (\De+x) + (y_\De+y) $, which must be of the form
    $ \De'' + y_{\De''} $. Comparing the odd parts of the vertices, we get
    $ \De'' = \De + x $, and then $ y_{\De+x} = y_\De + y $. By \eqref{E:jump},
    the weights of an edge and of its translate by $ x $ coincide. If
    $ x = 0 $, then $ y_\De = y_\De + y $, hence $ y = 0 $; this proves (d),
    because the difference of two elements of $ \La(T_W) $ with the same odd
    part is an even element.

    Conversely, if the weights are invariant under $ x $, then, as above,
    $ y' := y_{\De+x} - y_\De $ does not depend on $ \De $, and the translation
    by $ x + y' $ preserves $ T_W $.
\end{proof}

\begin{rmk}[vertices of $ T_W $]\label{R:vertices}
    The vertices of $ T_W $ are the points $ x + y $ with $ x \in A_1 $ and
    $ y \in A_0 \cap K_x $. We saw in Step 4 that every vertex is of this form.
    Conversely, if $ y \in A_0 \cap K_x $, then $ y $ is a vertex of one of the
    triangles into which $ K_x $ is divided; or $ K_x $ is a segment, and
    $ x + y $ is a vertex of one of the squares along the corresponding edge;
    or $ K_x = \se{y} $, and $ x + y $ is a vertex of $ \De + y_\De $ for all
    $ \De \ni x $.
\end{rmk}

The next result (which will not be needed in the proof of \thmA) shows that the
construction is general. That such weights determine a tiling was observed in
\cite{SotoThesis} and \cite{ZhuWang}, in the language of labels on the edges of
hexagonal maps.

\begin{prp}[from tilings to weights]\label{P:converse}
    Let $ T $ be a tiling by triangles and squares, let $ t_1,t_2 \in \La(T) $
    be positively oriented with $ p_{13} > 0 $, let $ L = L(t_1,t_2) $ and let
    $ L_1 \subs A_1 $ be the group of the odd parts of the elements of $ L $.
    Then there is a unique weight $ W $ on $ A_1/L_1 $ such that $ T $ is a
    translate of $ T_W $ by an element of $ A_0 $.
\end{prp}
\begin{proof}
    The index of $ L_1 $ in $ A_1 $ is $ p_{13} $, and the projection
    $ \pi \colon L \to L_1 $ is an isomorphism. In particular,
    $ L \cap A_0 = 0 $. Let $ \vphi_1 \colon \C \to \C $ be the continuous map
    which takes each vertex of $ T $ to its odd part and is affine on every
    face. It is a translation on each odd triangle, it is constant on even
    triangles, and it collapses each square to an edge of $ \De(A_1) $.
    Moreover, $ \vphi_1(z+t) = \vphi_1(z) + \pi(t) $ for $ t \in L $.

    Hence, $ \vphi_1 $ induces a map of tori $ \C/L \to \C/L_1 $ which is
    homotopic to the one induced by an $ \R $-linear isomorphism, and this
    isomorphism preserves orientation because $ p_{13} > 0 $. Therefore, this
    map has degree $ 1 $. All points in the interior of a triangle of
    $ \De(A_1) $, modulo $ L_1 $, have the same number of preimages, and at
    each of them the local degree is $ 1 $. Consequently, this number is $ 1 $.

    Since $ \pi $ is an isomorphism, we conclude that, for each triangle
    $ \De $ of $ \De(A_1) $, there is exactly one $ y_\De \in A_0 $ such that
    $ \De + y_\De $ is a face of $ T $, and all odd triangles of $ T $ arise in
    this way.

    Let $ e = e_j(x) $ and let $ \De',\De $ be the triangles to its right and
    to its left. The face of $ T $ on the other side of $ e + y_{\De'} $ from
    $ \De' + y_{\De'} $ is an odd triangle or a square with sides parallel to
    $ \eps_j $ and $ \ii\eps_j $. In the second case, we continue with the face
    on the opposite side of the square. If only squares occurred, then two of
    them would differ by an element of $ L $, and $ L $ would contain a nonzero
    multiple of $ \ii\eps_j \in A_0 $, which is impossible. Hence, after a
    number $ W_j(x) \geq 0 $ of squares, we arrive at an odd triangle that lies
    on the left side of $ e + y_{\De'} + W_j(x)\?\ii\eps_j $. By the previous
    paragraph, it is $ \De + y_\De $ with
    $ y_\De = y_{\De'} + W_j(x)\?\ii\eps_j $. Thus, \eqref{E:jump} holds.

    The sum of these differences along a closed path around a vertex vanishes,
    and, as the only linear relations among $ \ii\eps_1,\ii\eps_2,\ii\eps_3 $
    are the multiples of $ \ii\eps_1 + \ii\eps_2 + \ii\eps_3 = 0 $, the
    functions $ W_j $ satisfy \eqref{E:balance}. They are invariant under
    $ L_1 $ by construction. Thus, $ W $ is a weight.

    After a translation by an element of $ A_0 $, the vectors $ y_\De $ are the
    ones used to construct $ T_W $. Then $ T $ and $ T_W $ have the same odd
    triangles and the same squares, for every square of $ T $ belongs to one of
    the strips considered above: if we follow the squares starting from it in
    both directions, we arrive at odd triangles, by the same argument.

    The remaining faces of $ T $ and of $ T_W $ are even triangles, and they
    cover the same set, namely the union of the nondegenerate polygons
    $ x + K_x $, which are disjoint. As $ \vphi_1 $ is constant on each even
    triangle and $ x + K_x $ is connected, $ \vphi_1 $ is constant on
    $ x + K_x $. Its value is $ x $, since this is the odd part of the vertices
    of $ x + K_x $. Hence, the triangles of $ T $ in $ x + K_x $ have their
    vertices in $ x + A_0 $, so they belong to $ x + \De(A_0) $ and are faces
    of $ T_W $. Finally, $ W $ is unique because it can be read off from the
    odd triangles of $ T $ by means of \eqref{E:jump}.
\end{proof}


\section{Lattices of periods}\label{S:lattices}

In this section, we complete the proof of \thmA. Let $ t_1,t_2 \in \Zw $ be
positively oriented and satisfy \eqref{E:conditions}, and let
$ L = L(t_1,t_2) $. Write $ t_1 = [a_0,a_1,a_2,a_3] $,
$ t_2 = [b_0,b_1,b_2,b_3] $ and let
\begin{equation*}
    \ell_1 := a_1\om + a_3\om^3\,,\quad \ell_2 := b_1\om + b_3\om^3\,,\quad
        L_1 := \Z\ell_1 + \Z\ell_2 \subs A_1 \,.
\end{equation*}
Set $ n_1 := p_{01} $, $ n_2 := p_{23} $ and $ n_3 := p_{03} $.

\begin{lem}\label{L:recognize}
    Suppose that $ p_{13} > 0 $, and let $ W $ be a weight on $ A_1/L_1 $ with
    $ \abs{W_j} = n_j $ for $ j = 1,2,3 $. Then the lattice $ L_W $ of
    \pref{P:weights} equals $ L $.
\end{lem}
\begin{proof}
    Let $ t_1' = \ell_1 + \ga(\ell_1) $ and $ t_2' = \ell_2 + \ga(\ell_2) $.
    They generate $ L_W $. Let $ p'_{ij} $ be their minors. Then
    $ p'_{13} = p_{13} > 0 $. If $ \det(t'_1,t'_2) $ were negative, then
    \cref{C:necessary} applied to $ T_W $ and $ t_2',t_1' $ would give
    $ -p'_{13} \geq 0 $. Hence, $ t'_1,t'_2 $ are positively oriented. By
    \pref{P:minors} applied to $ T_W $ and the description of the squares of
    $ T_W $ in (\ref{P:weights}\,(b)),
    \begin{equation*}
        p'_{01} = \abs{W_1} = p_{01}\,,\quad p'_{23} = \abs{W_2}
            = p_{23}\,,\quad p'_{03} = \abs{W_3} = p_{03}\,,\quad
        p'_{12} = p_{01} + p_{23} = p_{12} \,.
    \end{equation*}
    Let $ t'_1 = [a'_0,a_1,a'_2,a_3] $ and $ t'_2 = [b'_0,b_1,b'_2,b_3] $. The
    equations $ p'_{01} = p_{01} $ and $ p'_{03} = p_{03} $ say that
    \begin{equation*}
        (a'_0 - a_0)\,b_1 = (b'_0 - b_0)\,a_1 \quad \text{and} \quad
            (a'_0 - a_0)\,b_3
        = (b'_0-b_0)\,a_3 \,.
    \end{equation*}
    As $ a_1b_3 - a_3b_1 = p_{13} \neq 0 $, this implies that $ a'_0 = a_0 $
    and $ b'_0 = b_0 $. In the same way, $ p'_{12} = p_{12} $ and
    $ p'_{23} = p_{23} $ imply that $ a_2' = a_2 $ and $ b'_2 = b_2 $. Thus,
    $ t'_1 = t_1 $ and $ t'_2 = t_2 $.
\end{proof}

\begin{lem}\label{L:meet}
    If $ p_{13} > 0 $, then the three points $ n_1\eps_1 $, $ n_2\eps_2 $ and
    $ n_3\eps_3 $ coincide modulo $ L_1 $.
\end{lem}
\begin{proof}
    By the definition of the minors and the equality
    $ p_{12} = p_{01} + p_{23} $,
    \begin{align*}
        a_0\ell_2 - b_0\ell_1 &= p_{01}\om + p_{03}\om^3
            = n_1\eps_1 - n_3\eps_3 \,, \\
        a_2\ell_2 - b_2\ell_1 &= -p_{12}\om + p_{23}\om^3
            = -p_{01}\om + p_{23}(\om^3 - \om)
            = n_2\eps_2 - n_1\eps_1 \,.
    \end{align*}
    The left sides belong to $ L_1 $.
\end{proof}

Let $ G := A_1/L_1 $ (a finite group of order $ p_{13} $). For $ x \in G $,
$ j \in \se{1,2,3} $ and an integer $ m \geq 0 $, the \tdef{walk} of length
$ m $ from $ x $ in the direction $ \eps_j $ is the function
$ U \colon G \to \Z $ which counts how many times each edge $ e_j(y) $ is used:
\begin{equation*}
    U(y) := \#\set{r}{0 \leq r < m,\ x + r\eps_j = y} \,.
\end{equation*}
If $ \de_x $ denotes the characteristic function of $ \se{x} $, then
\begin{equation}\label{E:walk}
    U(y) - U(y - \eps_j) = \de_x(y) - \de_{x + m\eps_j}(y) \qquad (y \in G) \,.
\end{equation}

\begin{figure}[htb]
    \includegraphics[width=0.92\textwidth]{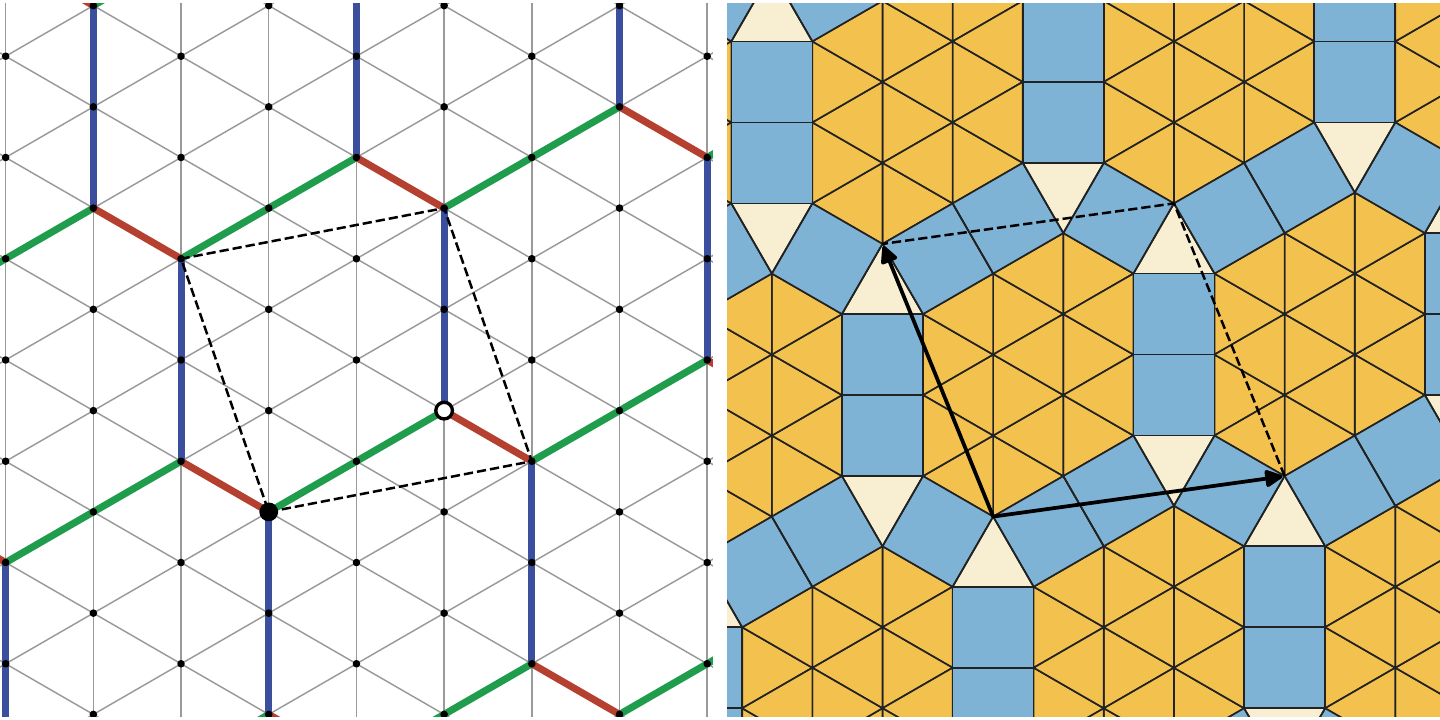}
    \caption{The construction for $ t_1 = [1,3,0,-1] $ and
    $ t_2 = [-1,-1,1,3] $, where $ (n_1,n_2,n_3) = (2,1,2) $, $ p_{02} = 1 $
    and $ p_{13} = 8 $. Left: the triangulation $ \De(A_1) $, a fundamental
    cell of $ L_1 $, and the walks of lengths $ 2,1,2 $ in the directions
    $ \eps_1 $ (green), $ \eps_2 $ (red) and $ \eps_3 $ (blue) from $ 0 $
    (black point) to $ s $ (white point) modulo $ L_1 $, and their translates.
    Right: the resulting tiling, with $ 14 $ vertices modulo $ L $, and the
    fundamental cell spanned by $ t_1,t_2 $.}\label{F:construction}
\end{figure}

\begin{proof}[Proof of \thmA]
    The necessity of the conditions \eqref{E:conditions} and the formula for
    $ n $ were proved in \cref{C:necessary}. Let $ t_1,t_2 $ be positively
    oriented and satisfy \eqref{E:conditions}.

    Suppose first that $ p_{13} > 0 $. For $ j = 1,2,3 $, let $ W_j $ be the
    walk of length $ n_j $ from $ 0 $ in the direction $ \eps_j $. By
    \lref{L:meet}, the three walks end at the same point $ s \in G $. By
    \eqref{E:walk},
    \begin{equation*}
        W_j(y) - W_j(y-\eps_j) = \de_0(y) - \de_s(y)
    \end{equation*}
    for all $ j $. Hence, $ W $ is a weight with $ \abs{W_j} = n_j $. By
    \pref{P:weights} and \lref{L:recognize}, $ T_W $ is invariant under $ L $.
    An example is shown in \fref{F:construction}.

    Suppose next that $ p_{13} = 0 $ and $ p_{02} > 0 $. Multiplication by
    $ \om $ is a rotation, and takes $ [a_0,a_1,a_2,a_3] $ to
    $ [-a_3,a_0,a_1+a_3,a_2] $. The minors $ q_{ij} $ of $ \om t_1,\om t_2 $
    are
    \begin{equation}\label{E:rotated}
        \begin{aligned}
            q_{01} &= p_{03}\,,\quad & q_{02} &= p_{13}\,,\quad &
            q_{03} &= p_{23}\,, \\
            q_{12} &= p_{01}+p_{03}\,,\quad & q_{13} &= p_{02}\,,\quad &
            q_{23} &= p_{12} - p_{23} = p_{01} \,.
        \end{aligned}
    \end{equation}
    They satisfy \eqref{E:conditions} and $ q_{13} > 0 $. By the first case,
    there is a tiling $ T $ invariant under $ \om t_1 $ and $ \om t_2 $, and
    $ \om^{-1}T $ is invariant under $ t_1 $ and $ t_2 $.

    Suppose finally that $ p_{02} = p_{13} = 0 $. By \eqref{E:product}, at
    most one of $ p_{01},p_{03},p_{23} $ is positive, and, by
    \eqref{E:area}, not all of them vanish. By \eqref{E:rotated},
    multiplication by $ \om $ permutes them cyclically; hence, we may assume
    that $ p_{03} > 0 $ and that all other minors vanish. Then the columns
    $ 0 $ and $ 3 $ of the matrix with rows $ t_1,t_2 $ are linearly
    independent, and each of the other two is proportional to both of them.
    Therefore, the columns $ 1 $ and $ 2 $ are zero, and
    $ t_1,t_2 \in \Z \ds \Z\ii $ are periods of the tiling by the unit squares
    with vertices in $ \Z \ds \Z\ii $.

    It remains to prove the last assertion. Suppose, in addition to
    \eqref{E:conditions}, that $ p_{01},p_{03},p_{23} > 0 $. Then
    $ p_{13} > 0 $ by \eqref{E:product}. It suffices to find a weight $ W $ on
    $ G $ with $ \abs{W_j} = n_j $ for all $ j $, such that no
    $ x \in G \ssm \se{0} $ satisfies
    \begin{equation}\label{E:stabilizer}
        W_j(y+x) = W_j(y) \quad \text{for all } y \text{ and } j \,.
    \end{equation}
    For then let $ u \in \La(T_W) $, and let $ x $ be its odd part. By
    (\ref{P:weights}\,(c)) and the choice of $ W $, $ x \in L_1 $. Hence, there
    exists $ t \in L $ with odd part $ x $. By \lref{L:recognize},
    $ t \in \La(T_W) $, and, by (\ref{P:weights}\,(d)), $ u = t \in L $.

    If the end $ s $ of the three walks above is not $ 0 $, let $ W $ be the
    weight already constructed. If $ x $ satisfies \eqref{E:stabilizer}, then
    the function $ \de_0 - \de_s $ is invariant under $ x $. This function
    takes the value $ 1 $ only at $ 0 $; hence, $ x = 0 $.

    If $ s = 0 $, then $ n_j\eps_j = 0 $ in $ G $. Hence, $ n_j = k_jd_j $,
    where $ d_j $ is the order of $ \eps_j $ in $ G $ and $ k_j \geq 1 $. Let
    $ I := \gen{\eps_1} \cap \gen{\eps_2} \cap \gen{\eps_3} $ be the
    intersection of the cyclic subgroups of $ G $ generated by the $ \eps_j $.

    If $ I = \se{0} $, let $ W_j $ be, as before, the walk of length $ n_j $
    from $ 0 $. It takes the value $ k_j $ on $ \gen{\eps_j} $ and $ 0 $
    elsewhere. If $ x $ satisfies \eqref{E:stabilizer}, then
    $ x \in \gen{\eps_j} $ for all $ j $, hence $ x = 0 $.

    If $ I \neq \se{0} $, choose $ z \in I $, $ z \neq 0 $, and integers
    $ c_j $ with $ 0 < c_j < d_j $ and $ c_j\eps_j = z $. Let $ W_j $ be the
    sum of three walks from $ 0 $ in the direction $ \eps_j $, of lengths
    \begin{equation*}
        c_j\,,\quad d_j - c_j \quad \text{and} \quad (k_j-1)d_j \,.
    \end{equation*}
    They end at $ z $, $ -z $ and $ 0 $, respectively. Thus,
    $ \abs{W_j} = n_j $ and, by \eqref{E:walk},
    \begin{equation*}
        W_j(y) - W_j(y-\eps_j) = 2\de_0(y) - \de_z(y) - \de_{-z}(y)
    \end{equation*}
    for all $ j $. Therefore, $ W $ is a weight. The function on the right is
    positive only at $ y = 0 $. If $ x $ satisfies \eqref{E:stabilizer}, then
    this function is invariant under $ x $, and $ x = 0 $.
\end{proof}

\begin{crl}[tilings correspond to weights]\label{C:bijection}
    Suppose that $ t_1,t_2 $ satisfy \eqref{E:conditions} and that
    $ p_{13} > 0 $. Then $ W \mapsto T_W $ is a bijection from the set of
    weights on $ A_1/L_1 $ with $ \abs{W_1} = p_{01} $, $ \abs{W_2} = p_{23} $
    and $ \abs{W_3} = p_{03} $ onto the set of tilings $ T $ by triangles and
    squares with $ t_1,t_2 \in \La(T) $, up to translations by elements of
    $ A_0 $.
\end{crl}
\begin{proof}
    If $ \abs{W_j} = n_j $ for all $ j $, then $ t_1,t_2 \in \La(T_W) $ by
    \lref{L:recognize}. Conversely, let $ T $ be a tiling by triangles and
    squares with $ t_1,t_2 \in \La(T) $, and let $ W $ be the weight in
    \pref{P:converse}. The groups $ L $ and $ L_W $ are contained in
    $ \La(T_W) $ and have the same odd parts, hence $ L = L_W $ by
    (\ref{P:weights}\,(d)). By \pref{P:minors} and (\ref{P:weights}\,(b)),
    $ \abs{W_j} = n_j $ for all $ j $. Uniqueness is part of \pref{P:converse}.
\end{proof}

It remains to decide which lattices $ L $ are \tsl{equal} to the translation
lattice of a tiling when some of the numbers $ n_j $ vanish. A vertex of a
tiling by triangles and squares is called \tdef{free} if it belongs to six
triangles. These triangles form a hexagon, and they may be replaced by it.

\begin{prp}[the remaining lattices]\label{P:remaining}
    Suppose that $ t_1,t_2 $ satisfy \eqref{E:conditions}, that $ p_{13} > 0 $
    and that at least one of the numbers $ n_1,n_2,n_3 $ vanishes. Let $ d_j $
    be the order of $ \eps_j $ in $ G = A_1/L_1 $. Then $ d_j $ divides $ n_j $
    for all $ j $. Moreover, there exists a tiling $ T $ with $ \La(T) = L $ if
    and only if we are in none of the following cases, where
    $ \se{a,b,c} = \se{1,2,3} $:
    \begin{enumerate}
        \item [(i)] $ n_a,n_b > 0 $ and $ n_c = 0 $; $ \eps_a $ and $ \eps_b $
            are not $ 0 $ in $ G $, one of them generates $ G $, and
            $ n_a = d_a $ or $ n_b = d_b $.
        \item [(ii)] $ n_a > 0 $ and $ n_b = n_c = 0 $; $ \eps_a $ is not $ 0 $
            in $ G $ and generates $ G $.
        \item [(iii)] $ n_1 = n_2 = n_3 = 0 $; $ G \neq 0 $, and one of
            $ \eps_1,\eps_2,\eps_3 $ is $ 0 $ in $ G $.
    \end{enumerate}
\end{prp}
\begin{proof}
    In this proof, $ W $ always denotes a weight on $ G $ with
    $ \abs{W_j} = n_j $ for all $ j $. By \lref{L:recognize},
    $ L = L_W \sube \La(T_W) $.

    \smallskip \noindent \textit{Step 1.} We claim that $ L $ is the
    translation lattice of some tiling if and only if there exists $ W $ such
    that at least one of the following conditions holds:
    \begin{enumerate}
        \item [($ \al $)] no $ x \in G \ssm \se{0} $ satisfies
            \eqref{E:stabilizer};
        \item [($ \be $)] $ T_W $ has a free vertex, and $ L $ contains no
            vector of length $ 1 $.
    \end{enumerate}
    If ($ \al $) holds, then $ L = \La(T_W) $ (this was shown in the proof of
    \thmA, using only that $ p_{13} > 0 $).

    Suppose that ($ \be $) holds, and let $ h $ be a free vertex of $ T_W $.
    For each $ t \in L $, we replace the six triangles at $ h + t $ by a
    hexagon. If two of these hexagons had a triangle in common, then their
    centers would be at distance $ 1 $, which is impossible. Therefore, we
    obtain a tiling $ T $. An element of $ \La(T) $ also belongs to
    $ \La(T_W) $, because $ T_W $ is recovered by dividing the hexagons, and it
    preserves the set $ h + L $ of centers of the hexagons. Hence, it belongs
    to $ L $.

    Conversely, let $ T $ be a tiling with $ \La(T) = L $. Let $ T' $ be the
    tiling by triangles and squares that was obtained from $ T $ in
    \sref{S:minors}. By \cref{C:bijection}, we may assume that $ T' = T_W $ for
    some $ W $. If $ T = T' $, then ($ \al $) holds by (\ref{P:weights}\,(c)).
    Otherwise, $ T $ contains a hexagon or a dodecagon $ F $. The center of
    $ F $ is a free vertex of $ T' $. If $ t \in L $ had length $ 1 $, then
    $ F $ and $ F + t $ would be two different faces of $ T $ whose interiors
    intersect. Hence, ($ \be $) holds.

    \smallskip \noindent \textit{Step 2.} Suppose that $ n_c = 0 $. By
    \lref{L:meet}, $ n_j\eps_j = n_c\eps_c = 0 $ in $ G $ for all $ j $. Hence,
    $ n_j = k_jd_j $ with $ k_j \in \Z $. Moreover, $ W_c = 0 $, and
    \eqref{E:balance} says that $ W_j(x) = W_j(x-\eps_j) $ for all $ j $ and
    $ x $. Thus, $ W_j $ is constant on the cosets of $ \gen{\eps_j} $, and
    $ k_j $ is the sum of its values on the different cosets. Conversely,
    arbitrary functions $ W_a,W_b \geq 0 $ with these properties, together with
    $ W_c = 0 $, form a weight.

    The sides of $ K_x $ come from the weights of the six edges at $ x $.
    Therefore, $ K_x $ is a parallelogram whose sides are parallel to
    $ \ii\eps_a $ and $ \ii\eps_b $ and have lengths $ W_a(x) $ and $ W_b(x) $
    (it degenerates to a segment or to a point if one or both of these numbers
    vanish).

    By \rref{R:vertices}, the vertices of $ T_W $ are the points $ x + y $ with
    $ y \in A_0 \cap K_x $. If $ y $ lies on a side of $ K_x $ of positive
    length, then $ x + y $ belongs to a square. Hence, $ x + y $ is free if and
    only if $ K_x = \se{y} $ or $ y $ is an interior point of $ K_x $. As
    $ \ii\eps_a,\ii\eps_b $ is a basis of $ A_0 $, we conclude that $ T_W $ has
    a free vertex if and only if there exists $ x \in G $ with
    \begin{equation}\label{E:free}
        W_a(x) = W_b(x) = 0 \quad \text{or} \quad W_a(x),W_b(x) \geq 2 \,.
    \end{equation}

    Let $ t \in L $ be a vector of length $ 1 $. By (\ref{L:distance}\,(a)), it
    is the difference of two adjacent vertices of $ T_W $, so it is a power of
    $ \om $. It is not even, because $ L \cap A_0 = 0 $. Hence,
    $ t = \pm\eps_j $ and $ \eps_j = 0 $ in $ G $ for some $ j $. Note that
    $ G $ is generated by any two of the $ \eps_j $, and that it is generated
    by each of the other two if one of them is $ 0 $.

    \smallskip \noindent \textit{Step 3: $ n_a,n_b > 0 $.} All elements of
    $ J := \gen{\eps_a} \cap \gen{\eps_b} $ satisfy \eqref{E:stabilizer}. If
    $ W_j $ equals $ k_j $ on $ \gen{\eps_j} $ and $ 0 $ elsewhere, for
    $ j = a,b $, then there are no other solutions. Thus, ($ \al $) holds for
    some $ W $ if and only if $ J = 0 $. Assume that $ J \neq 0 $. Then
    $ \eps_a $ and $ \eps_b $ are not $ 0 $ in $ G $.

    Suppose that neither of them generates $ G $. Then $ \eps_c \neq 0 $ as
    well, and $ L $ contains no vector of length $ 1 $. We can choose $ W_a $
    and $ W_b $ such that both vanish at $ 0 $. By \eqref{E:free}, $ T_W $ has
    a free vertex, and ($ \be $) holds.

    Suppose that one of them, say $ \eps_a $, generates $ G $. Then $ W_a $ has
    the constant value $ k_a \geq 1 $, and the values of $ W_b $ are at most
    $ k_b $. If $ k_a = 1 $ or $ k_b = 1 $, then \eqref{E:free} is not
    satisfied for any $ x $ and $ W $, and $ L $ is not the translation lattice
    of a tiling. If $ k_a,k_b \geq 2 $, choose $ W_b $ with $ W_b(0) = k_b $.
    Then $ T_W $ has a free vertex $ h $ all of whose edges are even. If there
    were a vector $ t \in L $ of length $ 1 $, then $ [h,h+t] $ would be an
    edge by (\ref{L:distance}\,(a)), and $ t $ would be even, which is
    impossible. Consequently, ($ \be $) holds.

    If $ \eps_a $ generates $ G $, then $ J = \gen{\eps_b} $, so that
    $ J \neq 0 $ if and only if $ \eps_b \neq 0 $; and then also
    $ \eps_a \neq 0 $. Hence, the exceptions are those in (i).

    \smallskip \noindent \textit{Step 4: $ n_a > 0 $, $ n_b = n_c = 0 $.} Now
    $ W_b = W_c = 0 $. As before, ($ \al $) holds for some $ W $ if and only if
    $ \eps_a = 0 $ in $ G $. Let $ \eps_a \neq 0 $. If $ \eps_a $ generates
    $ G $, then $ W_a $ is constant and positive, and there are no free
    vertices by \eqref{E:free}. If it does not, then $ \eps_b,\eps_c \neq 0 $,
    so that $ L $ contains no vector of length $ 1 $, and there exists $ W $
    with $ W_a(0) = 0 $. Hence, ($ \be $) holds.

    \smallskip \noindent \textit{Step 5: $ n_1 = n_2 = n_3 = 0 $.} Now
    $ W = 0 $. Every $ x \in G $ satisfies \eqref{E:stabilizer} and all
    vertices are free. The vectors $ y_\De $ coincide, hence $ \ga = 0 $ and
    $ L = L_W = L_1 $. Therefore, $ L $ contains a vector of length $ 1 $ if
    and only if some $ \eps_j $ is $ 0 $ in $ G $. The assertion follows from
    Step 1.
\end{proof}

If $ p_{13} = 0 < p_{02} $, then the proposition can be applied to $ \om t_1 $
and $ \om t_2 $. Indeed, the numbers $ n_1,n_2,n_3 $ for these vectors are
$ p_{03},p_{01},p_{23} $ by \eqref{E:rotated}, and at most one of them is
positive, by \eqref{E:product}. If
$ p_{02} = p_{13} = 0 $, then, by \pref{P:minors}, a tiling $ T $ with
$ t_1,t_2 \in \La(T) $ consists of squares only. In this case, $ L = \La(T) $
if and only if $ n = p_{01} + p_{03} + p_{23} = 1 $.

\begin{figure}[htb]
    \includegraphics[width=0.45\textwidth]{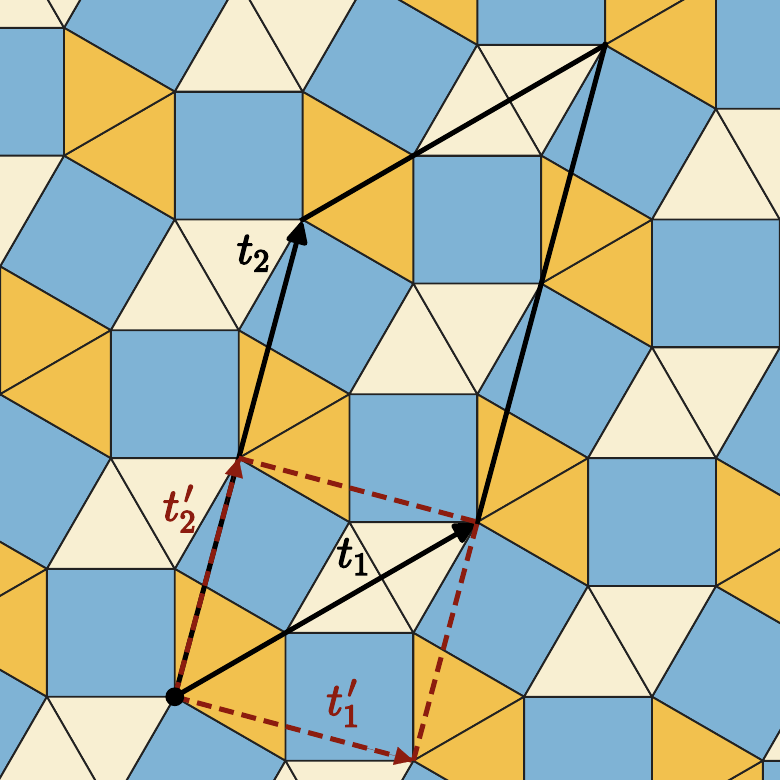}
    \caption{The snub square tiling in \eref{X:sharp}. The fundamental cell of
    $ L $ spanned by $ t_1,t_2 $ (solid lines) has twice the area of the cell
    of $ L' = \La(T) $ spanned by $ t_1',t_2' $ (dashed lines).}\label{F:snub}
\end{figure}

\begin{exm}[a lattice that is not a translation lattice]\label{X:sharp}
    The simplest instance of case (i) in \pref{P:remaining} is the following.
    Let $ t_1 = [1,1,1,0] $ and $ t_2 = [0,0,2,2] $. Then $ p_{01} = 0 $ and
    $ p_{02} = p_{03} = p_{12} = p_{13} = p_{23} = 2 $, so that
    \eqref{E:conditions} holds. The group $ L_1 $ is generated by $ \om $ and
    $ 2\om^3 $. Hence, $ G = A_1/L_1 $ has two elements, $ \eps_1 = 0 $ in
    $ G $, and $ \eps_2 = \eps_3 $ generates $ G $. As $ n_2 = d_2 = 2 $, $ L $
    is not the translation lattice of a tiling.

    In fact, there is only one tiling $ T $ with $ t_1,t_2 \in \La(T) $, up to
    translations, namely the snub square tiling, shown in \fref{F:snub}. To see
    this, note that $ N_0 = N_1 = 4 $ by \pref{P:minors}. Hence, $ T $ has no
    hexagons or dodecagons, since these would contribute at least six triangles
    of one kind. By \cref{C:bijection}, $ T $ is a translate of $ T_W $ for a
    weight $ W $ with $ W_1 = 0 $ and $ \abs{W_2} = \abs{W_3} = 2 $. By
    \eqref{E:balance}, $ W_2 $ and $ W_3 $ are constant, equal to $ 1 $.

    The lattice $ \La(T) $ is the lattice $ L' $ generated by
    $ t_1' = [1,1,0,-1] $ and $ t_2' = [0,0,1,1] $, where $ t_1 = t_1' + t_2' $
    and $ t_2 = 2t_2' $. Indeed, $ p'_{01} = 0 $, and the other minors of
    $ t_1',t_2' $ with $ i < j $ equal $ 1 $. By \lref{L:recognize}, applied to
    $ t'_1,t'_2 $ and to the constant weight $ (0,1,1) $ on $ A_1/A_1 $, the
    tiling $ T_W $ is invariant under $ L' $. There are no further periods, by
    (\ref{P:weights}\,(d)), since all odd vectors occur as odd parts of
    elements of $ L' $.
\end{exm}

\begin{exm}[square and hexagonal cells]\label{X:cells}
    Let $ t = [a,b,c,d] \neq 0 $. For the applications to textures, it is of
    interest to know when the square lattice $ L(t,\ii t) $ consists of periods
    of a tiling. Since $ \ii t = [-b-d,-c,b,a+c] $, the minors are
    \begin{equation*}
        p_{01} = b^2 + bd - ac\,,\quad p_{23} = c^2 + ac - bd\,,\quad
        p_{03} = a^2 + d^2 + ac + bd\,,\quad
        p_{02} = p_{13} = ab + bc + cd
    \end{equation*}
    and $ p_{12} = b^2 + c^2 $. Hence, the equation in \eqref{E:conditions}
    always holds, and such a tiling exists if and only if
    \begin{equation*}
        ab + bc + cd \geq 0\,,\quad ac \leq b^2 + bd\,,\quad
            bd \leq c^2 + ac \quad
        \text{and} \quad a^2 + d^2 + ac + bd \geq 0 \,.
    \end{equation*}
    For the hexagonal lattice $ L(t,\om^2t) $, we have
    $ \om^2t = [-c,-d,a+c,b+d] $ and
    \begin{equation*}
        p_{01} = p_{23} = bc - ad\,,\quad p_{03} = ab + ad + cd\,,\quad
            p_{12} = ab + bc + cd \,.
    \end{equation*}
    The equation in \eqref{E:conditions} now becomes $ ab + cd = bc - 2ad $,
    and it implies that $ p_{03} = p_{01} $. Since $ p_{02} = a^2 + ac + c^2 $
    and $ p_{13} = b^2 + bd + d^2 $ are never negative, such a tiling exists if
    and only if
    \begin{equation*}
        ab + cd = bc - 2ad \quad \text{and} \quad bc \geq ad \,. \qedhere
    \end{equation*}
\end{exm}


\section{Valid representations}\label{S:validity}

Let $ R = (t_1,t_2,S) $ be an abstract representation with $ n $ seeds, and let
$ L = L(t_1,t_2) $ and $ V = V(R) $. In this section, we decide whether $ R $
is valid. The \tdef{star} of $ v \in V $ is
\begin{equation*}
    \Star(v) := \set{k \in \Z/12}{v + \om^k \in V} \,.
\end{equation*}
A \tdef{corner} is a triple $ (v,k,\theta) $, where $ v \in V $,
$ k \in \Star(v) $ and $ \theta \geq 1 $ is the smallest integer with
$ k + \theta \in \Star(v) $; if $ \Star(v) = \se{k} $, then $ \theta = 12 $. If
$ 2 \leq \theta \leq 5 $, let $ F(v,k,\theta) $ be the regular polygon with
\begin{equation*}
    q = \frac{12}{6-\theta} \in \se{3,4,6,12}
\end{equation*}
sides of length $ 1 $ which has $ [v,v+\om^k] $ as a side and lies to its left.
Its interior angle is $ 30\?\theta $ degrees; hence, $ [v,v+\om^{k+\theta}] $
is also a side. Consider the following conditions on $ V $.
\begin{enumerate}
    \item [(V1)] Every star is nonempty, and $ 2 \leq \theta \leq 5 $ for all
        corners $ (v,k,\theta) $.
    \item [(V2)] For all corners $ (v,k,\theta) $, the vertices of
        $ F(v,k,\theta) $ belong to $ V $.
\end{enumerate}
Assuming (V1), let $ m_q $ be the number of corners $ (v,k,\theta) $ modulo
$ L $ with $ \frac{12}{6-\theta} = q $, divided by $ q $, and let
\begin{equation*}
    a(L) := p_{02} + p_{13} + p_{03} + \tfrac{1}{2}(p_{01} + p_{12} + p_{23})
        \,.
\end{equation*}

\begin{prp}[test for validity]\label{P:validity}
    Suppose that $ V $ satisfies \tup{(V1)} and \tup{(V2)}. Then $ V $ is the
    disjoint union of the vertex sets of finitely many tilings
    $ T_1,\dots,T_r $, where $ r \geq 1 $ is given by
    \begin{equation}\label{E:r}
        r\,a(L) = n + m_6 + 7m_{12} \,.
    \end{equation}
    The abstract representation $ R $ is valid if and only if $ V $ satisfies
    \tup{(V1)}, \tup{(V2)} and
    \begin{equation*}
        \tup{(V3)} \qquad n + m_6 + 7m_{12} = a(L) \,.
    \end{equation*}
\end{prp}
\begin{proof}
    Suppose that (V1) and (V2) hold.

    \smallskip \noindent \textit{Step 1.} Let $ (v,k,\theta) $ be a corner,
    $ F = F(v,k,\theta) $ and $ v' = v + \om^k $. We claim that
    $ (v',k+6-\theta,\theta) $ is also a corner; the corresponding polygon is
    then again $ F $. The sides of $ F $ at $ v' $ have the directions
    $ k + 6 - \theta $ and $ k + 6 $, and both belong to $ \Star(v') $ by (V2).

    Suppose that there is an element of $ \Star(v') $ strictly between them,
    and let $ k + 6 - \theta' $ be the last one, $ 0 < \theta' < \theta $. Then
    $ (v',k+6-\theta',\theta') $ is a corner. Let
    $ F' = F(v',k+6-\theta',\theta') $. One of its sides is $ [v',v] $. The
    polygon $ F' $ lies on the same side of the line through $ v $ and $ v' $
    as $ F $, and its interior angle is $ 30\?\theta' $ degrees. Hence, the
    other side of $ F' $ at $ v $ is $ [v,v+\om^{k+\theta'}] $. By (V2),
    $ k + \theta' \in \Star(v) $. As $ 0 < \theta' < \theta $, this contradicts
    the assumption that $ (v,k,\theta) $ is a corner.

    \smallskip \noindent \textit{Step 2.} Let $ \mathcal{F} $ be the set of all
    polygons $ F(v,k,\theta) $. By Step 1 and induction along the boundary, all
    angles of a polygon in $ \mathcal{F} $ are corners, and define the same
    polygon. Therefore, each corner belongs to exactly one polygon in
    $ \mathcal{F} $, and every segment $ [v,v+\om^k] $ with $ v \in V $,
    $ k \in \Star(v) $ is a side of exactly two of them, namely of
    $ F(v,k,\theta) $ to its left and of $ F(v+\om^k,k+6,\cdot) $ to its right.

    Let $ X $ be the space obtained from the disjoint union of the polygons in
    $ \mathcal{F} $ by gluing the two polygons which have a segment
    $ [v,v+\om^k] $ as a side along this side, for all such segments, and let
    $ \pi \colon X \to \C $ be the map induced by the inclusions.

    For each $ v \in V $, the corners at $ v $ follow one another cyclically
    around $ v $ and the sum of their angles is $ 360^\circ $. Hence, exactly
    one point $ \te v $ of $ X $ comes from the corners at $ v $, and $ \pi $
    takes a neighborhood of $ \te v $ isometrically onto a disk. The same is
    clear for the other points of $ X $. Consequently, $ X $ is a surface
    without boundary and $ \pi $ is a local isometry.

    The group $ L $ acts on $ X $, and, as $ \mathcal{F} $ is finite modulo
    $ L $, there exists $ \de > 0 $ such that each point of $ X $ is the center
    of a disk of radius $ \de $ which $ \pi $ maps isometrically onto a disk in
    $ \C $. Therefore, $ \pi $ is a covering map. Since $ \C $ is simply
    connected, $ \pi $ maps each connected component $ X' $ of $ X $
    homeomorphically onto $ \C $. In other words, the polygons in $ X' $ are
    the faces of an edge-to-edge tiling of the plane. Its vertices are the
    points $ v \in V $ with $ \te v \in X' $. Thus, $ V $ is the disjoint union
    of the vertex sets of these tilings.

    Since every disk of radius $ 2 $ contains a vertex of each of them, and
    only finitely many points of $ V $, there are finitely many components, say
    $ r $; and $ r \geq 1 $ because $ V \neq \emptyset $. The group $ L $
    permutes the components of $ X $. Hence, a subgroup of finite index of
    $ L $ preserves each of the tilings, and they satisfy the conditions of
    \rref{D:tiling}.

    \smallskip \noindent \textit{Step 3.} The map $ \pi $ is $ r $-to-one.
    Hence, the total area of the polygons in $ \mathcal{F} $ modulo $ L $ is
    $ r\covol(L) $. A translation by an element of $ L \ssm \se{0} $ does not
    preserve any polygon. Thus, the $ q $ corners of a polygon in
    $ \mathcal{F} $ with $ q $ sides are distinct modulo $ L $, and, by Step 1,
    they are not corners of other polygons. Hence, the number of polygons with
    $ q $ sides modulo $ L $ is $ m_q $, and, by \eqref{E:area},
    \begin{equation*}
        r\big( \tfrac{\sqrt{3}}{2}(p_{02}+p_{13}) + p_{03}
            + \tfrac{1}{2}(p_{01}+p_{12}+p_{23}) \big) =
        \tfrac{\sqrt{3}}{4}m_3 + m_4 + \tfrac{3\sqrt{3}}{2}m_6
            + (6+3\sqrt{3})m_{12} \,.
    \end{equation*}
    We compare the coefficients of $ 1 $ and of $ \sqrt{3} $, and add twice the
    second equation to the first one. This yields
    \begin{equation*}
        r\,a(L) = \tfrac{1}{2}m_3 + m_4 + 3m_6 + 12m_{12} \,.
    \end{equation*}
    On the other hand, the sum of the numbers $ \theta $ of the corners at
    $ v $ is $ 12 $, for all $ v $. Since $ \theta = 6 - \frac{12}{q} $,
    summing over $ V $ modulo $ L $ gives
    \begin{equation*}
        n = \sum_q \frac{1}{12}\Big( 6 - \frac{12}{q} \Big)\,q\?m_q
            = \sum_q \Big( \frac{q}{2} - 1 \Big)m_q = \tfrac{1}{2}m_3 + m_4
            + 2m_6 + 5m_{12} \,,
    \end{equation*}
    and \eqref{E:r} follows.

    Note that $ a(L) \neq 0 $ by \eqref{E:r} (since $ n \geq 1 $). If (V3)
    holds as well, then $ r = 1 $, and $ V $ is the vertex set of a tiling.

    Conversely, suppose that $ V = V(T) $ for a tiling $ T $. By
    (\ref{L:distance}\,(a)), $ \Star(v) $ is the set of directions of the edges
    of $ T $ at $ v $. Hence, the corners are the angles of the faces of $ T $,
    (V1) and (V2) hold, and $ \mathcal{F} $ is the set of faces of $ T $. Thus,
    $ X = \C $, $ r = 1 $, and (V3) follows from \eqref{E:r}.
\end{proof}

\begin{figure}[htb]
    \includegraphics[width=0.27\textwidth]{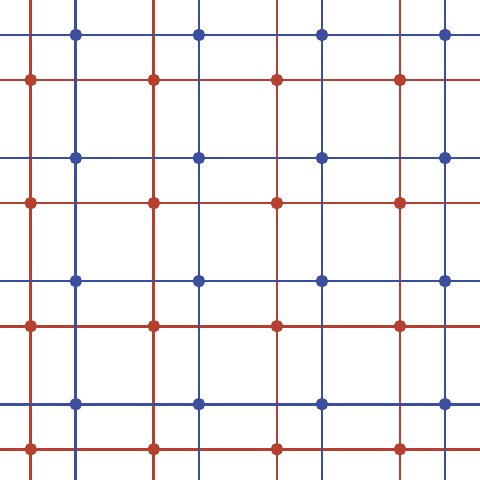}
    \caption{The abstract representation of \eref{X:invalid} describes two
    square tilings at once.}\label{F:invalid}
\end{figure}

\begin{exm}[two tilings at once]\label{X:invalid}
    Algorithm 6 of \cite{SotWeyMedFig} tests condition (V2), and (V1) is
    tacitly assumed there. These two conditions do not imply (V3). For
    instance, let $ R $ be the abstract representation with rows
    \begin{equation*}
        [1,0,0,0]\,,\quad [0,0,0,1]\,,\quad [0,0,0,0]\,,\quad [-1,1,1,-1] \,.
    \end{equation*}
    Then $ V(R) $ is the union of the lattice $ \Z \ds \Z\ii $ and of its
    translate by $ -1 + \om + \om^2 - \om^3 $ (see \fref{F:invalid}). All stars
    are equal to $ \se{0,3,6,9} $, and (V1) and (V2) hold. But $ n = 2 $,
    $ a(L) = 1 $ and $ r = 2 $.

    The example is excluded if one requires, in addition, that the distances
    between points of $ V(R) $ be at least $ 1 $. This property of tilings is
    mentioned in \cite[\S 5]{SotWeyMedFig}, but it is not part of the test; it
    is included in the definition of validity in \cite{SotoThesis}.
\end{exm}

\section{Symmetries and flags}\label{S:flags}

Let $ T $ be a tiling. A \tdef{flag} of $ T $ is a triple $ f = (v,k,\eps) $
with $ v \in V(T) $, $ k \in \Star(v) $ and $ \eps \in \se{+,-} $, where
$ \Star(v) $ is defined as in \sref{S:validity} with $ V = V(T) $. Associated
to it is the isometry
\begin{equation*}
    g_f(z) := \begin{cases} \om^kz + v & \text{if } \eps = + \,, \\
        \om^k\bar z + v & \text{if }
        \eps = - \,. \end{cases}
\end{equation*}
It is a compatible isometry (i.e., $ g_f \in \Ga $), and it takes the segment
$ [0,1] $ to the edge $ [v,v+\om^k] $ of $ T $. The sign $ \eps $ (which is
also regarded as one of the numbers $ \pm 1 $) indicates one of the two sides
of this edge; thus, our flags correspond to the triples consisting of a vertex,
an edge and a face which contain one another.

Since an element $ g \in \Ga $ is determined by $ g(0) $, $ g(1) $ and the
orientation, $ f \mapsto g_f $ is a bijection from the set of flags of $ T $
onto the set of all $ g \in \Ga $ such that $ [g(0),g(1)] $ is an edge of
$ T $. The \tdef{view} from $ f $ is the tiling
\begin{equation*}
    T_f := g_f^{-1}(T) \,.
\end{equation*}
It satisfies the conditions of \rref{D:tiling}, since the elements of $ \Ga $
preserve $ \Zw $ and their linear parts preserve the set of powers of $ \om $.
The points $ 0 $ and $ 1 $ are adjacent vertices of $ T_f $.

By \lref{L:isometry}, $ \Sym(T) \subs \Ga $. If $ \sig \in \Sym(T) $, then
$ \sig g_f = g_{f'} $ for a unique flag $ f' $, which we denote by $ \sig f $.
This defines an action of $ \Sym(T) $ on the set of flags of $ T $.

\begin{lem}\label{L:views}
    Let $ f,f' $ be flags of $ T $. Then $ T_f = T_{f'} $ if and only if
    $ f' = \sig f $ for some $ \sig \in \Sym(T) $. In this case,
    $ \sig = g_{f'}g_f^{-1} $.
\end{lem}
\begin{proof}
    We have $ T_f = T_{f'} $ if and only if $ g_{f'}g_f^{-1} $ preserves $ T $.
\end{proof}

\begin{figure}[htb]
    \includegraphics[width=0.88\textwidth]{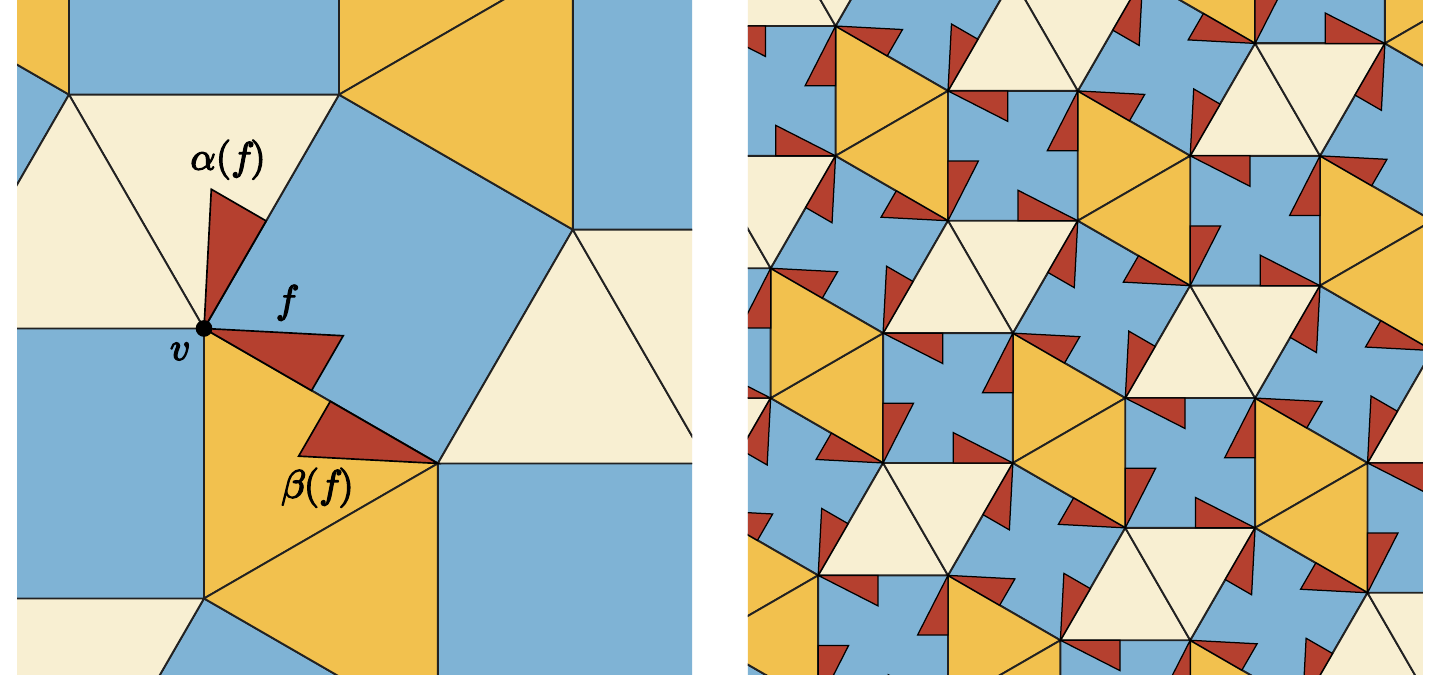}
    \caption{A flag $ f = (v,k,+) $ is drawn as a small triangle at the vertex
    $ v $, next to the edge $ [v,v+\om^k] $ and on its left side; if
    $ \eps = - $, then it is drawn on the right side. Left: the flags $ f $,
    $ \al(f) $ and $ \be(f) $, with $ \theta(f) = 3 $. Right: the flags
    congruent to $ f $ in a part of the snub square tiling.}\label{F:flags}
\end{figure}

We say that $ f $ and $ f' $ are \tdef{congruent}, and write $ f \con f' $, if
$ T_f = T_{f'} $. In order to compute this relation, define, for a flag
$ f = (v,k,\eps) $:
\begin{itemize}
    \item $ \theta(f) \in \se{2,3,4,5} $ is the smallest integer $ j \geq 1 $
        such that $ k + \eps j \in \Star(v) $;
    \item $ \al(f) := (v,k+\eps\?\theta(f),\eps) $;
    \item $ \be(f) := (v+\om^k,k+6,\eps) $.
\end{itemize}
Thus, $ \al $ turns around the vertex $ v $ to the next edge and $ \be $ passes
to the other endpoint of the same edge (see \fref{F:flags}). Both are
bijections of the set of flags, and
\begin{equation}\label{E:moves}
    g_{\al(f)}(z) = g_f(\om^{\theta(f)}z)\,,\qquad g_{\be(f)}(z) = g_f(1-z) \,.
\end{equation}

\begin{lem}[characterization of congruence]\label{L:coarsest}
    The equivalence relation $ \con $ has the following two properties, and it
    is the coarsest equivalence relation on the set of flags of $ T $ which has
    them:
    \begin{enumerate}
        \item if $ f \con f' $, then $ \theta(f) = \theta(f') $;
        \item if $ f \con f' $, then $ \al(f) \con \al(f') $ and
            $ \be(f) \con \be(f') $.
    \end{enumerate}
\end{lem}
\begin{proof}
    By \eqref{E:moves} or directly from the definition, $ \theta(f) $ is the
    smallest $ j \geq 1 $ such that $ \om^j $ is a vertex of $ T_f $. Hence,
    (a) holds. By \eqref{E:moves},
    \begin{equation*}
        T_{\al(f)} = \om^{-\theta(f)}T_f \quad \text{and} \quad
            T_{\be(f)} = 1 - T_f \,,
    \end{equation*}
    which implies (b).

    Let $ \approx $ be any equivalence relation with these properties, and let
    $ f \approx f' $. Let $ \mu = \mu_l\cdots\mu_1 $ be a word in $ \al $ and
    $ \be $. By induction on $ l $, the flags $ \mu(f) $ and $ \mu(f') $
    satisfy $ \mu(f) \approx \mu(f') $, and there is an isometry $ h_\mu $ such
    that
    \begin{equation*}
        g_{\mu(f)} = g_f h_\mu \quad \text{and} \quad
            g_{\mu(f')} = g_{f'}h_\mu \,.
    \end{equation*}
    Indeed, by \eqref{E:moves}, the isometry which has to be added at the
    $ j $-th step depends only on $ \mu_j $ and on the value of $ \theta $ at
    the flag reached so far, and this value is the same for $ f $ and $ f' $ by
    (a).

    Any two vertices of $ T $ are joined by a path of edges of $ T $. By means
    of $ \al $, we reach all flags with the same vertex and the same sign, and,
    by means of $ \be $, we pass to the adjacent vertices. Hence, every vertex
    of $ T $ is of the form $ g_{\mu(f)}(0) $ for some word $ \mu $, and
    similarly for $ f' $. Therefore,
    \begin{equation*}
        V(T_f) = g_f^{-1}V(T)
            = \set{h_\mu(0)}{\mu \text{ a word in } \al \text{ and } \be}
            = V(T_{f'}) \,,
    \end{equation*}
    so that $ T_f = T_{f'} $ and $ f \con f' $.
\end{proof}

Let $ L \sube \La(T) $ be a sublattice, and let $ n $ be the number of vertices
of $ T $ modulo $ L $. Since the angles of the faces are at least $ 60^\circ $,
every star has at most six elements, and the set $ \Phi(T,L) $ of flags modulo
$ L $ has at most $ 12n $ elements. The relation $ \con $ and the maps
$ \theta $, $ \al $ and $ \be $ are defined on $ \Phi(T,L) $.

By \lref{L:coarsest}, $ \con $ is the coarsest partition of the finite set
$ \Phi(T,L) $ on whose classes $ \theta $ is constant and which is preserved by
$ \al $ and $ \be $. This is the type of partition which one computes when a
finite automaton is minimized. We now read off the symmetries of $ T $ from it.

Recall that crystallographers call $ \Sym(T) $ the \tdef{space group} of $ T $.
The \tdef{point group} of $ T $ is the image of $ \Sym(T) $ under the
homomorphism $ \Ga \to \Dtwelve $ which takes the isometry $ g $ in
\eqref{E:action} to $ \rho $. Since the kernel of this homomorphism consists of
the translations, the point group is isomorphic to $ \Sym(T)/\La(T) $.

\begin{prp}[symmetries from flags]\label{P:symmetries}
    Let $ f_0 = (v_0,k_0,+) $ be a flag of $ T $.
    \begin{enumerate}
        \item $ \La(T) = \set{v - v_0}{(v,k_0,+) \con f_0} $.
        \item $ \Sym(T) = \set{g_fg_{f_0}^{-1}}{f \con f_0} $. The point group
            of $ T $ has as many elements as there are flags modulo $ \La(T) $
            congruent to $ f_0 $.
        \item Two vertices $ v,v' $ of $ T $ belong to the same orbit of
            $ \Sym(T) $ if and only if some flag at $ v $ is congruent to some
            flag at $ v' $. In this case, the same classes occur at $ v $ and
            at $ v' $.
    \end{enumerate}
\end{prp}
\begin{proof}
    The isometry $ g_fg_{f_0}^{-1} $ is a translation if and only if
    $ f = (v,k_0,+) $ for some $ v $, and then it is the translation by
    $ v - v_0 $. Therefore, all assertions are consequences of \lref{L:views};
    in (b), note that $ \sig \mapsto \sig f_0 $ is a bijection from $ \Sym(T) $
    onto the class of $ f_0 $, which commutes with the action of $ \La(T) $ by
    composition on the left.
\end{proof}

\begin{lem}[basis of a larger lattice]\label{L:basis}
    Let $ L = L(t_1,t_2) $ be a sublattice of a lattice $ L' $. Let $ u_1 $ be
    the smallest positive multiple of $ t_1 $ in $ L' $ (i.e.,
    $ u_1 = \la t_1 $ with $ \la > 0 $ minimal), and let
    $ u_2 = \la_1t_1 + \la_2t_2 \in L' $ with $ \la_2 > 0 $ minimal. Then
    $ u_1,u_2 $ is a basis of $ L' $. If $ (w_r) $ are the representatives of
    $ L'/L $ in the fundamental cell $ P(t_1,t_2) $, then $ u_1 $ and $ u_2 $
    can be found among the vectors $ w_r $, $ t_1 $ and $ t_2 $.
\end{lem}
\begin{proof}
    Let $ u \in L' $. By the minimality of $ u_2 $, the second grid coordinate
    of $ u $ is an integral multiple of that of $ u_2 $. Subtracting a multiple
    of $ u_2 $ from $ u $, we obtain a multiple of $ t_1 $, which is an
    integral multiple of $ u_1 $ by the minimality of $ u_1 $. The last
    assertion is clear, since we may replace $ u_1 $ and $ u_2 $ by their
    remainders modulo $ L $ unless $ \la = 1 $ or $ \la_2 = 1 $, respectively.
\end{proof}

\begin{rmk}[testing symmetries]\label{R:keyvertices}
    In \cite[\S 6]{SotWeyMedFig}, a candidate $ \sig $ for a symmetry is
    accepted if it maps the seeds and $ t_1,t_2 $ to vertices. This is
    sufficient when $ \sig $ is a translation. In general, it is not, but it is
    sufficient if, in addition, the linear part of $ \sig $ preserves $ L $. If
    $ R $ is minimal, then the linear parts of all symmetries preserve $ L $,
    but, even in this case, the additional condition has to be tested. For
    example, the representation with rows
    \begin{equation*}
        [3,0,-2,0]\,,\ [1,0,1,0]\,,\quad
            [0,0,0,0]\,,\ [1,0,0,0]\,,\ [2,0,-1,0]\,,\ [3,0,-1,0]
    \end{equation*}
    is valid and minimal, and the rotation by $ 120^\circ $ about $ [1,0,0,0] $
    maps these six points to vertices, but it is not a symmetry.

    Moreover, contrary to what is assumed in \cite[\S 6]{SotWeyMedFig}, the
    axis of a glide reflection need not contain a vertex or the midpoint of an
    edge (e.g., the snub square tiling has axes which do not). The description
    of $ \Sym(T) $ in \pref{P:symmetries} avoids a list of candidates.
\end{rmk}


\section{The normal form}\label{S:normal}

By a \tdef{normal form} we mean a map $ \NF $ from tilings to integer matrices
such that
\begin{equation*}
    T \sim T' \iff \NF(T) = \NF(T') \,.
\end{equation*}
We shall construct one for which $ \NF(T) $ is a minimal representation of a
tiling equivalent to $ T $, namely of the view from a suitable flag. It is
computed by \aref{A:normal}, which is written in the pseudocode of \cite{CLRS}.
The auxiliary procedures are given in \aref{A:auxiliary}.

\subsection*{The first class of flags}
The classes of congruent flags have to be ordered in a way that does not depend
on the given representation. For this, we use canonical color refinement.

Let $ \mathcal{G} $ be a finite directed graph and $ c_0 $ a coloring of its
vertices by $ 1,\dots,\ell $, all of which occur. A partition of the set of
vertices is \tdef{stable} if any two vertices in the same class have the same
number of out-neighbors in each class. There is a coarsest stable partition
that refines $ c_0 $. A method which produces a coloring $ c $ of the vertices
of $ \mathcal{G} $ from $ (\mathcal{G},c_0) $ is \tdef{canonical} if every
isomorphism $ (\mathcal{G},c_0) \to (\mathcal{G}',c_0') $ preserving the
initial colorings also preserves the resulting ones.

\begin{thm}[Berkholz/Bonsma/Grohe, {\cite[Thm.~9]{BerBonGro}}]
    \label{T:refinement}
    There is a canonical method that computes, for a directed graph with $ N $
    vertices and $ N' $ edges and an initial coloring $ c_0 $ as above, a
    coloring by $ 1,\dots,\ell' $ whose classes form the coarsest stable
    partition that refines $ c_0 $, in time $ O((N+N')\log N) $.
\end{thm}

Let $ T $ be a tiling and $ L $ a sublattice of $ \La(T) $. We denote by
$ \mathcal{G}(T,L) $ the directed graph whose vertices are the elements $ f $
of $ \Phi = \Phi(T,L) $ and the pairs $ (f,\al) $ and $ (f,\be) $ with
$ f \in \Phi $, and whose edges are
\begin{equation*}
    f \to (f,\al) \to \al(f) \quad \text{and} \quad f \to (f,\be) \to \be(f)
        \qquad (f \in \Phi) \,.
\end{equation*}
The initial coloring gives to $ f $ the rank of $ \theta(f) $ among the values
taken by $ \theta $, and to the vertices $ (f,\al) $ and $ (f,\be) $ the next
two colors.

\begin{lem}[congruence and refinement]\label{L:graph}
    The coarsest stable partition of $ \mathcal{G}(T,L) $ that refines the
    initial coloring induces on $ \Phi(T,L) $ the partition into classes of
    congruent flags.
\end{lem}
\begin{proof}
    Let $ \approx $ be the relation on $ \Phi $ induced by a stable partition
    that refines the initial coloring. If $ f \approx f' $, then
    $ \theta(f) = \theta(f') $. Moreover, the out-neighbor $ (f,\al) $ of $ f $
    and the out-neighbor $ (f',\al) $ of $ f' $ are in the same class, because
    no vertex of a different type has the same color. As each of them has a
    single out-neighbor, $ \al(f) \approx \al(f') $. The same holds for
    $ \be $. By \lref{L:coarsest}, $ f \con f' $.

    Conversely, the partition whose classes in $ \Phi $ are those of $ \con $
    and in which $ (f,\al) $ and $ (f',\al) $ are in the same class if and only
    if $ \al(f) \con \al(f') $, and similarly for $ \be $, is stable and
    refines the initial coloring by \lref{L:coarsest}. Therefore, it is finer
    than the coarsest one.
\end{proof}

\subsection*{The first basis of a lattice}
The vectors of $ \C \ssm \se{0} $ are ordered first by their length and then by
their argument in $ [0,2\pi) $.

\begin{lem}[the first basis]\label{L:gauss}
    Let $ L $ be a lattice in $ \C $. Let $ t_1 $ be the first element of
    $ L \ssm \se{0} $ in this order, and let $ t_2 $ be the first element of
    $ L $ such that $ t_1,t_2 $ are positively oriented. If $ u_1,u_2 $ is a
    basis of $ L $ such that
    $ 2\abs{\gen{u_1,u_2}} \leq \abs{u_1}^2 \leq \abs{u_2}^2 $, then
    $ t_1 $ and $ t_2 $ belong to
    \begin{equation*}
        X = \se{\pm u_1,\pm u_2,\pm(u_1+u_2),\pm(u_1-u_2)} \,,
    \end{equation*}
    and they form a basis of $ L $.
\end{lem}
\begin{proof}
    Let $ A = \abs{u_1}^2 $ and $ C = \abs{u_2}^2 $. If $ z = xu_1 + yu_2 $
    with $ x,y \in \Z $, not both $ 0 $, then
    \begin{equation*}
        \abs{z}^2 \geq Ax^2 - A\abs{xy} + Cy^2 = A(x^2 - \abs{xy} + y^2) +
        (C - A)y^2 \,.
    \end{equation*}
    The integer $ x^2 - \abs{xy} + y^2 $ is positive, and it equals $ 1 $ if
    and only if $ z \in X $. Hence, $ \abs{z}^2 \geq A $, and
    $ \abs{z}^2 \geq C $ if $ y \neq 0 $. Moreover, if equality holds in one of
    these cases, then $ z \in X $.

    Thus, $ \abs{t_1}^2 = A $ and $ t_1 \in X $. By definition, $ t_2 $ is a
    shortest vector among those which are not multiples of $ t_1 $. If
    $ t_1 = \pm u_1 $, then $ \abs{t_2}^2 = C $ and $ t_2 \in X $. If
    $ t_1 \neq \pm u_1 $, then $ A = C $, and $ \abs{t_2}^2 = A $ because
    $ u_1 $ is not a multiple of $ t_1 $; hence, again $ t_2 \in X $.

    Two elements of $ X $ which are linearly independent form a basis of $ L $,
    unless they are equal to $ \pm(u_1+u_2) $ and $ \pm(u_1-u_2) $. This is
    impossible for $ t_1 $ and $ t_2 $, because
    $ \abs{t_1}^2 + \abs{t_2}^2 = A + C $ and
    $ \abs{u_1+u_2}^2 + \abs{u_1-u_2}^2 = 2A + 2C $.
\end{proof}

The procedure \proc{First-Basis} in \aref{A:auxiliary} finds this basis, given
any basis $ u_1,u_2 $ of $ L $. Its lines 1--7 are the algorithm of Lagrange
and Gauss. After line 7, the condition of \lref{L:gauss} is satisfied. Here,
lengths are measured in the plane. For $ z = [a_0,a_1,a_2,a_3] $,
\begin{equation}\label{E:length}
    \abs{z}^2 = \big( a_0^2 + a_1^2 + a_2^2 + a_3^2 + a_0a_2 + a_1a_3 \big) +
    \big( a_0a_1 + a_1a_2 + a_2a_3 \big)\?\sqrt{3} \,,
\end{equation}
and similarly $ 2\gen{z,w} \in \Zs $ for $ z,w \in \Zw $. Therefore, all
comparisons can be carried out exactly: the sign of $ A + B\sqrt{3} $, where
$ A,B \in \Z $, is found by comparing $ A^2 $ with $ 3B^2 $. The integers $ m $
are obtained as in \eqref{E:floor} below. In \cite[Algorithm 5]{SotWeyMedFig},
the norm of $ \R^4 $ is used instead of the length in the plane, and the
resulting basis does not always consist of shortest vectors in the plane.

\begin{lem}[number of steps]\label{L:steps}
    If $ \abs{z} \geq 1 $ for all $ z \in L \ssm \se{0} $, then line 6 of
    \proc{First-Basis} is executed at most $ 2\log_2\abs{u} + 3 $ times, where
    $ u $ is the shorter of the two given vectors.
\end{lem}
\begin{proof}
    Suppose that the loop does not stop after line 6. Then
    $ \abs{u_2} < \abs{u_1} $ and $ 2\abs{\gen{u_1,u_2}} \leq \abs{u_1}^2 $. If
    $ \abs{u_2}^2 \leq \frac{1}{2}\abs{u_1}^2 $, then the square of the length
    of the shorter vector was divided by at least $ 2 $; as it is at least
    $ 1 $, this happens at most $ 2\log_2\abs{u} $ times.

    If $ \abs{u_2}^2 > \frac{1}{2}\abs{u_1}^2 $, then
    $ \abs{\gen{u_1,u_2}} < \abs{u_2}^2 $. Consequently, the next time, line 6
    replaces $ u_1 $ by $ u_1 $ or by $ u_1 \pm u_2 $. Both vectors are at
    least as long as $ u_2 $, since
    $ \abs{u_1 \pm u_2}^2 \geq \abs{u_1}^2 + \abs{u_2}^2 - \abs{u_1}^2 $.
    Hence, the loop stops.
\end{proof}

\subsection*{The algorithm}
We can now define the normal form.

\begin{dfn}\label{D:normal}
    Let $ T $ be a tiling. Apply a fixed canonical method as in
    \tref{T:refinement} to the graph $ \mathcal{G}(T,\La(T)) $, and let $ f $
    be a flag of $ T $ with the smallest color that occurs among flags. Let
    $ t_1,t_2 $ be the basis in \lref{L:gauss} of the translation lattice of
    the view $ T_f $, and let $ s_1,\dots,s_n $ be the vertices of $ T_f $ in
    the fundamental cell $ P(t_1,t_2) $, in the lexicographic order of
    $ \Z^4 $. We denote by $ \NF(T) $ the representation with rows
    $ t_1,t_2,s_1,\dots,s_n $. If $ R $ is a valid representation, then we set
    $ \NF(R) := \NF(T(R)) $, and call it the \tdef{normal form} of $ R $.
\end{dfn}

The choice of $ f $ is irrelevant: by \lref{L:graph}, any two flags with the
smallest color are congruent, and hence have the same view. Note that $ 0 $ is
always one of the seeds of $ \NF(T) $, and that $ [0,1] $ is an edge of the
tiling $ T_f $ that it represents.

\begin{algorithm}[htb]
    \caption{The normal form of a representation $ R = (t_1,t_2,S) $}
    \label{A:normal}
    \begin{codebox}
        \Procname{$ \proc{Normal-Form}(t_1,t_2,S) $}
        \li $ L = L(t_1,t_2) $
        \li \If (V1), (V2) or (V3) does not hold \label{li:valid}
        \li \Then \Error ``$ R $ is not valid'' \label{li:error} \End
        \li $ c = \proc{Color-Flags}(L,S) $ \label{li:color}
        \li choose a flag $ (v_0,k_0,+) $ with $ v_0 \in S $
        \li $ \La = L $
        \li \For each flag $ (v,k_0,+) $ with $ v \in S $ and
            $ c(v,k_0,+) = c(v_0,k_0,+) $
        \li \Do $ \La = \La + \Z(v-v_0) $ \End \label{li:lattice}
        \li keep in $ S $ only one element of each class modulo $ \La $
            \quad \Comment now $ \La = \La(T) $ \label{li:reduce}
        \li $ c = \proc{Color-Flags}(\La,S) $
        \li let $ f = (v,k,\eps) $ be a flag with $ v \in S $ for which
            $ c(f) $ is minimal \label{li:first}
        \li let $ u_1,u_2 $ be a basis of the image of $ \La $ under the linear
            part of $ g_f^{-1} $ \label{li:image}
        \li $ (t_1',t_2') = \proc{First-Basis}(u_1,u_2) $
        \li let $ S' $ be the set of the remainders of $ g_f^{-1}(s) $ in
            $ P(t_1',t_2') $, for $ s \in S $
        \li \Return $ (t_1',t_2',S') $, with $ S' $ in lexicographic order
            \label{li:return}
    \end{codebox}
\end{algorithm}

\begin{algorithm}[htb]
    \caption{The coloring of the flags modulo $ L $, and the first basis of a
    lattice}\label{A:auxiliary}
    \begin{codebox}
        \Procname{$ \proc{Color-Flags}(L,S) $}
        \li let $ \Phi $ be the set of flags $ (v,k,\eps) $ with $ v \in S $,
            where vertices are taken modulo $ L $
        \li \For each $ f \in \Phi $
        \li \Do $ c(f) = \theta(f) $ \End
        \li \Repeat
        \li $ m = $ number of values of $ c $
        \li \For each $ f \in \Phi $
        \li \Do $ d(f) = \big( c(f),\,c(\al(f)),\,c(\be(f)) \big) $ \End
        \li \For each $ f \in \Phi $
        \li \Do $ c(f) = $ rank of $ d(f) $ among the values of $ d $, in
            lexicographic order \End
        \li \Until $ c $ has exactly $ m $ values
        \li \Return $ c $
    \end{codebox}
    \begin{codebox}
        \Procname{$ \proc{First-Basis}(u_1,u_2) $}
        \li \If $ \abs{u_1} < \abs{u_2} $
        \li \Then exchange $ u_1 $ with $ u_2 $ \End
        \li \Repeat
        \li exchange $ u_1 $ with $ u_2 $
        \li $ m = $ an integer nearest to $ \gen{u_1,u_2}/\abs{u_1}^2 $
        \li $ u_2 = u_2 - mu_1 $
        \li \Until $ \abs{u_1} \leq \abs{u_2} $
        \li $ X = \se{\pm u_1,\pm u_2,\pm(u_1+u_2),\pm(u_1-u_2)} $
            \quad \Comment ordered by length and argument
        \li $ t_1 = $ first element of $ X $
        \li $ t_2 = $ first element $ z $ of $ X $ with $ \det(t_1,z) > 0 $
        \li \Return $ (t_1,t_2) $
    \end{codebox}
\end{algorithm}

In \aref{A:normal}, \proc{Color-Flags} can be any method for coloring the
elements of $ \Phi(T,L) $ that is canonical and whose classes are the ones of
$ \con $. The method in \aref{A:auxiliary} is the simplest one; see
\rref{R:rounds}. In the proof of \thmB, we use the one of \tref{T:refinement},
applied to $ \mathcal{G}(T,L) $.

\begin{proof}[Proof of \thmB]
    The representation $ \NF(R) $ is minimal, and $ T(\NF(R)) = T_f $ is the
    image of $ T(R) $ under an isometry. Hence, if $ \NF(R) = \NF(R') $, then
    $ T(R) \sim T(R') $.

    Conversely, let $ \sig $ be a similarity with $ \sig T = T' $, where
    $ T = T(R) $ and $ T' = T(R') $. By \lref{L:isometry}, $ \sig \in \Ga $. If
    $ f $ is a flag of $ T $, then $ \sig g_f $ takes $ [0,1] $ to an edge of
    $ T' $. Hence, $ \sig g_f = g_{f'} $ for a flag $ f' $ of $ T' $, which we
    denote by $ \sig f $, and
    \begin{equation}\label{E:sameview}
        T'_{\sig f} = g_f^{-1}\sig^{-1}T' = T_f \,.
    \end{equation}
    The map $ f \mapsto \sig f $ is a bijection from the flags of $ T $ to
    those of $ T' $. It commutes with $ \al $ and $ \be $ and preserves
    $ \theta $, by \eqref{E:moves} and \eqref{E:sameview}. Since
    $ \La(T') = \sig\La(T)\sig^{-1} $ as groups of translations, it induces an
    isomorphism from $ \mathcal{G}(T,\La(T)) $ to $ \mathcal{G}(T',\La(T')) $
    which preserves the initial colorings. As the method is canonical, $ f $
    has the smallest color that occurs among the flags of $ T $ if and only if
    $ \sig f $ has the smallest color that occurs among the flags of $ T' $. By
    \eqref{E:sameview}, both have the same view, and therefore
    $ \NF(R) = \NF(R') $.

    It remains to show that \aref{A:normal} computes $ \NF(R) $, and to
    estimate its cost. Let $ M \geq 2 $ be a bound for the absolute values of
    the entries of $ R $. By an arithmetic operation we mean an addition, a
    multiplication, a division with remainder or a comparison. The numbers of
    vertices, flags and colors and the indices are $ O(n) $, and
    $ n \leq (2M+1)^4 $, because the seeds are distinct elements of $ \Zw $
    with entries of absolute value at most $ M $.

    We shall see that the entries of the bases of $ L $ and $ \La(T) $ which
    occur are bounded by a fixed polynomial in $ M $. The same is then true for
    all other integers, since they are obtained from these entries and those of
    $ R $ by a bounded number of additions, multiplications and divisions with
    remainder; if $ a $ is divided by $ c \geq 1 $, then the absolute values of
    quotient and remainder are at most $ \abs{a} $ and $ c $.

    \smallskip \noindent \textit{Remainders.} We shall need
    $ \flo{B\sqrt{3}} $ for certain integers $ B $. To this end, we compute the
    numbers $ q_j = \flo{2^j\sqrt{3}} $ for $ j = 0,\dots,K $, where
    $ \abs{B} < 2^K $, and continue the list whenever a larger $ K $ is needed,
    but not further than necessary. Then $ 2^K $ and $ q_K $ are also bounded
    by a polynomial in $ M $. This takes $ O(\log M) $ operations altogether,
    since $ q_{j+1} $ is either $ 2q_j $ or $ 2q_j + 1 $. Then
    $ \abs{B\sqrt{3} - 2^{-K}Bq_K} < 1 $, so that $ \flo{B\sqrt{3}} $ differs
    by at most $ 1 $ from $ \flo{2^{-K}Bq_K} $, and it is found with $ O(1) $
    operations. For $ A,B,C \in \Z $ with $ C > 0 $, we have
    \begin{equation}\label{E:floor}
        \flo{\frac{A + B\sqrt{3}}{C}} = \flo{\frac{A + \flo{B\sqrt{3}}}{C}} \,,
    \end{equation}
    because an integer $ m $ satisfies $ Cm \leq A + B\sqrt{3} $ if and only if
    $ Cm - A \leq \flo{B\sqrt{3}} $.

    By \eqref{E:grid}, the grid coordinates of $ z \in \Zw $ with respect to
    $ t_1,t_2 $ are quotients of elements of $ \Zs $. Multiplying numerator and
    denominator by the conjugate of the denominator, we write them as
    $ (A + B\sqrt{3})/C $ with integers $ A,B,C $ and $ C > 0 $. Their integral
    parts are given by \eqref{E:floor}, hence $ \rem_L(z) $ is found with
    $ O(1) $ operations. We replace the seeds by their remainders and sort them
    lexicographically, at the cost $ O(n\log n) $. After that, we decide
    whether a given $ z \in \Zw $ belongs to $ V(R) $ by looking for
    $ \rem_L(z) $ among the seeds, with $ O(\log n) $ comparisons.

    \smallskip \noindent \textit{Lines
    \hyperref[li:valid]{2}--\hyperref[li:error]{3}.} If $ n > a(L) $, then
    $ R $ is not valid by \pref{P:validity}. Otherwise, $ n $ is bounded by a
    multiple of $ M^2 $. We compute the stars of the seeds and test (V1), (V2)
    and (V3).
    This requires $ O(n) $ questions of the form $ z \in V(R) $, hence its cost
    is $ O(n\log n) $.

    \smallskip \noindent \textit{Lines
    \hyperref[li:color]{4}--\hyperref[li:lattice]{8}.} Let
    $ T = T(R) $. We compute the maps $ \theta $, $ \al $ and $ \be $ on
    $ \Phi(T,L) $, and then the classes of congruent flags. By \lref{L:graph}
    and \tref{T:refinement}, this costs $ O(n\log n) $, for
    $ \mathcal{G}(T,L) $ has at most $ 36n $ vertices and $ 48n $ edges. By
    (\ref{P:symmetries}\,(a)), the differences $ v - v_0 $ in line
    \hyperref[li:lattice]{8} represent $ \La(T)/L $. Hence, by
    \lref{L:basis}, we find
    a basis of $ \La = \La(T) $ among their remainders and $ t_1,t_2 $ with
    $ O(n) $ operations. Since $ \La/L $ is finite, the grid coordinates of
    the elements of $ \La $ are rational. Therefore, if
    $ z = \la_1t_1 + \la_2t_2 \in \La $, then the same relation holds between
    the lattice coordinates of $ z $, $ t_1 $ and $ t_2 $. In particular, the
    entries of the elements of the basis are at most $ 2M $ in absolute value,
    and their lengths are at most $ \abs{t_1} + \abs{t_2} \leq 8M $.

    \smallskip \noindent \textit{Lines
    \hyperref[li:reduce]{9}--\hyperref[li:first]{11}.} We
    replace the seeds by their remainders with respect to this basis, sort them
    again and remove the repeated ones. Then we apply \tref{T:refinement} to
    $ \mathcal{G}(T,\La(T)) $. The cost is $ O(n\log n) $. The orbits of
    vertices and the group $ \Sym(T) $ are given by \pref{P:symmetries}.

    \smallskip \noindent \textit{Lines
    \hyperref[li:image]{12}--\hyperref[li:return]{15}.} The
    translation lattice of $ T_f $ is the image of $ \La(T) $ under the linear
    part of $ g_f^{-1} $. We take for $ u_1,u_2 $ the image of the basis found
    in line \hyperref[li:lattice]{8}. By \lref{L:steps} and
    (\ref{L:distance}\,(a)),
    \proc{First-Basis} needs $ O(\log M) $ operations, and, by \lref{L:gauss},
    it yields the first two rows $ t_1',t_2' $ of $ \NF(R) $. Arguments in
    $ [0,2\pi) $ are compared by means of the signs of the real and imaginary
    parts and of $ \det(z,w) $; multiplied by $ 2 $, these numbers belong to
    $ \Zs $.

    In order to bound the entries of the vectors which occur, it suffices to
    consider $ \La(T) $ itself, because multiplication by $ \om^k $ and
    complex conjugation change the entries by a bounded factor. The lengths of
    the vectors do not increase during the reduction, so they are at most
    $ 8M $ throughout; and, since they are at least $ 1 $, the integers $ m $
    are also $ O(M) $.

    Now let $ z \in \La(T) $ with $ \abs{z} = O(M) $, and let
    $ \la_1,\la_2 $ be its grid coordinates with respect to $ t_1,t_2 $. By
    (\ref{L:distance}\,(a)), the distance between distinct points of $ L $ is
    at least $ 1 $, hence $ \covol(L) \geq \frac{\sqrt{3}}{2} $. By
    \eqref{E:grid}, $ \abs{\la_1} \leq \frac{2}{\sqrt{3}}\abs{z}\abs{t_2} $
    and $ \abs{\la_2} \leq \frac{2}{\sqrt{3}}\abs{z}\abs{t_1} $. As we have
    seen, $ \la_1 $ and $ \la_2 $ are rational, and the entries of $ z $ are
    combinations of those of $ t_1,t_2 $ with these coefficients. Consequently,
    they are $ O(M^3) $.

    Finally, the remainders of the points $ g_f^{-1}(s) $ in
    $ P(t_1',t_2') $ are found with $ O(n) $ operations and sorted with
    $ O(n\log n) $ comparisons. Altogether, the cost is
    $ O(n\log n + \log M) $.
\end{proof}

\begin{rmk}[refinement by rounds]\label{R:rounds}
    The normal form depends on the canonical method that has been chosen.
    Consider the procedure \proc{Color-Flags} in \aref{A:auxiliary}. When it
    stops, flags with the same color are congruent, by \lref{L:coarsest}. By
    induction on the number of rounds, the colors are preserved by
    isomorphisms, and, in particular, by the symmetries of $ T $. Hence,
    congruent flags have the same color. Consequently, this procedure defines a
    normal form with all properties in \thmB, except that the bound on the cost
    has to be replaced by $ O(\ka\?n\log n + \log M) $, where $ \ka $ is the
    number of rounds.

    This is the method used in \fref{F:same} and \sref{S:catalogs}; for the
    tilings of the catalog (3) in that section, $ \ka \leq 46 $. In general,
    $ \ka $ can be proportional to $ n $. For instance, let a tiling consist,
    periodically, of one row of squares and $ m $ rows of triangles, so that
    $ n = m + 1 $. After $ r $ rounds, the color of a flag only depends on the
    paths with at most $ r + 1 $ edges which start at its vertex. If $ r $ is
    less than about $ \frac{m}{2} $, then they do not distinguish the middle
    rows of triangles, whose vertices are not all equivalent under $ \Sym(T) $.
    Thus, $ \ka $ is at least about $ \frac{m}{2} $.
\end{rmk}

\begin{rmk}[mirror images]\label{R:mirror}
    Since flags of both signs are admitted, a tiling and its mirror image have
    the same normal form. If mirror images are to be distinguished, one uses
    only the flags with $ \eps = + $. The proofs remain the same, except that
    similarities have to preserve the orientation. A tiling has no symmetries
    which reverse the orientation if and only if no flag $ (v,k,+) $ is
    congruent to a flag $ (v',k',-) $.
\end{rmk}

\begin{rmk}[Delaney symbols]\label{R:delaney}
    The quotient of the set of flags of $ T $ by $ \Sym(T) $, together with the
    three involutions which change only the vertex, only the edge or only the
    face of a flag, and with the numbers of sides and the valences, is the
    \tdef{Delaney symbol} of $ T $; see \cite{DreHus,Del}. In general, a
    Delaney symbol is a finite set $ \mathcal{D} $ with involutions
    $ \sig_0,\dots,\sig_d $ that generate a transitive group, and functions
    $ m_1,\dots,m_d \colon \mathcal{D} \to \N $ such that $ m_i $ is invariant
    under $ \sig_{i-1} $ and $ \sig_i $, $ (\sig_{i-1}\sig_i)^{m_i(x)}(x) = x $
    for all $ x $, and $ \sig_i\sig_j = \sig_j\sig_i $ if $ \abs{i-j} \geq 2 $.
    Each symbol has a unique minimal image under the maps which commute with
    the involutions and preserve the $ m_i $.

    It is asked in \cite[\S 3]{Del} whether the minimal image, and a canonical
    form of a symbol, can be computed in less than quadratic time in the number
    $ N $ of elements. For the minimal image, and for the canonical forms of
    those symbols which are equal to their minimal images, the method of this
    section yields the bound $ O(N\log N) $, if $ d $ is fixed.

    In fact, all conditions in the definition pass to the quotient by a
    partition which is preserved by the involutions and on whose classes the
    $ m_i $ are constant. Hence, the minimal image is the quotient by the
    coarsest one, which is found by applying \tref{T:refinement} to a graph
    defined in the same way as $ \mathcal{G}(T,L) $. If $ \mathcal{D} $ is its
    own minimal image, then the coloring is a numbering of $ \mathcal{D} $ that
    is preserved by isomorphisms, and the table of the $ \sig_i $ and $ m_i $
    with respect to it is a canonical form.
\end{rmk}

\begin{rmk}[grid coordinates need not be rational]\label{R:grid}
    By \eqref{E:grid}, the grid coordinates of the points of $ \Zw $ lie in
    $ \Qs $. In \cite[\S 5]{SotWeyMedFig}, they are computed from the lattice
    coordinates by means of the pseudoinverse of the integer matrix with rows
    $ t_1 $ and $ t_2 $, and it is concluded that they are rational. This is
    correct for the points of $ \Q t_1 + \Q t_2 $, but not in general. For
    instance, in \cite[Fig.~6]{SotWeyMedFig}, we have $ t_1 = [-1,0,2,1] $ and
    $ t_2 = [2,1,-1,-1] $, and $ s = [2,0,-1,0] $ is a seed. Since
    $ s = \frac{3-\sqrt{3}}{2}\,t_2 $, its grid coordinates are $ 0 $ and
    $ \frac{3-\sqrt{3}}{2} $, whereas the pseudoinverse yields
    $ -\frac{3}{17} $ and $ \frac{10}{17} $.
\end{rmk}


\section{Computations}\label{S:catalogs}

The algorithms of this paper were implemented in Python, except for the list of
tilings with few vertices, for which we used C++. All decisions are made with
integers; elements of $ \Zs $ are compared by squaring. The normal form was
computed by \aref{A:normal}, with both procedures in \aref{A:auxiliary}.
The programs and the normal forms are available in \cite{ZuhPro}.

\subsection*{Translation lattices}
There are $ 4513 $ lattices $ L $ that satisfy the conditions of \thmA,
$ 1 \leq p_{13} \leq 14 $ and $ p_{01},p_{03},p_{23} \leq p_{13} $, where the
last three minors are not all zero. For each of them, a tiling was constructed
as in the proof of the theorem and tested by means of \pref{P:validity}. In
each case, the representation was valid, the tiling consisted of triangles and
squares only, and $ n $ had the predicted value. Of these lattices, $ 1702 $
satisfy $ p_{01},p_{03},p_{23} > 0 $; for these, $ L $ was equal to the
translation lattice of the tiling.

\subsection*{Tilings with few vertices}
The correspondence between tilings and weights in \sref{S:weights} can also be
used to list all tilings $ T $ by triangles and squares with a given number
$ n = \nu(T) $ of vertices modulo $ \La(T) $, up to equivalence. The ones that
have a period of length $ 1 $ are easy to describe.

\begin{lem}[stacks of rows]\label{L:rows}
    Let $ T $ be a tiling by triangles and squares that has a period $ t $ of
    length $ 1 $. Then $ T $ is a stack of rows parallel to $ t $, each of
    which consists either of squares or of triangles. Up to equivalence, the
    tilings of this kind with $ \nu(T) = n $ correspond to the words of length
    $ n $ in two letters which are not powers of shorter words, up to cyclic
    permutations and reversal.
\end{lem}
\begin{proof}
    If $ v $ is a vertex, then so is $ v + t $, and $ [v,v+t] $ is an edge by
    (\ref{L:distance}\,(a)). Hence, the lines $ v + \R t $ with $ v \in V(T) $
    consist of edges, and the vertices on such a line are the points of
    $ v + \Z t $.

    Let $ \ell $ be one of these lines, and consider the faces on one side of
    $ \ell $ that have an edge in $ \ell $. They are translates of each other
    by multiples of $ t $. If they are squares, then their sides opposite to
    $ \ell $ form the next line. If they are triangles, then the angle left
    between two consecutive ones is $ 60^\circ $, hence it is filled by another
    triangle, and the third vertices lie on the next line. This proves the
    first assertion.

    Thus, $ T $ is described by a sequence $ (r_i)_{i \in \Z} $ in two letters,
    which is periodic because $ T $ has a period that is linearly independent
    of $ t $. Conversely, each periodic sequence determines the tiling up to
    isometries, because the shifts of the next line by $ \frac{t}{2} $ and
    $ -\frac{t}{2} $ agree modulo $ t $. There is a period of $ T $ that takes
    a given line to the $ m $-th line after it if and only if
    $ r_{i+m} = r_i $ for all $ i $. Since every line contains one vertex
    modulo $ t $, the number $ \nu(T) $ is the least period of the sequence.

    Let $ \sig $ be an isometry that takes $ T $ to a tiling $ T' $ with a
    period $ t' $ of length $ 1 $. If $ \sig $ takes rows to rows, then it
    preserves or reverses their order; conversely, a rotation by $ 180^\circ $
    reverses the order. Otherwise, $ T' $ has two linearly independent periods
    of length $ 1 $. They are powers of $ \om $ by (\ref{L:distance}\,(a)), and
    the angle between the lines that they span is not $ 30^\circ $, because
    $ T' $ has no periods of length less than $ 1 $. Consequently, this angle
    is $ 60^\circ $ or $ 90^\circ $, and $ \covol(T') \leq 1 $. By
    \pref{P:area}, $ \nu(T') = 1 $. The two words of length $ 1 $ belong to the
    regular tilings by triangles and by squares, which are not equivalent.
\end{proof}

The number of classes of these words is the sequence A001371 of \cite{OEIS},
and it is asymptotically equal to $ 2^n/(2n) $. For $ n = 30 $, there are
$ 17919558 $ classes.

For the other tilings, we regard a weight $ W $ on $ A_1/L_1 $ as a function on
the edges of $ \De(A_1) $ that is invariant under $ L_1 $. If $ h $ is the
index of $ L_1 $ in $ A_1 $, let
\begin{equation*}
    p(W) := \tfrac{1}{h}\big(\abs{W_1}\abs{W_2} + \abs{W_1}\abs{W_3} +
    \abs{W_2}\abs{W_3}\big) \,.
\end{equation*}
We call $ W $ \tdef{primitive} if $ L_1 $ contains all $ x \in A_1 $ such that
$ W $ is invariant under the translation by $ x $.

\begin{prp}[list of tilings]\label{P:list}
    \begin{enumerate}
        \item Let $ W $ be primitive with $ p(W) > 0 $. Then $ T_W $ has no
            period of length $ 1 $, and
            \begin{equation*}
                \nu(T_W) = h + p(W) + \abs{W_1} + \abs{W_2} + \abs{W_3} \,.
            \end{equation*}
        \item Every tiling by triangles and squares that has no period of
            length $ 1 $ is equivalent to $ T_W $ for a primitive weight $ W $
            such that $ h \leq p(W) $.
        \item Let $ W $ and $ W' $ be as in \tup{(b)}. If $ h < p(W) $, then
            $ T_W \sim T_{W'} $ if and only if some isometry of the plane that
            preserves $ A_1 $ takes $ W $ to $ W' $. If $ h = p(W) $, then
            $ T_W \sim T_{W'} $ if and only if some isometry that preserves
            $ A_1 $ takes $ W $ or $ W^* $ to $ W' $, where $ W^* $ is the
            weight for which $ T_{W^*} $ is a translate of $ \om T_W $ by an
            element of $ A_0 $.
    \end{enumerate}
\end{prp}
\begin{proof}
    (a) Let $ t_1,t_2 $ be a positively oriented basis of $ L_W $. By
    (\ref{P:weights}\,(b)) and \pref{P:minors}, the numbers $ p_{13} $,
    $ p_{01} $, $ p_{23} $ and $ p_{03} $ are equal to $ h $, $ \abs{W_1} $,
    $ \abs{W_2} $ and $ \abs{W_3} $, respectively, and
    \eqref{E:product} yields $ p_{02} = p(W) $.
    If $ u \in \La(T_W) $ has the odd part $ x $, then $ W $ is invariant under
    $ x $ by (\ref{P:weights}\,(c)), hence $ x \in L_1 $ and, by
    (\ref{P:weights}\,(d)), $ u \in L_W $. Therefore, $ \La(T_W) = L_W $, and
    the formula for $ \nu(T_W) $ is \eqref{E:n}.

    If $ T_W $ had a period of length $ 1 $, then, by \lref{L:rows}, all
    squares would have parallel sides. By (\ref{P:weights}\,(b)), at most one
    of the numbers $ \abs{W_j} $ would be positive, and $ p(W) $ would vanish.

    (b) Let $ T $ be such a tiling, and let $ t_1,t_2 $ be a positively
    oriented basis of $ \La(T) $. We claim that $ p_{02}p_{13} > 0 $.
    Otherwise, by \eqref{E:product}, at most one of
    $ p_{01},p_{03},p_{23} $ is positive. By \pref{P:minors}, all triangles of
    $ T $ have the same parity, and the sides of all squares are parallel to
    $ \om^j $ and $ \om^{j+3} $ for a fixed $ j $. Let $ k \in \se{j,j+3} $
    have the parity of the triangles; if there are no triangles, let $ k = j $.
    At a vertex $ v $, the direction $ \om^k $ is not in the interior of the
    angle of a triangle, because its sides have the parity of $ k $ and form an
    angle of $ 60^\circ $, nor in the interior of the angle of a square,
    because its sides are parallel to $ \om^k $ and $ \om^{k+3} $. Therefore,
    there is an edge from $ v $ to $ v + \om^k $. The same holds for
    $ -\om^k $. Hence, $ V(T) + \om^k = V(T) $, and $ \om^k $ is a period by
    (\ref{L:distance}\,(c)), a contradiction.

    By \eqref{E:rotated}, multiplication by $ \om $ exchanges $ p_{02} $ and
    $ p_{13} $, hence we may assume that $ p_{13} \leq p_{02} $. Let $ W $ be
    the weight in \pref{P:converse} for $ L = \La(T) $. Then
    $ \La(T_W) = \La(T) = L $. As in the proof of \cref{C:bijection},
    $ L = L_W $. If $ W $ is invariant under $ x \in A_1 $, then
    $ x + y' \in L_W $ for some $ y' \in A_0 $ by (\ref{P:weights}\,(c)), and
    hence $ x \in L_1 $. Therefore, $ W $ is primitive. As in (a),
    $ h = p_{13} $ and $ p(W) = p_{02} $.

    (c) By \eqref{E:rotated}, the minor $ p_{13} $ that belongs to
    $ \om T_W $ is $ p(W) > 0 $. Hence, $ W^* $ exists and is unique by
    \pref{P:converse}.

    Let $ \sig $ be an isometry that preserves $ A_1 $. Its linear part
    $ \rho $ preserves $ A_1 $ and $ A_0 $. If $ \De + y_\De $ is an odd
    triangle of $ T_W $, where $ \De $ is a triangle of $ \De(A_1) $ and
    $ y_\De \in A_0 $, then $ \sig(\De) + \rho(y_\De) $ is an odd triangle of
    $ \sig T_W $. The value of $ W $ at an edge $ e $ is the number of squares
    between the odd triangles which correspond to the two triangles at $ e $.
    Hence, the weight that belongs to $ \sig T_W $ by \pref{P:converse} is the
    image of $ W $ under $ \sig $. In particular, if this image is $ W' $, then
    $ T_{W'} $ is a translate of $ \sig T_W $.

    Now let $ \sig T_W = T_{W'} $ for an isometry $ \sig $. By
    \lref{L:isometry}, $ \sig \in \Ga $, hence its linear part $ \rho $ either
    preserves $ A_0 $ and $ A_1 $ or exchanges them. In the first case, let
    $ \tau_0 $ be the even part of $ \sig(0) $. The isometry $ \sig - \tau_0 $
    preserves $ A_1 $, and it takes $ W $ to $ W' $ by the uniqueness in
    \pref{P:converse}.

    In the second case, note that $ p_{13} $ and $ p_{02} $ are the indices of
    the groups of the odd and of the even parts of the periods in $ A_1 $ and
    $ A_0 $, respectively. They are exchanged by $ \rho $. Hence,
    $ h' = p(W) \geq h $ and $ p(W') = h $, where $ h' \leq p(W') $ is the
    index that belongs to $ W' $. This implies that $ h = p(W) $. Since
    $ T_{W'} $ is the image of $ \om T_W $ under the isometry
    $ z \mapsto \sig(\om^{-1}z) $, whose linear part preserves $ A_1 $, the
    first case shows that $ W' $ is the image of $ W^* $ under an isometry
    that preserves $ A_1 $. Conversely, $ T_{W^*} \sim T_W $ by definition.
\end{proof}

For a given $ n $, the pairs $ (L_1,W) $ in (b) with $ \nu(T_W) = n $ are
listed as follows. By (a), there are finitely many possibilities for $ L_1 $
and for the numbers $ \abs{W_j} $. After a rotation by a multiple of
$ 120^\circ $, we may assume that $ \abs{W_1} $ is the smallest of them. For
each function $ W_1 \geq 0 $ with the given sum, \eqref{E:balance} determines
the differences $ W_j(x) - W_j(x-\eps_j) $ for $ j = 2,3 $. A function $ W_j $
with these differences exists if and only if they add up to $ 0 $ on each coset
of the group generated by $ \eps_j $, and it is unique up to the addition of
constants on these cosets. We take all $ W_2,W_3 \geq 0 $ with the given sums.
Finally, the weights that are not primitive are discarded, and one weight of
each class in (c) is kept.

\begin{table}[htb]
    \begin{tabular}{c|rrrrrrrrrr}
      $ n $ & 1 & 2 & 3 & 4 & 5 & 6 & 7 & 8 & 9 & 10 \\ \hline
      $ N $ & 0 & 0 & 0 & 1 & 0 & 1 & 1 & 2 & 2 & 4 \\
      $ N' $ & 0 & 0 & 0 & 1 & 0 & 1 & 0 & 2 & 0 & 3 \\[5pt]
      $ n $ & 11 & 12 & 13 & 14 & 15 & 16 & 17 & 18 & 19 & 20 \\ \hline
      $ N $ & 1 & 9 & 3 & 10 & 8 & 20 & 6 & 33 & 6 & 54 \\
      $ N' $ & 0 & 5 & 0 & 8 & 0 & 14 & 0 & 21 & 0 & 39 \\[5pt]
      $ n $ & 21 & 22 & 23 & 24 & 25 & 26 & 27 & 28 & 29 & 30 \\ \hline
      $ N $ & 25 & 73 & 11 & 166 & 23 & 214 & 62 & 410 & 28 & 747 \\
      $ N' $ & 0 & 62 & 0 & 112 & 0 & 189 & 0 & 352 & 0 & 607 \\[5pt]
      $ n $ & 31 & 32 & 33 & 34 & 35 & 36 & 37 & 38 & 39 & 40 \\ \hline
      $ N $ & 37 & 1242 & 178 & 2139 & 103 & 4288 & 91 & 7304 & 516 & 13974 \\
      $ N' $ & 0 & 1144 & 0 & 2055 & 0 & 3885 & 0 & 7154 & 0 & 13602
    \end{tabular}
    \medskip
    \caption{The number $ N $ of tilings by triangles and squares which have
    $ n $ vertices modulo their translation lattice and no period of length
    $ 1 $, up to equivalence, and the number $ N' $ of those which have a
    period $ \om^k(1+\om) $.}\label{Tb:list}
\end{table}

The result for $ n \leq 40 $ is shown in \tabref{Tb:list}. The computation took
less than a second and about $ 4 $ megabytes of memory. Altogether, there are
$ 31792 $ of these tilings. We computed representations of all of them and
verified that they are valid, that the seeds are distinct modulo the
translation lattice and have the expected number, that no period has length
$ 1 $, and that all normal forms are different.

As a test, the same tilings were listed by a second program, which does not use
weights: for each lattice $ L \subs \Zw $, up to rotations and reflections,
that satisfies \eqref{E:conditions}, $ p_{02}p_{13} > 0 $ and \eqref{E:n} with
$ m_6 = m_{12} = 0 $ and $ n \leq 40 $, it constructs vertex by vertex the
tilings by triangles and squares with $ \La(T) = L $. The normal forms are the
same.

\begin{figure}[htb]
    \includegraphics[width=0.6\textwidth]{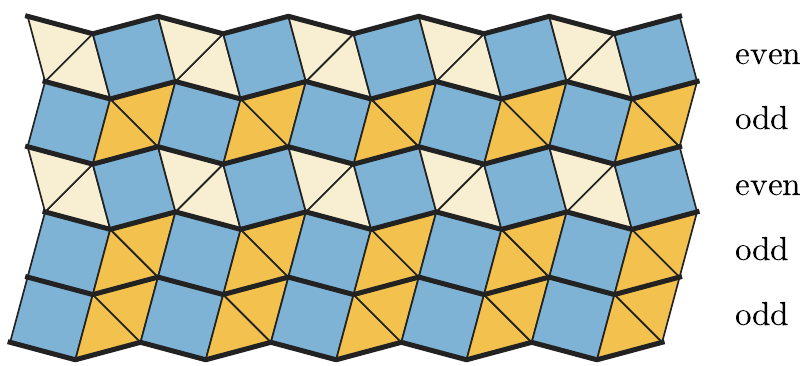}
    \caption{Part of a stack of odd and even strips, rotated by $ -15^\circ $.
    The zigzag lines are thick, the odd triangles are dark and the even ones
    are light. If the five strips are repeated periodically, then
    $ \nu(T) = 10 $.}\label{F:strips}
\end{figure}

For each even $ n \geq 4 $ in the table, most of the tilings have a period
$ \om^k(1+\om) $. The tilings with such a period can be described as follows.
Consider a zigzag line whose consecutive vertices differ alternately by $ 1 $
and by $ \om $. Together with its translate by $ \om^3 $, it bounds a strip
that consists of squares and pairs of odd triangles; together with its
translate by $ \om^4 $, it bounds a strip that consists of squares and pairs of
even triangles. We call these strips \tdef{odd} and \tdef{even}, respectively;
see \fref{F:strips}. They can be stacked in any order, and every periodic
sequence $ (r_i)_{i \in \Z} $ of strips yields a tiling that is invariant under
the translation by $ 1 + \om $.

\begin{prp}[stacks of zigzag strips]\label{P:zigzag}
    Let $ T $ be a tiling by triangles and squares that has a period
    $ \om^k(1+\om) $, but no period of length $ 1 $. Then $ T $ is equivalent
    to a stack of odd and even strips in which both kinds occur, and
    $ \nu(T) = 2m $, where $ m \geq 2 $ is the least period of the sequence of
    strips. For each $ m \geq 2 $, the classes of these tilings with
    $ \nu(T) = 2m $ correspond to the words of length $ m $ in two letters
    which are not powers of shorter words, up to cyclic permutations, reversal
    and exchange of the two letters.
\end{prp}
\begin{proof}
    Let $ t_1 := 1 + \om = [1,1,0,0] $. Suppose first that $ S $ is a stack
    for which the sequence of strips has the period $ m $, and that $ h > 0 $
    of any $ m $ consecutive strips are odd and $ q = m-h $ are even. Then
    $ S $ is invariant under the lattice $ L $ spanned by $ t_1 $ and
    $ t_2 := h\om^3 + q\om^4 = [-q,0,q,h] $. This basis is positively oriented,
    and $ p_{13} = h $. Since $ \om^3 = \eps_1 + \eps_2 $, the group $ L_1 $ of
    the odd parts is generated by $ \eps_1 $ and $ h\eps_2 $. Thus,
    $ A_1/L_1 $ is cyclic of order $ h $ and generated by the class of
    $ \eps_2 $.

    Let $ W $ be the weight that belongs to $ S $ and $ L $ by
    \pref{P:converse}. Its values are the numbers of squares between odd
    triangles. The two triangles of a pair in an odd strip have a common side,
    which is parallel to $ \om^3 - \om = \eps_2 $, hence $ W_2 = 0 $.
    Consecutive pairs are separated by one square with sides parallel to
    $ \eps_3 $ and $ \ii\eps_3 $, and therefore $ W_3 = 1 $. The squares of the
    even strips have sides parallel to $ \eps_1 $ and $ \ii\eps_1 $. The odd
    part of a point changes by $ \om^3 \in \eps_2 + L_1 $ if we cross an odd
    strip by means of the translation by $ \om^3 $, and it does not change if
    we cross an even strip by means of the translation by $ \om^4 $. Hence,
    after a translation of $ S $ and with a suitable numbering,
    $ W_1(a\eps_2) $ is the number of even strips between the $ a $-th and the
    $ (a+1) $-th odd strip.

    Now let $ T $ be as in the statement. After a rotation, $ t_1 \in \La(T) $.
    Because $ t_1 $ is not a multiple $ su $ with $ u \in \Zw $ and an integer
    $ s \geq 2 $, there is a positively oriented basis $ t_1,t_2 $ of
    $ \La(T) $. If $ t_2 = [b_0,b_1,b_2,b_3] $, then
    \begin{equation*}
        p_{23} = 0\,,\quad p_{03} = p_{13} = b_3 \quad \text{and} \quad
        p_{01} = p_{12} = p_{02} = b_2 \,,
    \end{equation*}
    where we used that $ p_{12} = p_{01} + p_{23} $. As shown in the proof of
    (\ref{P:list}\,(b)), $ p_{02}p_{13} > 0 $. Let $ h := b_3 $, and let $ W $
    be the weight that belongs to $ T $ and $ \La(T) $. The odd part
    $ \eps_1 $ of $ t_1 $ is in $ L_1 $, hence $ L_1 $ is generated by
    $ \eps_1 $ and $ h\eps_2 $ (because its index is $ h $). Moreover,
    $ W_2 = 0 $ because $ \abs{W_2} = p_{23} = 0 $. By \eqref{E:balance},
    $ W_3 $ is invariant under $ \eps_3 $, whose class generates $ A_1/L_1 $.
    Since $ \abs{W_3} = p_{03} = h $, we get $ W_3 = 1 $. Let $ S $ be the
    stack in which $ W_1(a\eps_2) $ even strips lie between the $ a $-th and
    the $ (a+1) $-th odd strip. By the first part of the proof, $ S $ has the
    same weight as $ T $, up to a translation. By \pref{P:converse}, $ T $ is a
    translate of $ S $. Both kinds of strips occur, because $ h > 0 $ and
    $ \abs{W_1} = b_2 > 0 $.

    Conversely, let $ S $ be a stack in which both kinds occur, and let $ m $
    be the least period of the sequence. In the notation of the first part,
    $ W $ is primitive, since otherwise $ W_1 $ would be invariant under
    $ a\eps_2 $ for some $ a $ with $ 0 < a < h $, and the sequence would have
    a smaller period. Also, $ p(W) = q > 0 $. By (\ref{P:list}\,(a)), $ S $ has
    no period of length $ 1 $, and $ \nu(S) = h + q + (q + 0 + h) = 2m $.

    It remains to decide when two such stacks $ S $ and $ S' $ are equivalent.
    A shift of the sequence corresponds to a translation. The rotation by
    $ 180^\circ $ preserves the kinds of strips and reverses their order. The
    reflection $ z \mapsto \om\ol{z} $ fixes $ 1 + \om $, exchanges $ 1 $ and
    $ \om $, and takes $ \om^3 $ to $ -\om^4 $. Consequently, it exchanges the
    two kinds of strips and reverses their order. This shows that words which
    are related as in the statement belong to equivalent stacks.

    Conversely, let $ \sig $ be an isometry that takes $ S $ to $ S' $, and let
    $ \rho $ be its linear part. By \lref{L:isometry},
    $ u := \rho(1+\om) = \om^k(1+\om) $ for some $ k $. If
    $ u = \pm(1+\om) $, then $ \rho(z) = \pm z $ or $ \rho(z) = \pm\om\ol{z} $,
    so $ \rho $ preserves the set $ \se{\pm 1,\pm\om} $. The edges of a stack
    which are parallel to $ 1 $ or $ \om $ are the ones on the zigzag lines.
    Therefore, $ \sig $ takes strips to strips, and the words of $ S $ and
    $ S' $ are related as in the statement.

    Suppose that $ u \neq \pm(1+\om) $. Then $ u $ and $ 1 + \om $ are linearly
    independent periods of $ S' $ of length $ 2\cos 15^\circ $. If the angle
    between the lines that they span were $ 30^\circ $, then $ S' $ would have
    a period of length $ 4\cos 15^\circ \sin 15^\circ = 1 $, which is
    impossible. If it is $ 60^\circ $ or $ 90^\circ $, then $ u $ and
    $ 1 + \om $ span a lattice of covolume
    $ \frac{3}{2} + \sqrt{3} \approx 3.23 $ or
    $ 2 + \sqrt{3} \approx 3.73 $, respectively. By \pref{P:area}, the number
    $ n $ of vertices modulo this lattice satisfies
    $ \frac{\sqrt{3}}{2}\,n \leq \covol \leq n $. In the first case, there is
    no such integer; in the second case, $ n = 4 $. As $ \nu(S') \geq 4 $
    divides $ n $, we have $ \nu(S) = \nu(S') = 4 $ and $ m = 2 $. But there is
    only one class of words for $ m = 2 $.
\end{proof}

The number of these classes of words is the sequence A000046 of \cite{OEIS},
and it is asymptotically equal to $ 2^m/(4m) $. For $ 2 \leq m \leq 20 $, it
agrees with the numbers $ N' $ in the table. In particular, for even $ n $, the
number $ N $ grows at least like $ 2^{n/2}/(2n) $.

\subsection*{Catalogs}
A tiling is called $ k $-uniform if its vertices form $ k $ orbits under the
group of symmetries. We applied the normal form to three collections of
representations.
\begin{enumerate}
    \item [(1)] The collection compiled from the book of S\'a and Medeiros e
        S\'a \cite{SaMed} and made available in \cite{SotMedFigWeb}. Our copy
        has $ 212 $ entries. One of them stands for the tiling by octagons and
        squares (which we have excluded). The other $ 211 $ are valid and have
        $ 205 $ different normal forms, because there are six pairs of
        equivalent tilings:
    \begin{center}
        \texttt{NPS\_1}, \texttt{NPS\_2};\quad
        \texttt{PTUW\_10}, \texttt{PTUW\_3};\quad
        \texttt{PUW\_15}, \texttt{PUW\_9};\\
        \texttt{PUW\_3}, \texttt{PUW\_5};\quad
        \texttt{QRV\_3}, \texttt{QVW\_3};\quad
        \texttt{TUW\_12}, \texttt{TUW\_9}.
    \end{center}
    The first pair is shown in \fref{F:same}. In all six cases, one tiling can
    be moved to the other without a reflection.
    \item [(2)] The representations in \cite{SotMedFigWeb} of the $ k $-uniform
        tilings with $ k \leq 3 $ found by Galebach \cite{Gal}. There are
        $ 91 $ normal forms, namely $ 10 $, $ 20 $ and $ 61 $ for
        $ k = 1,2,3 $. Together with the tiling by octagons and squares, these
        are the known numbers $ 11 $, $ 20 $ and $ 61 $. Of these normal forms,
        $ 65 $ also occur in (1).
    \item [(3)] The tilings which are listed as $ k $-uniform with
        $ k \leq 12 $ in the catalog of \v{C}trn\'act and Kopczy\'nski
        \cite{CtrKop}, converted to representations. Apart from the tiling by
        octagons and squares, there are $ 97648 $ of them.
\end{enumerate}

All $ 97648 $ representations in (3) are valid, and all normal forms are
different indeed. We computed the number $ k $ of orbits of vertices from the
normal form (see \tabref{Tb:counts}).

For $ k \leq 11 $, the number of tilings that we find agrees with the sequence
A068599 of \cite{OEIS}, if the tiling by octagons and squares is added for
$ k = 1 $. For $ k = 12 $, the sequence has the value $ 49794 $, while we find
$ 49793 $ tilings, because one of those listed in the catalog has $ k = 13 $.
We do not know whether a tiling is missing in the catalog or the value in
\cite{OEIS} is too large by one.

\begin{table}[htb]
    \begin{tabular}{c|rrrrrrrrrrrr}
        $ k $ & 1 & 2 & 3 & 4 & 5 & 6 & 7 & 8 & 9 & 10 & 11 & 12 \\ \hline
        tilings & 10 & 20 & 61 & 151 & 332 & 673 & 1472 & 2850 & 5960 & 11866
            & 24459 & 49793
    \end{tabular}

    \bigskip
    \begin{tabular}{rrrrrrrrr}
        p1 & p2 & pm & pg & cm & pmm & pmg & pgg & cmm \\ \hline
        20 & 4048 & 603 & 90 & 755 & 28201 & 15884 & 1199 & 41742
    \end{tabular}

    \bigskip
    \begin{tabular}{rrrrrrrr}
        p4 & p4m & p4g & p3 & p3m1 & p31m & p6 & p6m \\ \hline
        26 & 11 & 83 & 124 & 333 & 357 & 801 & 3371
    \end{tabular}
    \medskip
    \caption{The tilings in the catalog (3) according to the number $ k $ of
    orbits of vertices and to the wallpaper group. One further tiling, with
    $ k = 13 $, is included in the second and third parts of the
    table.}\label{Tb:counts}
\end{table}

Up to isomorphism, there are only $ 17 $ groups that can arise as the symmetry
group $ \Sym(T) $, and the \tdef{wallpaper group} of $ T $ is the one
isomorphic to $ \Sym(T) $. Each of them occurs in the catalog. For $ 5019 $ of
the tilings, there are no symmetries that reverse the orientation, so that no
orientation-preserving similarity takes them to their mirror images.

As a test, we changed at random the origin, the direction, the orientation, the
basis, the lattice and the seeds of each representation in the three
collections, and verified that the normal form remained the same. For (3), the
numbers $ k $ and the wallpaper groups were also computed with an independent
program, with the same results.

\subsection*{Running time}
The computation for the catalog (3), where $ n \leq 138 $, took about one
minute on a personal computer with $ 24 $ parallel processes, including the
test of invariance. \tabref{Tb:time} shows the times of a single process for
some larger tilings (which come from square cells, as in \eref{X:cells}). The
number of rounds is responsible for the growth of the time per seed; with the
method of \tref{T:refinement}, this time would be bounded by a multiple of
$ \log n $.

\begin{table}[htb]
    \begin{tabular}{l|rrrrr}
        $ n $ & 120 & 1056 & 10867 & 33381 & 141865 \\ \hline
        rounds & 14 & 36 & 75 & 147 & 262 \\
        validity (s) & 0.00 & 0.02 & 0.19 & 0.61 & 2.66 \\
        normal form (s) & 0.00 & 0.05 & 0.84 & 4.91 & 40.25
    \end{tabular}
    \medskip
    \caption{Times in seconds for tilings with square cells.}\label{Tb:time}
\end{table}


\section{Problems}\label{S:problems}

\begin{enumerate}
    \item [(1)] Given a lattice $ L = L(t_1,t_2) $ as in \thmA with
        $ p_{13} > 0 $, determine the pairs $ (m_6,m_{12}) $ for which there
        exists a tiling invariant under $ L $ with $ m_6 $ hexagons and
        $ m_{12} $ dodecagons modulo $ L $. Since every tiling can be
        subdivided into triangles and squares, one has to decide when the
        tilings of \cref{C:bijection} contain hexagons and dodecagons which can
        be reassembled.
    \item [(2)] By \cref{C:bijection}, if $ p_{13} > 0 $, then the tilings by
        triangles and squares which are invariant under $ L $ correspond, up to
        even translations, to the points with integer coordinates of a
        polytope. How does their number grow with $ L $?
    \item [(3)] Is there a normal form which can be computed in
        $ O(n + \log M) $ operations? The linear algorithm of
        \cite{KawMohNedZem} for isomorphisms of maps suggests that this might
        be possible.
    \item [(4)] The octagon and the square lead to the ring
        $ \Z[\ee^{\pi \ii/4}] $. Is there an analog of \thmA for periodic
        tilings by squares and rhombi with angles $ 45^\circ $ and
        $ 135^\circ $, or for other sets of polygons with vertices in a ring of
        cyclotomic integers?
\end{enumerate}

\subsection*{AI disclosure}
An LLM was used in the preparation of this article to perform literature search
and proofreading, to obtain and improve some of the results, and to write the
computer programs mentioned in \sref{S:catalogs}. The figures were not produced
by generative AI; rather, they were drawn using a custom HTML tool and Python
scripts written by the same model. The author wrote the entire text and takes
full responsibility for its content.

\bibliographystyle{amsplain}
\bibliography{references}

\providecommand{\bysame}{\leavevmode\hbox to3em{\hrulefill}\thinspace}
\providecommand{\MR}{\relax\ifhmode\unskip\space\fi MR }
\providecommand{\MRhref}[2]{%
  \href{http://www.ams.org/mathscinet-getitem?mr=#1}{#2}
}
\providecommand{\href}[2]{#2}
\begin{thebibliography}{10}

\bibitem{AltMehWagWel}
Helmut Alt, Kurt Mehlhorn, Hubert Wagener, and Emo Welzl, \emph{Congruence,
  similarity, and symmetries of geometric objects}, Discrete Comput. Geom.
  \textbf{3} (1988), 237--256.

\bibitem{AnoKur}
Olga Anosova and Vitaliy Kurlin, \emph{An isometry classification of periodic
  point sets}, Discrete Geometry and Mathematical Morphology ({DGMM} 2021),
  Lecture Notes in Comput. Sci., vol. 12708, Springer, 2021.

\bibitem{BerBonGro}
Christoph Berkholz, Paul Bonsma, and Martin Grohe, \emph{Tight lower and upper
  bounds for the complexity of canonical colour refinement}, Theory Comput.
  Syst. \textbf{60} (2017), no.~4, 581--614.

\bibitem{CLRS}
Thomas~H. Cormen, Charles~E. Leiserson, Ronald~L. Rivest, and Clifford Stein,
  \emph{Introduction to algorithms}, fourth ed., MIT Press, Cambridge, MA,
  2022.

\bibitem{CtrKop}
Marek {\v{C}}trn{\'a}ct and Eryk Kopczy{\'n}ski, \emph{Tessellation catalog},
  2021, Available at \texttt{github.com/zenorogue/tes-catalog}.

\bibitem{GieNie}
Jan de~Gier and Bernard Nienhuis, \emph{Integrability of the square-triangle
  random tiling model}, Phys. Rev. E \textbf{55} (1997), no.~4, 3926--3933.

\bibitem{Del}
Olaf Delgado-Friedrichs, \emph{Data structures and algorithms for tilings.
  {I}}, Theoret. Comput. Sci. \textbf{303} (2003), no.~2, 431--445.

\bibitem{DelOKe}
Olaf Delgado-Friedrichs and Michael O'Keeffe, \emph{Identification of and
  symmetry computation for crystal nets}, Acta Crystallogr. Sect. A \textbf{59}
  (2003), no.~4, 351--360.

\bibitem{DreHus}
Andreas W.~M. Dress and Daniel~H. Huson, \emph{On tilings of the plane}, Geom.
  Dedicata \textbf{24} (1987), no.~3, 295--310.

\bibitem{Gal}
Brian Galebach, \emph{{$n$}-uniform tilings}, 2002, Available at
  \texttt{probabilitysports.com/tilings.html}.

\bibitem{GruShe}
Branko Gr{\"u}nbaum and Geoffrey~C. Shephard, \emph{Tilings and patterns}, W.
  H. Freeman and Company, New York, 1989.

\bibitem{Hop}
John~E. Hopcroft, \emph{An {$n\log n$} algorithm for minimizing states in a
  finite automaton}, Theory of machines and computations (Zvi Kohavi and Azaria
  Paz, eds.), Academic Press, New York, 1971, pp.~189--196.

\bibitem{ImpJagKalSad}
Marianne Imp{\'e}ror-Clerc, Anuradha Jagannathan, Pavel Kalugin, and
  Jean-Fran{\c{c}}ois Sadoc, \emph{Square-triangle tilings: an infinite
  playground for soft matter}, Soft Matter \textbf{17} (2021), no.~42,
  9560--9575.

\bibitem{ImpKalSchWidFor}
Marianne Imp{\'e}ror-Clerc, Pavel Kalugin, Sebastian Schenk, Wolf Widdra, and
  Stefan F{\"o}rster, \emph{A higher-dimensional geometrical approach for the
  classification of {2D} square-triangle-rhombus tilings}, Phys. Rev. B
  \textbf{110} (2024), 144106.

\bibitem{Kal}
Pavel~A. Kalugin, \emph{The square-triangle random-tiling model in the
  thermodynamic limit}, J. Phys. A \textbf{27} (1994), no.~11, 3599.

\bibitem{KawMohNedZem}
Ken-ichi Kawarabayashi, Bojan Mohar, Roman Nedela, and Peter Zeman,
  \emph{Automorphisms and isomorphisms of maps in linear time}, 48th
  International Colloquium on Automata, Languages, and Programming (ICALP
  2021), LIPIcs, vol. 198, 2021, pp.~86:1--86:15.

\bibitem{KnuTao}
Allen Knutson and Terence Tao, \emph{The honeycomb model of
  {$\mathrm{GL}_n(\mathbb{C})$} tensor products {I}: {P}roof of the saturation
  conjecture}, J. Amer. Math. Soc. \textbf{12} (1999), no.~4, 1055--1090.

\bibitem{KnuTaoWoo}
Allen Knutson, Terence Tao, and Christopher Woodward, \emph{The honeycomb model
  of {$\mathrm{GL}_n(\mathbb{C})$} tensor products {II}: {P}uzzles determine
  facets of the {L}ittlewood--{R}ichardson cone}, J. Amer. Math. Soc.
  \textbf{17} (2004), no.~1, 19--48.

\bibitem{MedFigSot}
Asla {Medeiros e S{\'a}}, Luiz~Henrique de~Figueiredo, and Jos{\'e}~Ezequiel
  {Soto S{\'a}nchez}, \emph{Synthesizing periodic tilings of regular polygons},
  Proceedings of SIBGRAPI 2018, IEEE Computer Press, 2018, pp.~17--24.

\bibitem{Moreau}
Jean-Jacques Moreau, \emph{Proximit{\'e} et dualit{\'e} dans un espace
  hilbertien}, Bull. Soc. Math. France \textbf{93} (1965), 273--299.

\bibitem{OEIS}
{OEIS Foundation Inc.}, \emph{The on-line encyclopedia of integer sequences,
  sequences {A000046}, {A001371} and {A068599}}, 2026, Available at
  \texttt{oeis.org}.

\bibitem{OxbHen}
Mark Oxborrow and Christopher~L. Henley, \emph{Random square-triangle tilings:
  A model for twelvefold-symmetric quasicrystals}, Phys. Rev. B \textbf{48}
  (1993), no.~10, 6966--6998.

\bibitem{Pur}
Kevin Purbhoo, \emph{Puzzles, tableaux, and mosaics}, J. Algebraic Combin.
  \textbf{28} (2008), no.~4, 461--480.

\bibitem{SaMed}
Ricardo S{\'a} and Asla {Medeiros e S{\'a}}, \emph{Sobre malhas arquimedianas},
  Olhares, 2017.

\bibitem{SotoThesis}
Jos{\'e}~Ezequiel {Soto S{\'a}nchez}, \emph{On periodic tilings with regular
  polygons}, Ph.D. thesis, IMPA, Rio de Janeiro, 2020.

\bibitem{SotMedFig}
Jos{\'e}~Ezequiel {Soto S{\'a}nchez}, Asla {Medeiros e S{\'a}}, and
  Luiz~Henrique de~Figueiredo, \emph{Acquiring periodic tilings of regular
  polygons from images}, The Visual Computer \textbf{35} (2019), no.~6,
  899--907.

\bibitem{SotMedFigWeb}
\bysame, \emph{Periodic tilings of regular polygons}, 2020, Available at
  \texttt{chequesoto.info/tilings.html}.

\bibitem{SotWeyMedFig}
Jos{\'e}~Ezequiel {Soto S{\'a}nchez}, Tim Weyrich, Asla {Medeiros e S{\'a}},
  and Luiz~Henrique de~Figueiredo, \emph{An integer representation for periodic
  tilings of the plane by regular polygons}, Computers \& Graphics \textbf{95}
  (2021), 69--80.

\bibitem{Wid}
Michael Widom, \emph{Bethe ansatz solution of the square-triangle random tiling
  model}, Phys. Rev. Lett. \textbf{70} (1993), no.~14, 2094.

\bibitem{ZelDelHus}
R{\"u}diger Zeller, Olaf Delgado-Friedrichs, and Daniel~H. Huson, \emph{Tegula
  -- exploring a galaxy of two-dimensional periodic tilings}, Comput. Aided
  Geom. Design \textbf{90} (2021), 102027.

\bibitem{ZhuWang}
Jie Zhu and Erxiao Wang, \emph{The full wallpaper groups of doubly periodic
  mixed {C}airo-prismatic tilings}, 2026, Preprint, arXiv:2612.10328.

\bibitem{ZinJus}
Paul Zinn-Justin, \emph{{L}ittlewood--{R}ichardson coefficients and integrable
  tilings}, Electron. J. Combin. \textbf{16} (2009), no.~1, Research Paper 12,
  33 pp.

\bibitem{ZuhPro}
Pedro Z\"{u}hlke, \emph{Periodic tilings by regular polygons: programs and
  normal forms}, 2026, Zenodo,
  \href{https://doi.org/10.5281/zenodo.25841629}{\texttt{doi.org/10.5281/zenodo.25841629}}.

\end{thebibliography}

\end{document}